\documentclass{amsart}
\usepackage[T1]{fontenc}
\usepackage{lmodern}
\usepackage[margin=1.2in]{geometry}
\usepackage[expansion=false]{microtype}
\usepackage{amssymb}
\usepackage{mathrsfs}
\usepackage{mathtools}
\usepackage{needspace}
\usepackage{tikz-cd}
\usepackage[hidelinks]{hyperref}
\hypersetup{
pdftitle={On the twisted Drinfeld double and twisted Drinfeld center of a finite group scheme},
pdfauthor={Daniel Arreola and Shlomo Gelaki},
pdfsubject={Twisted Drinfeld doubles, finite group schemes, and finite tensor categories}
}

\newtheorem{theorem}{Theorem}[section]
\newtheorem{lemma}[theorem]{Lemma}
\newtheorem{proposition}[theorem]{Proposition}
\newtheorem{corollary}[theorem]{Corollary}
\theoremstyle{definition}
\newtheorem{definition}[theorem]{Definition}

\newtheorem{example}[theorem]{Example}

\newtheorem{remark}[theorem]{Remark}

\numberwithin{equation}{section}

\newcommand{\Rep}{\operatorname{Rep}}
\newcommand{\Coh}{\operatorname{Coh}}
\newcommand{\FPdim}{\operatorname{FPdim}}
\newcommand{\Irr}{\operatorname{Irr}}
\newcommand{\Hom}{\operatorname{Hom}}
\newcommand{\End}{\operatorname{End}}
\newcommand{\Rad}{\operatorname{Rad}}
\newcommand{\Z}{\mathscr{Z}}
\newcommand{\Ocal}{\mathscr{O}}
\newcommand{\kk}{\mathbf{k}}
\newcommand{\GGm}{\mathbb{G}_{m}}
\newcommand{\op}{\mathrm{op}}
\newcommand{\cop}{\mathrm{cop}}
\newcommand{\id}{\mathrm{id}}
\newcommand{\Ad}{\mathrm{Ad}}
\newcommand{\coadj}{\mathrel{\rightharpoonup\mkern-13mu\rightharpoonup}}

\providecommand{\ev}{\operatorname{ev}}
\providecommand{\co}{\operatorname{co}}
\begin{document}
\raggedbottom
\brokenpenalty=5000
\predisplaypenalty=10000
\postdisplaypenalty=50
\doublehyphendemerits=10000
\finalhyphendemerits=10000
\lefthyphenmin=3
\righthyphenmin=3

\title[On the twisted Drinfeld double of a finite group scheme]{On the twisted Drinfeld double and twisted Drinfeld center of a finite group scheme}

\author{Daniel Arreola}
\address{Department of Mathematics,
Iowa State University, Ames, IA 50011, USA.}
\email{darre@iastate.edu}

\author{Shlomo Gelaki}
\address{Department of Mathematics,
Iowa State University, Ames, IA 50011, USA.}
\email{gelaki@iastate.edu}

\date{\today}


\begin{abstract}
Let $G$ be a finite group scheme over an algebraically closed field
$\kk$, and let $\omega$ in $Z^3(G,\GGm)$ be normalized. We classify
the quasi-Hopf quotient pairs of the twisted Drinfeld double
$D^\omega(G)$ and the tensor subcategories of
$\Z(\Coh(G,\omega^{-1}))$. Both are parametrized by triples
$(K,H,B)$, where $K$ and $H$ are mutually centralizing normal
closed subgroup schemes of $G$ and $B$ is a $G$-invariant
$\omega$-bicharacter on $K\times H$. We give explicit quotient maps, compute
M\"uger centralizers and centers, and describe simple objects and
projective covers via twisted stabilizer algebras. Up to braided
equivalence, the subcategories obtained this way are precisely the
finite braided group scheme-theoretical categories. We characterize
when $D^\omega(G)$ is ribbon and give a non-ribbon example in
characteristic $2$.
\end{abstract}

\maketitle
\tableofcontents

\section{Introduction}
\label{sec:introduction}
Let $G$ be a finite group scheme over an algebraically closed field
$\kk$ of characteristic $p\geq0$, and let $\omega\in Z^3(G,\GGm)$ be
a normalized $3$-cocycle. We study the tensor subcategories of the
{\bf twisted Drinfeld center}
\begin{equation}
   \Z_\omega(G):=\Rep(D^\omega(G))
   \simeq \Z(\Coh(G,\omega^{-1})),
   \label{eq:intro-twisted-center}
\end{equation}
where $D^\omega(G)$ is the twisted Drinfeld double of $G$.
Here $\Coh(G,\eta)$ denotes the convolution category with
associativity constraint given by $\eta$
\cite[\S5]{Ge}, \cite[\S2.7]{GS}. The inverse in
\eqref{eq:intro-twisted-center} comes from our convention for the
multiplication of the double. We prove the braided equivalence in
Proposition~\ref{prop:double-center-comparison}.

For constant groups in characteristic zero, Naidu, Nikshych and
Witherspoon classified the fusion subcategories of twisted doubles
and computed their M\"uger centralizers \cite[\S5]{NNW}.
For arbitrary finite group schemes and $\omega=1$, we obtained
the corresponding results by classifying the Hopf quotient pairs
of $D(G)$ \cite{AG}. Gelaki and Sanmarco described the twisted
center for finite group schemes in terms of conjugation-equivariant
sheaves and related its simple objects and projective covers to
conjugacy orbits and their infinitesimal neighborhoods
\cite[Proposition~7.1 and Theorems~5.4 and~7.3]{GS}.

We allow both a nontrivial cocycle and a nonreduced group scheme.
In this setting the simple objects of a tensor subcategory need
not determine the subcategory. We therefore keep track of the
action of the double on all its objects. More precisely, a
{\bf quasi-Hopf quotient pair} consists of a quasi-Hopf algebra $D$
and a surjective strict quasi-Hopf morphism
$\theta:D^\omega(G)\twoheadrightarrow D$. Two such pairs are
equivalent if a strict isomorphism between their targets commutes
with the quotient maps. Restriction of scalars along $\theta$
identifies $\Rep(D)$ with a tensor subcategory of $\Z_\omega(G)$.
This gives a bijection between equivalence classes of quotient
pairs and tensor subcategories
(Proposition~\ref{prop:subcategory-quotient}).

The data for a quotient are two mutually centralizing normal
closed subgroup schemes $K,H\subseteq G$ and a
{\bf $G$-invariant $\omega$-bicharacter}
\[
 B:\kk[H]\longrightarrow\Ocal(K).
\]
Equivalently, $B$ is an invertible regular function on $K\times H$
satisfying the normalization, the two twisted multiplicativity
identities \eqref{eq:omega-bicharacter} and the equivariance
identity \eqref{eq:twisted-equivariance}. These identities hold in
coordinate algebras, so they also detect the infinitesimal parts
of $K$ and $H$.

Let $q_K:\Ocal(G)\twoheadrightarrow\Ocal(K)$ and
$\pi_H:\kk[G]\twoheadrightarrow\kk[G/H]$ be the canonical maps.
We first restrict functions to $K$ via $q_K$. In the resulting
algebra we impose the relations $1\#v=B(v)\#1$ for $v\in\kk[H]$.
A choice of normalized right $\kk[G/H]$-colinear cleft section
$\gamma_H$ of $\pi_H$ gives a normal basis
\[
 D^\omega(K,H,B)\cong\Ocal(K)^{\cop}\otimes\kk[G/H]
\]
as vector spaces. In these coordinates the quotient map is
\[
 \theta_{K,H,B}(b\bowtie u)
   =q_K(b)\kappa_{\omega,B,\gamma_H}(u_1)\#\pi_H(u_2).
\]
The {\bf mixed cleaving cochain} $\kappa_{\omega,B,\gamma_H}$
accounts for the factor $\Theta_\omega^G$ in the multiplication
of the double when the $H$-component of $u$ is evaluated by $B$.
We compute the induced quasi-crossed product structure in
\S\ref{subsec:induced-quasi-crossed-product}. Conversely, the
function subalgebra and the quotient by its augmentation ideal
recover $K$ and $H$ from $\theta$. The image of $1\bowtie\kk[H]$
then determines $B$.

Our main results are summarized in the following theorem.

\begin{theorem}
\label{thm:introduction-main}
Let $G$ be a finite group scheme and let
$\omega\in Z^3(G,\GGm)$ be normalized.

\begin{enumerate}
\item
The assignment
\[
   (K,H,B)\longmapsto
   \bigl(D^\omega(K,H,B),\theta_{K,H,B}\bigr)
\]
is a bijection between $G$-invariant $\omega$-bicharacter triples and
equivalence classes of quasi-Hopf quotient pairs of $D^\omega(G)$
(Theorem~\ref{thm:quotient-classification}).
\item
Restriction of scalars along $\theta_{K,H,B}$ gives a bijection
between such triples and tensor subcategories of $\Z_\omega(G)$,
sending $(K,H,B)$ to
$\Z_\omega(K,H,B):=\Rep(D^\omega(K,H,B))$. Moreover,
\[
   \FPdim\bigl(\Z_\omega(K,H,B)\bigr)=|K|[G:H],
\]
and the lattice of tensor
subcategories is given explicitly in terms of subgroup scheme inclusions and the
gluing of the corresponding twisted bicharacters
(Theorem~\ref{thm:twisted-tensor-subcategory-classification},
Corollaries~\ref{cor:twisted-fpdim} and~\ref{cor:twisted-inclusion-intersection}).
\item
The M\"uger centralizer is
\[
   \Z_\omega(K,H,B)'
   =
   \Z_\omega\bigl(H,K,(B^{\op})^{-1}\bigr).
\]
Let $Q_B$ be the symmetric bicharacter on $K\cap H$ given by
$Q_B(a,b)=B(a,b)B(b,a)$. The M\"uger center is
\[
   \Z_2\bigl(\Z_\omega(K,H,B)\bigr)
   =
   \Z_\omega\bigl(\Rad(Q_B),HK,\Psi_B\bigr),
\]
where $\Psi_B$ is obtained by gluing the restrictions of $B$ and
$(B^{\op})^{-1}$ to $\Rad(Q_B)\times H$ and $\Rad(Q_B)\times K$,
respectively. Thus symmetry, non-degeneracy, and the Lagrangian property
are characterized entirely by $(K,H,B)$.  In particular,
$\Z_\omega(K,H,B)$ is non-degenerate if and only if
$HK=G$ and $Q_B$ is non-degenerate
(Theorems~\ref{thm:twisted-centralizer} and~\ref{thm:muger},
Corollary~\ref{cor:twisted-symmetry-nondegeneracy}).
\item
Choose a representative $g\in K(\kk)$ of each $G$-conjugacy
orbit $C_g$ in $K$, and let $G_g$ be the scheme-theoretic
centralizer of $g$ in $G$. The triple and $\omega$ determine a normalized
$2$-cocycle $\psi_g$ on $G_g/H$ up to a coboundary.
The simple objects supported on $C_g$ are parametrized by the
simple objects $M$ of $\Rep(G_g/H,\psi_g)$. The corresponding
simple object $F_{C_g}(M)$ and its projective cover have dimensions
\[
 \begin{aligned}
  \FPdim F_{C_g}(M)&=|C_g|\dim M,\\
  \FPdim P_{\Z_\omega(K,H,B)}(F_{C_g}(M))
      &=|K^\circ|\,|C_g(\kk)|\,\dim P_{G_g/H,\psi_g}(M).
 \end{aligned}
\]
Here $|C_g|=[G:G_g]$ is the length of the orbit, $|C_g(\kk)|$
is its number of closed points, and $K^\circ$ is the identity
component of $K$. The projective cover is constructed on the full
infinitesimal neighborhood of $C_g(\kk)$ in $K$
(Theorem~\ref{thm:twisted-simples-projectives}).
\end{enumerate}
\end{theorem}

Every quotient inherits the $R$-matrix of $D^\omega(G)$ and any
chosen ribbon element. The existence of such an element in the
double requires a separate argument.
Theorem~\ref{thm:ambient-ribbon-criterion} gives a necessary and
sufficient condition. For connected $G$ it reduces to the existence
of a square root of the modular character $\mu_{\kk[G]}$ in the
character group $X(G)$ (Corollary~\ref{cor:ribbon-cases}).
Example~\ref{ex:nonribbon-char-two} shows that this condition can
fail in characteristic two, even for $\omega=1$. Thus the ribbon
assertions in \cite[Introduction and Corollaries~3.13 and~4.1]{AG}
require a qualification.

We also obtain a characterization of braided group scheme-theoretical categories.

\begin{theorem}
\label{thm:introduction-group-scheme-theoretical}
A finite braided tensor category $\mathscr B$ is group scheme-theoretical
if and only if it is braided tensor equivalent to $\Z_\omega(K,H,B)$ for
some finite group scheme $G$, normalized $\omega\in Z^3(G,\GGm)$, and
$G$-invariant $\omega$-bicharacter triple $(K,H,B)$. In this case,
after fixing a braided equivalence $\Z(\mathscr B)\simeq\Rep(D^\omega(G))$, the image of the canonical braided embedding
$\mathscr B\hookrightarrow\Z(\mathscr B)$ determines $(K,H,B)$ uniquely
(Theorem~\ref{thm:group-scheme-theoretical}).
\end{theorem}

The uniqueness in Theorem~\ref{thm:introduction-group-scheme-theoretical}
is relative to the chosen equivalence of centers. Different pairs
$(G,\omega)$ may give presentations of the same braided category.

In \S\ref{sec:preliminaries} we fix conventions for the twisted
double and prove the cocycle identities used throughout the paper.
In \S\ref{sec:explicit-quotient} we construct the quotients, and
in \S\ref{sec:quasi-classification} we prove the converse and
describe quotients of quotients and maximal common quotients.
Section~\ref{sec:ribbon} treats the quasitriangular and ribbon
structures. In \S\ref{sec:reconstruction} we classify the tensor
subcategories, compute their M\"uger centralizers and centers, and
prove Theorem~\ref{thm:introduction-group-scheme-theoretical}.
Section~\ref{sec:simples-projectives} describes the simple objects
and projective covers. We conclude in \S\ref{sec:examples} with
special cases and examples, including minimal extensions of $\Rep(G)$.

\medskip
\noindent
{\bf Acknowledgements.}
This work was supported by Simons Foundation Award 963288.

\section{Preliminaries}\label{sec:preliminaries}

\subsection{Notation and conventions}
We work over an algebraically closed field $\kk$ of characteristic $p\geq0$. We use the conventions of \cite{EGNO} for finite tensor categories,
\cite{J,W} for finite group schemes, \cite{Ge} and \cite[\S2.12]{GS}
for group scheme-theoretical categories, and \cite[\S7]{GS} for
twisted centers. We assume familiarity with quasi-Hopf
algebras, for which we follow the conventions of
\cite[Chapter~XV]{K}. A morphism of quasi-Hopf algebras
$f:(A,\Phi,S,\alpha,\beta)\to(A',\Phi',S',\alpha',\beta')$ is a morphism of
quasi-bialgebras. We call it \emph{strict} if it also preserves the quasi-antipode,
that is, $S'f=fS$, $f(\alpha)=\alpha'$ and $f(\beta)=\beta'$. For the untwisted quotient constructions and their notation, we refer to \cite{AG}.

For a finite group scheme $G$ over $\kk$, let $\Ocal(G)$ be its
coordinate Hopf algebra and $\kk[G]:=\Ocal(G)^*$ its group algebra.
We write $\langle-,-\rangle:\Ocal(G)\times\kk[G]\to\kk$ for the
canonical pairing. The comultiplication $\Delta$, counit
$\varepsilon$ and antipode $S$ of $\Ocal(G)$ are dual to
multiplication, unit and inversion on $G$, respectively.

For a finite $\kk$-scheme $X$, let $|X|:=\dim_\kk\Ocal(X)$ denote
its length. For a closed subgroup scheme $L\subseteq G$, we write
$[G:L]:=|G|/|L|$. For a finite group scheme $L$ we use $\Delta_L,\varepsilon_L,S_L$
for the structure maps of $\Ocal(L)$, and $\Delta_{\kk[L]}$,
$\varepsilon_{\kk[L]},S_{\kk[L]}$ for those of $\kk[L]$. We suppress
subscripts when the domain is clear. We use Sweedler notation, with
summation understood. Given a commutative $\kk$-algebra $A$, we identify
$x\in L(A)$ with the corresponding algebra map $\Ocal(L)\to A$,
or equivalently with a grouplike element of $A\otimes\kk[L]$ over $A$.
All identities on such points are understood functorially in $A$.
For a product of finite schemes, taking $A$ to be its coordinate
algebra makes the projections universal points.

If $f:X\to Y$ is a morphism of finite schemes, we write $f^*:\Ocal(Y)\to\Ocal(X)$ for its comorphism. Working in coordinate algebras allows us to treat nonreduced schemes.

Recall that a {\bf normalized $3$-cocycle} on $G$ is an invertible element
$\omega\in (\Ocal(G)^{\otimes 3})^\times$
satisfying the Hopf-algebraic cocycle identity
\begin{equation}
(1\otimes\omega)(\id\otimes\Delta\otimes\id)(\omega)(\omega\otimes1)
=
(\id\otimes\id\otimes\Delta)(\omega)(\Delta\otimes\id\otimes\id)(\omega)
\label{eq:3cocycle-hopf}
\end{equation}
and the normalization
\begin{equation}
(\varepsilon\otimes\id\otimes\id)(\omega)
=(\id\otimes\varepsilon\otimes\id)(\omega)
=(\id\otimes\id\otimes\varepsilon)(\omega)=1\otimes1.
\label{eq:3cocycle-normalization}
\end{equation}

Let $\Coh(G,\omega)$ be the category of finite-dimensional
$\Ocal(G)$-modules with convolution tensor product and associativity
constraint given by $\omega$ (see \cite[\S5]{Ge}, \cite[\S2.7]{GS}). Writing
$\omega=\sum\omega^{(1)}\otimes\omega^{(2)}\otimes\omega^{(3)}$,
let
\[
 b_\omega:=\sum\omega^{(1)}S(\omega^{(2)})\omega^{(3)}
 \in\Ocal(G)^\times .
\]
This is the pullback of $\omega$ along $g\mapsto(g,g^{-1},g)$.
Applying \eqref{eq:3cocycle-hopf} to $(g,g^{-1},g,g^{-1})$ gives
$S(b_\omega)=b_\omega^{-1}$. Thus $\Coh(G,\omega)$ is the
representation category of the quasi-Hopf algebra
\[
 (\Ocal(G),\Delta,\varepsilon,\Phi=\omega,S,\alpha=1,\beta=b_\omega^{-1}).
\]
When $G$ is a constant group, $\Coh(G,\omega)$ is the category $\operatorname{Vec}_{G}^{\omega}$ as in \cite[Example~2.3.8]{EGNO}.

\subsection{The twisted Drinfeld double}
In \cite{BP1}, the authors introduced the twisted Drinfeld double of a cocommutative Hopf algebra $H$ with a normalized $3$-cocycle $\omega$ in the Sweedler cohomology. In order to be consistent with the conventions in \cite{AG}, we work with the co-opposite construction.

\subsubsection{The coadjoint action}
Let $c:G\times G\to G$, $c(x,a)=x^{-1}ax$, be {\bf right} conjugation, and let
$c^*:\Ocal(G)\rightarrow \Ocal(G)\otimes \Ocal(G)$
be its comorphism, so that
\begin{equation}
c^*(f)=S(f_1)f_3\otimes f_2,
\qquad f\in \Ocal(G).
\label{eq:conj-coaction}
\end{equation}
The corresponding left action of $\kk[G]$ on functions is
\[
 u\coadj f:=(u\otimes\id)c^*(f)
   =\langle S(f_1)f_3,u\rangle f_2,
 \qquad u\in\kk[G].
\]
Indeed, $(x\coadj f)(a)=f(x^{-1}ax)$ on group-scheme points, so
$x\coadj(y\coadj f)=(xy)\coadj f$. Since $c^*$ is an algebra map,
this gives a $\kk[G]$-module algebra structure on $\Ocal(G)$.

\subsubsection{The universal multiplication and coproduct cochains}
We distinguish two universal regular functions associated with \(\omega\).

For the multiplication, define $b_i:G^3\to G^3$ by
\[
\begin{aligned}
 b_1(a,x,y)&:=(a,x,y),&
 b_2(a,x,y)&:=(x,y,y^{-1}x^{-1}axy),\\
 b_3(a,x,y)&:=(x,x^{-1}ax,y).
\end{aligned}
\]
Define
\begin{equation}
\beta_\omega
:=
b_1^*(\omega)\,b_2^*(\omega)\,b_3^*(\omega)^{-1}
\in \Ocal(G^3)^\times.
\label{eq:universal-beta}
\end{equation}
Write $\beta_\omega = \sum \beta_\omega^{(1)} \otimes \beta_\omega^{(2)} \otimes \beta_\omega^{(3)}$. The universal multiplication cochain
$\Theta_\omega^G:\kk[G]\otimes\kk[G]\to\Ocal(G)$ is given by
\begin{equation*}
    \Theta_\omega^G(u,v) =
    (\id_{\Ocal(G)}\otimes u\otimes v)(\beta_\omega)=
    \sum
    \left\langle
       \beta_\omega^{(2)},u
    \right\rangle
    \left\langle
       \beta_\omega^{(3)},v
    \right\rangle
    \beta_\omega^{(1)}.
\end{equation*}
Equivalently,
\begin{equation}
\label{eq:universal-Theta-pairing}
    \left\langle
       \Theta_\omega^G(u,v),z
    \right\rangle
       =
    \left\langle
       \beta_\omega,
       z\otimes u\otimes v
    \right\rangle,
    \qquad
    u,v,z\in \kk[G].
\end{equation}

For the coproduct, let $d_i:G^3\to G^3$ be given by
\[
\begin{aligned}
 d_1(a,x,y)&:=(x,y,a),&
 d_2(a,x,y)&:=\bigl(a,a^{-1}xa,a^{-1}ya\bigr),\\
 d_3(a,x,y)&:=\bigl(x,a,a^{-1}ya\bigr).
\end{aligned}
\]
Define
\begin{equation}
d_\omega
:=
d_1^*(\omega)\,d_2^*(\omega)\,d_3^*(\omega)^{-1}
\in \Ocal(G^3)^\times.
\label{eq:universal-coproduct-regular-function}
\end{equation}
Write $d_\omega = \sum d_\omega^{(1)} \otimes d_\omega^{(2)} \otimes d_\omega^{(3)}$, and let $\tau:\Ocal(G)^{\otimes 2} \rightarrow \Ocal(G)^{\otimes 2}$ be the flip map. The universal coproduct cochain
$\Gamma_\omega^G:\kk[G]\to\Ocal(G)\otimes\Ocal(G)$ is given by
\begin{equation}
\label{eq:universal-Gamma-definition}
    \Gamma_\omega^G(u) =
    \tau\left(
       (u\otimes\id_{\Ocal(G)}\otimes\id_{\Ocal(G)})(d_\omega)
    \right)=
    \sum
    \left\langle
       d_\omega^{(1)},u
    \right\rangle
    d_\omega^{(3)}
       \otimes
    d_\omega^{(2)}.
\end{equation}
Equivalently,
\begin{equation*}
    \left\langle
       \Gamma_\omega^G(u),z\otimes w
    \right\rangle
       =
    \left\langle
       d_\omega,
       u\otimes w\otimes z
    \right\rangle,
    \qquad
    u,z,w\in \kk[G].
\end{equation*}
The flip in
\eqref{eq:universal-Gamma-definition} is forced by the convention that
the function-algebra factor of the double is
\(\Ocal(G)^{\cop}\). Below, we write $\Gamma_\omega^G(u) = \Gamma_\omega^G(u)^{(1)} \otimes \Gamma_\omega^G(u)^{(2)}$.

The normalization of \(\omega\) implies
\begin{align}
\label{eq:Theta-normalizations}
    \Theta_\omega^G(1,u)
       &=
    \Theta_\omega^G(u,1)
       =
    \varepsilon_{\kk[G]}(u)1_{\Ocal(G)},
\\
    \varepsilon_G\bigl(
       \Theta_\omega^G(u,v)
    \bigr)
       &=
    \varepsilon_{\kk[G]}(u)\varepsilon_{\kk[G]}(v), \notag\\
    \Gamma_\omega^G(1_{\kk[G]})
       &=
    1_{\Ocal(G)}\otimes1_{\Ocal(G)}, \notag\\
    (\varepsilon_G\otimes\id_{\Ocal(G)})
       \Gamma_\omega^G(u)
       &=
    (\id_{\Ocal(G)}\otimes\varepsilon_G)
       \Gamma_\omega^G(u)
       =
    \varepsilon_{\kk[G]}(u)1_{\Ocal(G)}. \notag
\end{align}
Both cochains are convolution invertible, and their convolution inverses
are obtained by replacing the corresponding universal regular
functions by their inverses. Namely, we have
\begin{align}
\label{eq:Theta-convolution-inverse}
    \bigl(\Theta_\omega^G\bigr)^{-1}(u,v)
       &=
    (\id_{\Ocal(G)}\otimes u\otimes v)(\beta_\omega^{-1}),
\\
\label{eq:Gamma-convolution-inverse}
    \bigl(\Gamma_\omega^G\bigr)^{-1}(u)
       &=
    \tau\left(
       (u\otimes\id_{\Ocal(G)}\otimes\id_{\Ocal(G)})
       (d_\omega^{-1})
    \right).
\end{align}

\subsubsection{Constant-group specialization}
Suppose that \(G\) is a {\bf constant} finite group. For
\(g,x,y\in G\), equation
\eqref{eq:universal-Theta-pairing} gives
\begin{equation}
\label{eq:Theta-constant-group}
\begin{aligned}
    \Theta_\omega^G(x,y)(g)
       &=
    \frac{
       \omega(g,x,y)
       \omega\bigl(
          x,y,y^{-1}x^{-1}gxy
       \bigr)
    }{
       \omega\bigl(
          x,x^{-1}gx,y
       \bigr)
    }=:\beta_g(x,y).
\end{aligned}
\end{equation}
On the other hand,
\eqref{eq:universal-coproduct-regular-function} becomes
\begin{equation*}
\begin{aligned}
    d_\omega(a,x,y)
       &=
    \frac{
       \omega(x,y,a)
       \omega\bigl(
          a,a^{-1}xa,a^{-1}ya
       \bigr)
    }{
       \omega\bigl(
          x,a,a^{-1}ya
       \bigr)
    }=:\gamma_a(x,y).
\end{aligned}
\end{equation*}
Thus,
\begin{equation*}
    \Gamma_\omega^G(a)(x,y)
       =
    \gamma_a(y,x).
\end{equation*}
For the delta-function basis
\(\{\delta_g\}_{g\in G}\subseteq\Ocal(G)\), the coproduct
\eqref{eq:twisted-double-coproduct-explicit} below therefore reads
\begin{equation*}
    \Delta_\omega(\delta_g\bowtie x)
       =
    \sum_{\substack{a,b\in G\\ab=g}}
       \gamma_x(a,b)
       (\delta_b\bowtie x)
       \otimes
       (\delta_a\bowtie x).
\end{equation*}

The functions $\beta_g(x,y)$ and $\gamma_a(x,y)$
are the standard correction functions for the twisted double
\cite[(14) and (16)]{NNW}. We also use $\beta_g(x,y)$ for
$\beta_\omega(g,x,y)$ on arbitrary group-scheme points. We also denote its restriction to
$C_G(g)\times C_G(g)$ by $\beta_g$, where $C_G(g)$ is the
scheme-theoretic centralizer.

\subsubsection{The quasi-Hopf algebra $D^{\omega}(G)$}
\label{subsubsec:double-structure}
Let $D^{\omega}(G) := \Ocal(G) \otimes \kk[G]$ as a vector space. We will write $a \bowtie u := a \otimes u$ for $a\in\Ocal(G)$ and $u\in\kk[G]$. We identify $\Ocal(G)$ and $\kk[G]$ with the subspaces $\Ocal(G)\bowtie1$ and $1\bowtie\kk[G]$, and we write
\[
 \omega=\sum\omega^{(1)}\otimes\omega^{(2)}\otimes\omega^{(3)},
 \qquad
 \bigl(\Gamma_\omega^G\bigr)^{-1}(u)
   =\bigl(\Gamma_\omega^G\bigr)^{-1}(u)^{(1)}
    \otimes\bigl(\Gamma_\omega^G\bigr)^{-1}(u)^{(2)},
\]
where $(\Gamma_\omega^G)^{-1}$ denotes the convolution inverse
in \eqref{eq:Gamma-convolution-inverse}. The identification
$u\mapsto1\bowtie u$ is linear and need not be multiplicative.
The quasitriangular quasi-Hopf structure on $D^\omega(G)$ is given
by the following formulas for $a,b\in\Ocal(G)$ and $u,v\in\kk[G]$.
\begin{description}
\item[Multiplication]
\begin{equation}
\label{eq:twisted-double-multiplication-explicit}
    (a\bowtie u)(b\bowtie v)
       =
    a\,
    (u_1\coadj b)\,
    \Theta_\omega^G(u_2,v_1)
       \bowtie
    u_3v_2.
\end{equation}
\item[Unit] $1_{D^\omega(G)}=1\bowtie1$ is a two-sided unit by the normalization \eqref{eq:Theta-normalizations}.
\item[Comultiplication]
\begin{equation}
\label{eq:twisted-double-coproduct-explicit}
    \Delta_\omega(a\bowtie u)
       =
    \left(
       \Gamma_\omega^G(u_1)^{(1)}a_2
          \bowtie u_2
    \right)
\otimes
    \left(
       \Gamma_\omega^G(u_1)^{(2)}a_1
          \bowtie u_3
    \right).
\end{equation}
\item[Counit]
$\varepsilon_\omega(a\bowtie u)=\varepsilon_G(a)\,\varepsilon_{\kk[G]}(u)$.
\item[Associator]
\begin{equation*}
 \Phi_\omega=\omega_{321}
   =\sum(\omega^{(3)}\bowtie1)\otimes(\omega^{(2)}\bowtie1)\otimes(\omega^{(1)}\bowtie1).
\end{equation*}
\item[Quasi-antipode]
We take $\alpha_{D^\omega(G)}=1\bowtie1$,
$\beta_{D^\omega(G)}=S_G(b_\omega)\bowtie1=b_\omega^{-1}\bowtie1$,
and $S_\omega=s_0^{-1}$, where $s_0$ is the linear bijection
\begin{equation}
\label{eq:twisted-double-antipode}
 \begin{aligned}
 s_0(a\bowtie u)
   &=(1\bowtie S_{\kk[G]}(u_1))
      \Bigl(\bigl(\Theta_\omega^G\bigr)^{-1}(u_2,S_{\kk[G]}(u_3))\\
   &\hspace{5em}{}\cdot
       S_G\bigl(a\,(\Gamma_\omega^G)^{-1}(u_4)^{(2)}\bigr)\,
       (\Gamma_\omega^G)^{-1}(u_4)^{(1)}\bowtie1\Bigr),
 \end{aligned}
\end{equation}
the product being taken in $D^\omega(G)$ and $(\Theta_\omega^G)^{-1}$ being the convolution inverse \eqref{eq:Theta-convolution-inverse}. In particular, $S_\omega(a\bowtie1)=S_G(a)\bowtie1$.
\item[$R$-matrix]
\begin{equation}
R_\omega
:=
\sum_{i\in\mathcal I}
(1\bowtie u_i)\otimes(f_i\bowtie1),
\label{eq:add-R-omega}
\end{equation}
where $\{u_i\}_{i\in\mathcal I}$ is a basis of $\kk[G]$ with dual basis $\{f_i\}_{i\in\mathcal I}\subseteq\Ocal(G)$. The inverse of $R_\omega$ has the basis-independent form
\begin{equation}
 R_\omega^{-1}=\sum_{i\in\mathcal I}\mathfrak j^{-1}(u_i)\otimes(f_i\bowtie1),
 \label{eq:add-R-inverse-intrinsic}
\end{equation}
where $\mathfrak j^{-1}$ is the convolution inverse of the canonical
cleaving map $\mathfrak j(u):=1\bowtie u$. Indeed, under the
algebra identification
\[
 \Hom_\kk(\kk[G],D^\omega(G))\cong D^\omega(G)\otimes\Ocal(G)
\]
with convolution on the left, $\mathfrak j$ corresponds to $R_\omega$,
with the second factor embedded by $f\mapsto f\bowtie1$.
To see invertibility directly, extend scalars and let $x$ be a
group-scheme point of $G$. By \eqref{eq:twisted-double-multiplication-explicit},
\[
 \mathfrak j(x)\mathfrak j(x^{-1})
   =\beta_\omega(-,x,x^{-1})\bowtie1 .
\]
This and the reverse product are units, so
$\mathfrak j(x)^{-1}=\mathfrak j(x^{-1})
(\beta_\omega(-,x,x^{-1})^{-1}\bowtie1)$.
Taking $x$ to be the universal point proves the claim.
\end{description}

\begin{remark}
\label{rem:cop-gauge-equivalent}
As mentioned above, the quasi-Hopf algebra $D^\omega(G)$ is the co-opposite of the twisted double of \cite{BP1}, which we will denote $\mathcal D_0$. That is, $\mathcal D_0=(D^\omega(G))^{\cop}$ has the same underlying algebra as our definition of $D^\omega(G)$, with $a\#u:=a\bowtie u$, and its remaining structure is
\begin{align*}
 \Delta_0(a\#u)
   &:=\tau\Delta_\omega(a\bowtie u)
     =\bigl(\Upsilon_\omega(u_1)^{(1)}a_1\#u_2\bigr)
        \otimes\bigl(\Upsilon_\omega(u_1)^{(2)}a_2\#u_3\bigr),\\
 \Phi_0&:=(\Phi_\omega^{-1})_{321}=\omega^{-1},\qquad
 \varepsilon_0:=\varepsilon_\omega,\qquad
 R_0:=(R_\omega)_{21}=\sum_i(f_i\#1)\otimes(1\#u_i),
\end{align*}
where $\Upsilon_\omega(u):=\Gamma_\omega^G(u)_{21}$, together with the quasi-antipode $(s_0,\alpha_0,\beta_0)$, where $s_0$ is \eqref{eq:twisted-double-antipode}, $\alpha_0:=1$ and $\beta_0:=b_\omega\#1$. Thus $S_\omega=s_0^{-1}$, $\alpha_{D^\omega(G)}=s_0^{-1}(\alpha_0)$ and $\beta_{D^\omega(G)}=s_0^{-1}(\beta_0)$.

The representation categories of these two quasitriangular
quasi-bialgebras are braided equivalent. In fact, the passage to
the co-opposite with $R$-matrix $R_{21}$ is a gauge transformation
by $R$. To see this, let $(H,\Delta,\Phi,R)$ be a quasitriangular quasi-bialgebra, and use the gauge convention
\[
 \begin{aligned}
 \Delta^F&:=F\Delta F^{-1},\qquad R^F:=F_{21}RF^{-1},\\
 \Phi^F&:=(1\otimes F)(\id\otimes\Delta)(F)\Phi
            (\Delta\otimes\id)(F^{-1})(F^{-1}\otimes1).
 \end{aligned}
\]
Twisting by $F=R$ gives
\begin{equation}
 \Delta^R=\Delta^{\cop},\qquad
 \Phi^R=\Phi_{321}^{-1},\qquad R^R=R_{21}.
 \label{eq:R-twist-is-copposite}
\end{equation}
Here the first and third identities follow immediately from quasitriangularity. For the second, we use leg notation, so that
$\Phi_{312}=\sum\Phi^{(2)}\otimes\Phi^{(3)}\otimes\Phi^{(1)}$
if $\Phi=\sum\Phi^{(1)}\otimes\Phi^{(2)}\otimes\Phi^{(3)}$.
The two hexagon identities give
\[
 \begin{aligned}
 (\Delta\otimes\id)(R)
    &=\Phi_{312}R_{13}\Phi_{132}^{-1}R_{23}\Phi_{123},\\
 (\id\otimes\Delta)(R)
    &=\Phi_{231}^{-1}R_{13}\Phi_{213}R_{12}\Phi_{123}^{-1}.
 \end{aligned}
\]
Their quasi-Yang--Baxter consequence is
\[
 R_{12}\Phi_{312}R_{13}\Phi_{132}^{-1}R_{23}\Phi_{123}
 =\Phi_{321}R_{23}\Phi_{231}^{-1}R_{13}\Phi_{213}R_{12}.
\]
Substitution in the gauge formula for $\Phi^R$, followed by cancellation, proves $\Phi^R=\Phi_{321}^{-1}$.

Now apply \eqref{eq:R-twist-is-copposite} to $\mathcal D_0$: the gauge transformation $\mathcal D_0^{R_0}$ has coproduct, associator and $R$-matrix precisely $\Delta_\omega$, $\Phi_\omega$ and $R_\omega$. Thus, as a quasitriangular quasi-bialgebra, $D^\omega(G)$ is exactly $\mathcal D_0^{R_0}$. The identity-on-modules functor $\mathcal F:\Rep(D^\omega(G))\to\Rep(\mathcal D_0)$ has tensor constraint
\[
 \mathcal F_2(M,N):
 \mathcal F(M)\otimes_{\Delta_0}\mathcal F(N)
 \longrightarrow
 \mathcal F(M\otimes_{\Delta_\omega}N),
 \qquad v\longmapsto R_0v.
\]
It is an intertwiner since $R_0\Delta_0(d)=\Delta_\omega(d)R_0$ for $d\in D^\omega(G)$. Thus it gives a braided tensor equivalence
\begin{equation}
 \Rep(D^\omega(G))\simeq\Rep(\mathcal D_0).
 \label{eq:cop-braided-equivalence}
\end{equation}

The chosen quasi-antipode of $D^\omega(G)$ need not equal the
gauge transform of the quasi-antipode of $\mathcal D_0$. A gauge transformation $F=\sum F^1\otimes F^2$, with $F^{-1}=\sum\overline F^1\otimes\overline F^2$, leaves the antipode map unchanged and replaces $(\alpha,\beta)$ by $\bigl(\sum S(\overline F^1)\alpha\overline F^2,\ \sum F^1\beta S(F^2)\bigr)$; see \cite[\S1]{Dr}. For $F=R_0$, using \eqref{eq:add-R-inverse-intrinsic}, this gives the quasi-antipode $(s_0,\alpha^R,\beta^R)$ of $(D^\omega(G),\Delta_\omega,\Phi_\omega)$, where
\[
 \alpha^R:=\sum_{i\in\mathcal I}\bigl(S_G(f_i)\bowtie1\bigr)\,\mathfrak j^{-1}(u_i),
 \qquad
 \beta^R:=\sum_{i\in\mathcal I}\bigl(f_ib_\omega\bowtie1\bigr)\,s_0(1\bowtie u_i).
\]
This triple differs from $(S_\omega,\alpha_{D^\omega(G)},\beta_{D^\omega(G)})$ already in the untwisted case: if $\omega=1$ and $G\neq1$ is a constant group, then $\alpha^R=\sum_{g\in G}\delta_g\bowtie g$ and $\beta^R=\sum_{g\in G}\delta_g\bowtie g^{-1}$, whereas $\alpha_{D^\omega(G)}=\beta_{D^\omega(G)}=1$.

This discrepancy does not affect the comparison of categories. Since $(S_\omega,\alpha_{D^\omega(G)},\beta_{D^\omega(G)})$ and $(s_0,\alpha^R,\beta^R)$ are quasi-antipodes of the same quasi-bialgebra, \cite[Proposition~1.1]{Dr} gives a unique unit $U\in D^\omega(G)$ with
\[
 S_\omega=U\,s_0(-)\,U^{-1},\qquad
 \alpha_{D^\omega(G)}=U\alpha^R,\qquad
 \beta_{D^\omega(G)}=\beta^RU^{-1},
\]
and $\alpha_{D^\omega(G)}=1$ forces $U=(\alpha^R)^{-1}$. For a module $M$, the isomorphism from its left dual defined by
$s_0,\alpha^R,\beta^R$ to that defined by $S_\omega,\alpha_{D^\omega(G)},\beta_{D^\omega(G)}$
is the transpose of the action of $U^{-1}$ on $M$. \qed
\end{remark}

\begin{proposition}
\label{prop:double-center-comparison}
There is a braided tensor equivalence
\begin{equation*}
 \Rep(D^\omega(G))\simeq
 \Z\bigl(\Coh(G,\omega^{-1})\bigr).
\end{equation*}
\end{proposition}

\begin{proof}
Regard $\omega$ as a normalized Sweedler $3$-cocycle on the
cocommutative Hopf algebra $\kk[G]$. By
\cite[Theorems~4.1 and~4.2]{BP2}, $\mathcal D_0$ from Remark~\ref{rem:cop-gauge-equivalent} is the twisted
quantum double associated with
\[
 (\Ocal(G),\Delta_G,\varepsilon_G,
       \omega^{-1},S_G,1,b_\omega).
\]
The representation category of this latter quasi-Hopf algebra is
$\Coh(G,\omega^{-1})$. The double--center construction is described
in \cite{PVO}. We specify our half-braiding convention here.
We use right half-braidings
\[
 c_Y^M:Y\otimes M\xrightarrow{\cong} M\otimes Y,
\]
and the center braiding from $(M,c^M)$ to $(N,c^N)$ is $c_M^N$.

Choose dual bases $\{u_i\}$ of $\kk[G]$ and $\{f_i\}$ of
$\Ocal(G)$. For a $\mathcal D_0$-module $M$, let
$\ell_M(u)m:=(1\#u)m$. Define
\[
 c_Y^M(y\otimes m)
   :=\sum_i\ell_M(u_i)m\otimes f_i y,
 \qquad Y\in\Coh(G,\omega^{-1}).
\]
To check $\Ocal(G)$-linearity, take $Y=\Ocal(G)$ and evaluate
the function factor at the universal point $x$ of $G$.
Writing $\rho$ for the action of functions on $M$ and extending
scalars to the coordinate algebra of the parameter $x$, we obtain
\[
 \ell_M(x)\rho(f(x\,{-}))=\rho(f({-}\,x))\ell_M(x)
 \qquad (f\in\Ocal(G)).
\]
Here $f(x\,{-})$ and $f({-}\,x)$ denote $t\mapsto f(xt)$ and
$t\mapsto f(tx)$, respectively. Since left translation is invertible,
this is equivalent to
$\ell_M(x)\rho(f)=\rho(f(x^{-1}({-})x))\ell_M(x)$.
Pairing in the $x$-variable gives exactly the cross relation in
\eqref{eq:twisted-double-multiplication-explicit}.

Write $a$ for the associativity
constraint of $\Coh(G,\omega^{-1})$. By naturality in $X$ and $Y$,
it suffices to check the half-braiding hexagon for
$X=Y=\Ocal(G)$ with the regular module structure, evaluated on
$(1\otimes1)\otimes m$. Indeed, for any vector $y$ in an
$\Ocal(G)$-module $Y$, the map $\Ocal(G)\to Y$, $b\mapsto by$,
is a module morphism. This reduces the calculation to an identity
in $\End_\kk(M)\otimes\Ocal(G)\otimes\Ocal(G)$.
The right-half-braiding hexagon is
\[
 c_{X\otimes Y}^M
   =a_{M,X,Y}(c_X^M\otimes\id_Y)a_{X,M,Y}^{-1}
       (\id_X\otimes c_Y^M)a_{X,Y,M}.
\]
Its scalar correction, on the scheme of composable conjugation
arrows, is
\[
 \frac{\omega^{-1}(x,y,k)\,
       \omega^{-1}(xyk(xy)^{-1},x,y)}
      {\omega^{-1}(x,yky^{-1},y)}
   =\beta_\omega(xyk(xy)^{-1},x,y)^{-1}.
\]
Here $k,x,y$ are universal points, so the equality is an identity
of regular functions on $G^3$. The cross relation just proved
moves the coefficient from the input variable $k$ to the output
variable $xyk(xy)^{-1}$. Thus the hexagon reads
\[
 \ell_M(xy)=
 \rho\bigl(\beta_\omega(-,x,y)^{-1}\bigr)\ell_M(x)\ell_M(y).
\]
Multiplying on the left by $\rho(\beta_\omega(-,x,y))$ and
contracting the $x,y$ variables with distributions shows that the
hexagon is equivalent to
\[
 \ell_M(u)\ell_M(v)
   =\sum\Theta_\omega^G(u_1,v_1)\ell_M(u_2v_2),
 \qquad u,v\in\kk[G],
\]
where the function $\Theta_\omega^G(u_1,v_1)$ acts on $M$.
Thus the calculation applies also to nonreduced $G$.
The maps $c_Y^M$ are invertible, with
\[
 (c_Y^M)^{-1}(m\otimes y)
   =\sum_i f_i y\otimes\ell_M^{-1}(u_i)m,
\]
where $\ell_M^{-1}$ is the convolution inverse of $\ell_M$, obtained
by letting $\mathfrak j^{-1}$ act on $M$.
Conversely, for a right half-braiding on an
$\Ocal(G)$-module $M$, define
\[
 \ell_M(u)m
   :=(\id_M\otimes u)c_{\Ocal(G)}^M(1\otimes m),
 \qquad u\in\kk[G].
\]
Naturality with respect to the module maps
$\Ocal(G)\to Y$, $b\mapsto by$, recovers the displayed formula for
every $c_Y^M$. The unit condition gives $\ell_M(1)=\id_M$,
$\Ocal(G)$-linearity gives the cross relation, and the hexagon gives
the displayed multiplication identity. Hence
$(b\#u)m:=b\ell_M(u)m$ defines a $\mathcal D_0$-module structure.
These two constructions are inverse on objects. Moreover, a linear
map is $\mathcal D_0$-linear if and only if it is $\Ocal(G)$-linear
and intertwines the half-braidings, so they are inverse on morphisms
as well.

The tensor product of right half-braidings gives the coproduct
$\Delta_0$ in Remark~\ref{rem:cop-gauge-equivalent}. Explicitly,
\[
 c_X^{M\otimes N}
  =a_{M,N,X}^{-1}(\id_M\otimes c_X^N)a_{M,X,N}
       (c_X^M\otimes\id_N)a_{X,M,N}^{-1}.
\]
Its correction on universal points $x,k,h$ is
\[
 \frac{\omega^{-1}(xkx^{-1},x,h)}
      {\omega^{-1}(x,k,h)\,
       \omega^{-1}(xkx^{-1},xhx^{-1},x)}
   =d_\omega(x,xkx^{-1},xhx^{-1}).
\]
As above, this calculation can be made on the regular module
$X=\Ocal(G)$ and on $1\otimes(m\otimes n)$.
Contracting the identity gives
\[
 \ell_{M\otimes N}(u)
   =\Upsilon_\omega(u_1)^{(1)}\ell_M(u_2)
       \otimes\Upsilon_\omega(u_1)^{(2)}\ell_N(u_3),
\]
where the factors from $\Ocal(G)$ act on $M$ and $N$, respectively,
and $\Upsilon_\omega$ is the contraction of $d_\omega$ without the
flip. This is precisely the action induced by $\Delta_0$.
The underlying $\Ocal(G)$-module tensor products and associativity
constraints also agree, so the equivalence has identity tensor and
unit constraints. Finally,
\[
 c_M^N(m\otimes n)
   =\sum_i(1\#u_i)n\otimes(f_i\#1)m
   =\tau R_0(m\otimes n).
\]
Thus this is a braided tensor equivalence
$\Rep(\mathcal D_0)\simeq\Z(\Coh(G,\omega^{-1}))$.
Composing with \eqref{eq:cop-braided-equivalence} proves the claim.
\end{proof}

When $\omega=1$, all cocycle corrections are trivial, and $D^\omega(G)$ recovers the corresponding co-opposite realization of the ordinary
Drinfeld double. By Proposition~\ref{prop:double-center-comparison}, its representation category is braided equivalent
to the usual untwisted center.

\begin{remark}
\label{rem:parameter-transport-dictionary}
We keep $\omega$ as the parameter of $\Theta_\omega^G$,
$\Gamma_\omega^G$, and the $\omega$-bicharacters. When applying a
result formulated for $\Z(\Coh(G,\eta))$, we therefore take
$\eta=\omega^{-1}$. In particular, the forward conjugation-transport
multiplier in \cite[Proposition~7.1 and (7.1)]{GS} becomes
$\beta_{\omega^{-1}}=\beta_\omega^{-1}$.
Writing $C_a(z)$ for the operator on the pulled-back sheaf
from $z$ to $aza^{-1}$, forward transport for right conjugation
at $y$ is $C_a(a^{-1}ya)^{-1}$. Thus the left-module operators
have multiplication multiplier $\beta_\omega$, and their
stabilizer algebra is exactly $\kk^{\beta_g}[G_g]$ as defined in
\S\ref{subsec:ambient-orbits}.
Since inversion permutes normalized $3$-cocycles, this convention
covers every twisted center.

The computation on universal points in the proof of
Proposition~\ref{prop:double-center-comparison} establishes this
dictionary in coordinate algebras, including when $G$ is nonreduced. \qed
\end{remark}

Consider the scheme morphism
\[
d:G\times G\rightarrow G^3,
\qquad
d(g,h)=(ghg^{-1},g,g^{-1}),
\]
and use the universal cocycle correction $\beta_\omega\in\Ocal(G^3)^\times$
from \eqref{eq:universal-beta} to define
\begin{equation*}
c_\omega
:=
d^*(\beta_\omega^{-1})
\in
\Ocal(G^2)^\times.
\end{equation*}

\begin{example}
If $G$ is a {\bf constant} finite group scheme, we have
$c_\omega(g,h)=
\beta_{ghg^{-1}}(g,g^{-1})^{-1}$,
and using the explicit formula for $\beta_\omega$, one obtains
\[
    c_\omega(g,h)
    =
    \frac{
      \omega(g,h,g^{-1})
    }{
      \omega(ghg^{-1},g,g^{-1})
      \omega(g,g^{-1},ghg^{-1})
    }.
\]

Moreover, in this case we can take $u_g=g$ and $f_g=\delta_g$, $g\in G$. Then
\[
R_\omega
=
\sum_{g\in G}
(1\bowtie g)\otimes(\delta_g\bowtie1)
\]
and
\begin{equation*}
R_\omega^{-1}
=
\sum_{g,h\in G}
\beta_{ghg^{-1}}(g,g^{-1})^{-1}
(\delta_h\bowtie g^{-1})
\otimes
(\delta_g\bowtie1).
\end{equation*}
Equivalently,
\begin{equation*}
R_\omega^{-1}
=
\sum_{g,h\in G}
\frac{
\omega(g,h,g^{-1})
}{
\omega(ghg^{-1},g,g^{-1})
\omega(g,g^{-1},ghg^{-1})
}
(\delta_h\bowtie g^{-1})
\otimes
(\delta_g\bowtie1).
\end{equation*}
When $\omega=1$, the correction factor is $1$, so one recovers the
usual inverse of $R$. \qed
\end{example}

\subsection{Conjugation coherence identities}

For the equivariance calculation we use two normalized invertible cochains $\eta_\omega,\nu_\omega\in\Ocal(G^3)^\times$. Their compatibility identities are recorded in Lemma~\ref{lem:scheme-theoretic-cocycle-identities}.  Define scheme morphisms $e_i,n_i:G^3\to G^3$ by
\[
\begin{aligned}
 e_1(a,x,y)&:=(x,y,a),&
 n_1(a,x,y)&:=(axa^{-1},aya^{-1},a),\\
 e_2(a,x,y)&:=(xyay^{-1}x^{-1},x,y),&
 n_2(a,x,y)&:=(a,x,y),\\
 e_3(a,x,y)&:=(x,yay^{-1},y),&
 n_3(a,x,y)&:=(axa^{-1},a,y).
\end{aligned}
\]
Their comorphisms are again obtained solely from $\Delta$ and $S$.  Let
\begin{equation}
\eta_\omega
:=e_1^*(\omega)e_2^*(\omega)e_3^*(\omega)^{-1}
\in (\Ocal(G)^{\otimes3})^\times,
\label{eq:eta-hopf}
\end{equation}
and
\begin{equation}
\nu_\omega
:=n_1^*(\omega)n_2^*(\omega)n_3^*(\omega)^{-1}
\in (\Ocal(G)^{\otimes3})^\times.
\label{eq:nu-hopf}
\end{equation}
For a constant group these are the functions in \cite[(15) and (17)]{NNW},
\[
\eta_\omega(a,x,y)=
\frac{\omega(x,y,a)\omega(xyay^{-1}x^{-1},x,y)}
{\omega(x,yay^{-1},y)},
\qquad
\nu_\omega(a,x,y)=
\frac{\omega(axa^{-1},aya^{-1},a)\omega(a,x,y)}
{\omega(axa^{-1},a,y)}.
\]

Let \(T\) be any finite \(\kk\)-scheme. If
$a_1,\ldots,a_n:T\rightarrow G$
are scheme morphisms and \(f\in\Ocal(G^n)^\times\), write
\[
    f[a_1,\ldots,a_n]
       :=
    (a_1,\ldots,a_n)^*(f)
       \in
    \Ocal(T)^\times.
\]
Products, inverses, and conjugates of the \(a_i\) below are formed
using the multiplication and inversion morphisms of \(G\).

Define morphisms $\delta_i:G^4\rightarrow G^3$ by the following
formulas on the universal point $g=(g_1,g_2,g_3,g_4)$,
\[
\begin{aligned}
 \delta_0(g)&:=(g_2,g_3,g_4),&
 \delta_1(g)&:=(g_1,g_2g_3,g_4),&
 \delta_2(g)&:=(g_1,g_2,g_3),\\
 \delta_3(g)&:=(g_1g_2,g_3,g_4),&
 \delta_4(g)&:=(g_1,g_2,g_3g_4).
\end{aligned}
\]
Set
\begin{equation*}
\tag{C0}\label{eq:identity-C0}
    \mathfrak C_\omega
       :=
    \delta_0^*(\omega)
    \delta_1^*(\omega)
    \delta_2^*(\omega)
    \bigl(\delta_3^*(\omega)\bigr)^{-1}
    \bigl(\delta_4^*(\omega)\bigr)^{-1}
       \in
    \Ocal(G^4)^\times.
\end{equation*}
The Hopf-algebraic cocycle identity \eqref{eq:3cocycle-hopf} says precisely that
$\mathfrak C_\omega=1$.

\begin{lemma}
\label{lem:scheme-theoretic-cocycle-identities}
Let \(T\) be a finite \(\kk\)-scheme. The following hold in the unit group
\(\Ocal(T)^\times\):

\begin{enumerate}
\item
For arbitrary scheme morphisms
$a,b,r,s:T\rightarrow G$,
one has
\begin{equation*}
\tag{C1}\label{eq:identity-C1}
 \frac{\nu_\omega[ab,r,s]}
      {\nu_\omega[a,brb^{-1},bsb^{-1}]\,\nu_\omega[b,r,s]}
 =
 \frac{\eta_\omega[r,a,b]\,\eta_\omega[s,a,b]}
      {\eta_\omega[rs,a,b]}.
\end{equation*}

\item
Suppose that
$x,h,k:T\rightarrow G$ satisfy
$hk=kh$ as scheme morphisms \(T\to G\).  Then
\begin{equation*}
\tag{C2}\label{eq:identity-C2}
 \frac{\nu_\omega[x,h,k]}{\nu_\omega[x,k,h]}
 =
 \frac{\beta_\omega[xhx^{-1},x,x^{-1}]}
      {
       \beta_\omega[xhx^{-1},x,k]\,
       \beta_\omega[xhx^{-1},xk,x^{-1}]
      }.
\end{equation*}

\item
Under the commutativity hypothesis of (2), we have
\begin{equation*}
\tag{C3}\label{eq:identity-C3}
 \frac{
   \nu_\omega[x,x^{-1}hx,x^{-1}kx]
 }{
   \nu_\omega[x,x^{-1}kx,x^{-1}hx]
 }
 =
 \frac{
   \nu_\omega[x^{-1},k,h]
 }{
   \nu_\omega[x^{-1},h,k]
 }.
\end{equation*}
\end{enumerate}
\end{lemma}

\begin{proof}
We emphasize that every calculation below takes place in a coordinate
algebra.

For \eqref{eq:identity-C1}, write $r'=brb^{-1}$, $s'=bsb^{-1}$,
$r''=ar'a^{-1}$ and $s''=as'a^{-1}$. Expanding the cochains from
\eqref{eq:eta-hopf} and \eqref{eq:nu-hopf} and collecting the
factors of $\omega$ as in \eqref{eq:identity-C0} gives
\begin{align*}
 &\frac{\nu_\omega[ab,r,s]\,\eta_\omega[rs,a,b]}
 {\nu_\omega[a,r',s']\,\nu_\omega[b,r,s]\,\eta_\omega[r,a,b]\,\eta_\omega[s,a,b]}\\
 &\quad =
 \frac{\mathfrak C_\omega[r'',a,s',b]\,
       \mathfrak C_\omega[a,r',b,s]}
      {\mathfrak C_\omega[a,r',s',b]\,
       \mathfrak C_\omega[r'',a,b,s]\,
       \mathfrak C_\omega[r'',s'',a,b]\,
       \mathfrak C_\omega[a,b,r,s]} .
\end{align*}
Since each factor on the right is the pullback of
\(\mathfrak C_\omega=1\), the quotient is \(1\),
which proves \eqref{eq:identity-C1}.

We next prove \eqref{eq:identity-C2}.  Substituting the definitions of
\(\beta_\omega\) and \(\nu_\omega\), using \(hk=kh\), and deleting the factors in
which one argument of \(\omega\) is the identity element, which are
equal to \(1\) by the normalization \eqref{eq:3cocycle-normalization}, gives
\begin{align*}
&
 \frac{\nu_\omega[x,h,k]}{\nu_\omega[x,k,h]}
 \frac{
   \beta_\omega[xhx^{-1},x,k]\,
   \beta_\omega[xhx^{-1},xk,x^{-1}]
 }{
   \beta_\omega[xhx^{-1},x,x^{-1}]
 }
\\
&\qquad =
 \mathfrak C_\omega
 \bigl[
xkx^{-1},
    x,
    h,
    x^{-1}
 \bigr]
\times
 \mathfrak C_\omega
 \bigl[
xkx^{-1},
xhx^{-1},
    x,
    x^{-1}
 \bigr]^{-1}
\\
&\qquad\qquad{}\times
 \mathfrak C_\omega
 \bigl[
xhx^{-1},
xkx^{-1},
    x,
    x^{-1}
 \bigr]
\times
 \mathfrak C_\omega
 \bigl[
xkx^{-1},
    x,
    x^{-1},
xhx^{-1}
 \bigr]^{-1}.
\end{align*}
Again every factor on the right is \(1\).  This proves
\eqref{eq:identity-C2}.

Finally, apply \eqref{eq:identity-C1} with
$a=x$, $b=x^{-1}$, $r=h$, and $s=k$.
The normalization of \(\omega\) implies
$\nu_\omega[1,h,k]=1$,
and hence \eqref{eq:identity-C1} gives
\begin{equation*}
\tag{C4}\label{eq:identity-C4}
 \nu_\omega[x,x^{-1}hx,x^{-1}kx]\,
 \nu_\omega[x^{-1},h,k]
 =
 \frac{
   \eta_\omega[hk,x,x^{-1}]
 }{
   \eta_\omega[h,x,x^{-1}]\,
   \eta_\omega[k,x,x^{-1}]
 }.
\end{equation*}
Interchanging \(h\) and \(k\) gives
\begin{equation*}
\tag{C5}\label{eq:identity-C5}
 \nu_\omega[x,x^{-1}kx,x^{-1}hx]\,
 \nu_\omega[x^{-1},k,h]
 =
 \frac{
   \eta_\omega[kh,x,x^{-1}]
 }{
   \eta_\omega[k,x,x^{-1}]\,
   \eta_\omega[h,x,x^{-1}]
 }.
\end{equation*}
Since \(hk=kh\) as morphisms \(T\to G\), the right-hand sides of
\eqref{eq:identity-C4} and \eqref{eq:identity-C5} are equal. Dividing the two
identities gives \eqref{eq:identity-C3}.
\end{proof}

\subsection{Cleft data}
\label{subsec:cleft-data}
Let \(L\subseteq G\) be a closed normal subgroup scheme, and let
\[
    q_L:\Ocal(G)\twoheadrightarrow\Ocal(L),
    \qquad
    \pi_L:\kk[G]\twoheadrightarrow\kk[G/L]
\]
be the canonical surjective Hopf algebra maps.

Choose a unital linear section
$\mu_L:\Ocal(L)\hookrightarrow\Ocal(G)$ of $q_L$. It automatically preserves
the counit, since $\varepsilon_G=\varepsilon_Lq_L$. For the group-algebra exact sequence choose the
normalized (that is, unital and counital) convolution-invertible right $\kk[G/L]$-colinear cleft
section $\gamma_L:\kk[G/L]\hookrightarrow\kk[G]$ of the ordinary cleft
construction in \cite{AG}. Thus we have
\[
 q_L\mu_L=\id,\qquad \pi_L\gamma_L=\id,\qquad
 (\id\otimes\pi_L)\Delta_{\kk[G]}\gamma_L
      =(\gamma_L\otimes\id)\Delta_{\kk[G/L]}.
\]
We also choose $\gamma_L$ to send grouplike elements to grouplike
lifts. To see that this is possible, let $\gamma_0:\kk[G/L]\to\kk[G]$ be a normalized,
convolution-invertible, right $\kk[G/L]$-colinear section of $\pi_L$
before imposing the additional grouplike normalization. For each
$g\in (G/L)(\kk)$, choose $s(g)\in G(\kk)$ with
$\pi_L(s(g))=g$ and $s(1)=1$. Such lifts exist since
the finite faithfully flat map $G\to G/L$ is surjective on closed
points over the algebraically closed field $\kk$.
Since $\gamma_0$ is convolution invertible, $\gamma_0(g)$ is a unit.
Let $r_g:=s(g)\gamma_0(g)^{-1}$. The quotient coaction
$\rho_{\kk[G]}:=(\id\otimes\pi_L)\Delta_{\kk[G]}$
is multiplicative, so
\[
 \rho_{\kk[G]}(r_g)=r_g\otimes1,\qquad
 \rho_{\kk[G]}(r_g^{-1})=r_g^{-1}\otimes1.
\]
Since the coinvariants are $\kk[L]$, it follows that
$r_g\in \kk[L]^\times$, $r_1=1$, and $\varepsilon_{\kk[L]}(r_g)=1$.
Extend $g\mapsto r_g$ from the span of the grouplike elements of
$\kk[G/L]$ to a linear map
\[
 r:\kk[G/L]\longrightarrow\kk[L]
\]
satisfying $r(1)=1$ and
$\varepsilon_{\kk[L]}r=\varepsilon_{\kk[G/L]}$.
Such an extension exists by extending a basis and choosing values
with the prescribed counits. By Takeuchi's criterion \cite[Lemma~5.2.10]{Mo}, a map from a coalgebra is convolution invertible if and only if its restriction to the coradical is.
Since $\kk[G/L]$ is cocommutative and $\kk$ is algebraically closed, the coradical of $\kk[G/L]$ is spanned by its grouplikes.
Therefore $r$ is invertible. Define
\[
 \gamma_L:=r*\gamma_0,\qquad
 \gamma_L(x)=r(x_1)\gamma_0(x_2),\quad x\in\kk[G/L].
\]
Then
\[
 \gamma_L(1)=1,\quad \varepsilon_{\kk[G]}\gamma_L=\varepsilon_{\kk[G/L]},
 \quad \pi_L\gamma_L=\id_{\kk[G/L]},\quad \gamma_L(g)=s(g),
\]
and
\[
 (\id_{\kk[G]}\otimes\pi_L)\Delta_{\kk[G]}(\gamma_L(x))
   =r(x_1)\gamma_0(x_2)\otimes x_3
   =\gamma_L(x_1)\otimes x_2.
\]
Hence $\gamma_L$ is the required normalized right $\kk[G/L]$-colinear cleft
section.

Define
\begin{equation}
\label{eq:cleft-eta}
    \eta_L(u)
       :=
    u_1\gamma_L^{-1}\bigl(\pi_L(u_2)\bigr)
       \in \kk[L],\qquad u\in\kk[G].
\end{equation}
Then
\begin{equation*}
    u
      =
    \eta_L(u_1)\gamma_L\bigl(\pi_L(u_2)\bigr),
    \qquad
    u\in\kk[G].
\end{equation*}
Indeed, colinearity gives
$\rho_{\kk[G]}(\gamma_L^{-1}(x))=
\gamma_L^{-1}(x_2)\otimes S_{\kk[G/L]}(x_1)$
by taking convolution inverses. Hence
$\rho_{\kk[G]}(\eta_L(u))=\eta_L(u)\otimes1$, as required in
\eqref{eq:cleft-eta}. The factorization follows by convolution
with $\gamma_L\pi_L$.

\subsection{Invariant bicharacter triples}
\label{subsec:triple}
We now introduce the triples $(K,H,B)$ that classify the quasi-Hopf quotients of $D^\omega(G)$ in Theorem~\ref{thm:quotient-classification}.

\subsubsection{Restricted correction maps}
Let \(K,H\subseteq G\) be closed normal subgroup schemes
which centralize one another. Restricting the universal correction
\(\beta_\omega\in\Ocal(G^3)^\times\) from~\eqref{eq:universal-beta} defines
convolution-invertible maps
\[
    \Theta_\omega^{K,H}:
       \kk[H]\otimes\kk[H]
       \rightarrow\Ocal(K),\qquad
    \Lambda_\omega^{K,H}:
       \kk[H]
       \rightarrow\Ocal(K)\otimes\Ocal(K),
\]
characterized by
\begin{equation}
\label{eq:restricted-correction-maps}
\begin{aligned}
 \left\langle
    \Theta_\omega^{K,H}(v,w),z
 \right\rangle
    &=
 \left\langle
    \beta_\omega,z\otimes v\otimes w
 \right\rangle
    ,
\\
 \left\langle
    \Lambda_\omega^{K,H}(v),z_1\otimes z_2
 \right\rangle
    &=
 \left\langle
    \beta_\omega,v\otimes z_1\otimes z_2
 \right\rangle
    ,
\end{aligned}
\end{equation}
for \(v,w\in\kk[H]\) and \(z,z_1,z_2\in\kk[K]\).
We suppress the superscript \(K,H\) whenever there is no possibility of confusion.

Let
$\iota_K:K\hookrightarrow G$ and $\iota_H:H\hookrightarrow G$
be the inclusions. Since \(K\) and \(H\) centralize each other, conjugation of \(H\) by \(K\) is trivial, and
the definitions give the identity
\begin{equation}
\label{eq:beta-gamma-centralizing-restriction}
    (\iota_H\times\iota_K\times\iota_K)^*
       (d_\omega)
       =
    (\iota_H\times\iota_K\times\iota_K)^*
       (\beta_\omega)
\end{equation}
in $\Ocal(H\times K\times K)^\times$.
Indeed, on arbitrary scheme-valued points both sides evaluate to
\[
    \frac{
       \omega(k_1,k_2,h)
       \omega(h,k_1,k_2)
    }{
       \omega(k_1,h,k_2)
    },
    \qquad
    h\in H(A),\qquad k_1,k_2\in K(A).
\]

It follows that the restricted cochains \eqref{eq:restricted-correction-maps} satisfy
\begin{equation}
\label{eq:universal-restriction-identities}
\begin{aligned}
    q_K\bigl(
       \Theta_\omega^G(v,w)
    \bigr)
       &=
    \Theta_\omega^{K,H}(v,w),
\\
    (q_K\otimes q_K)
       \bigl(
          \Gamma_\omega^G(v)
       \bigr)
       &=
    \Lambda_\omega^{K,H}(v)_{21},
\end{aligned}
\qquad
    v,w\in\kk[H].
\end{equation}
More explicitly, for \(z,z_1,z_2\in\kk[K]\), we have
\begin{align*}
 \left\langle
    q_K\bigl(
       \Theta_\omega^G(v,w)
    \bigr),z
 \right\rangle
   &=
 \left\langle
    \beta_\omega,z\otimes v\otimes w
 \right\rangle
=
 \left\langle
    \Theta_\omega^{K,H}(v,w),z
 \right\rangle,
\end{align*}
and
\begin{align*}
 &\left\langle
    (q_K\otimes q_K)
       \bigl(\Gamma_\omega^G(v)\bigr),
    z_1\otimes z_2
 \right\rangle
=
 \left\langle
    d_\omega,
    v\otimes z_2\otimes z_1
 \right\rangle
\\
 &\qquad =
 \left\langle
    \beta_\omega,
    v\otimes z_2\otimes z_1
 \right\rangle
=
 \left\langle
    \Lambda_\omega^{K,H}(v)_{21},
    z_1\otimes z_2
 \right\rangle.
\end{align*}

\subsubsection{\texorpdfstring{$\omega$-bicharacters}{omega-bicharacters}}
We use the natural identification
\[
 \Hom_{\kk}\bigl(\kk[H],\Ocal(K)\bigr)
 \cong
 \Ocal(K)\otimes\Ocal(H)
 =
 \Ocal(K\times H).
\]
Thus, a convolution-invertible linear map
\[
    B:\kk[H]\rightarrow\Ocal(K)
\]
will also be regarded as an invertible regular function
$B\in\Ocal(K\times H)^\times$.
For distributions $z\in\kk[K]$ and $v\in\kk[H]$, the pairing is
\[
 \langle B(v),z\rangle=\langle B,z\otimes v\rangle.
\]
We write $B(k,h)$ for evaluation on group-scheme points, including
universal points over coordinate algebras. Inverses of $B$ mean
inversion in $\Ocal(K\times H)^\times$, equivalently convolution
inversion of the linear map $B$. They do not mean reciprocals of
contractions with arbitrary distributions.

A normalized {\bf \(\omega\)-bicharacter} on \(K\times H\) is a
convolution-invertible map \(B\) satisfying
\[
    B(1)=1,
    \qquad
    \varepsilon_K\circ B=\varepsilon_{\kk[H]},
\]
and
\begin{equation}
\label{eq:omega-bicharacter}
\begin{aligned}
 B(vw)
   &=
 \bigl(\Theta_\omega^{K,H}\bigr)^{-1}(v_1,w_1)
 B(v_2)B(w_2),
\\
 \Delta_K(B(v))
   &=
 \bigl(B(v_1)\otimes B(v_3)\bigr)
 \Lambda_\omega^{K,H}(v_2),
\end{aligned}
\qquad
v,w\in\kk[H],
\end{equation}
where
\(\bigl(\Theta_\omega^{K,H}\bigr)^{-1}\) denotes the
convolution inverse of \(\Theta_\omega^{K,H}\).
If \(G\) is a {\bf constant} finite group, these identities become
\[
\begin{aligned}
 B(k,hh')
   &=
 \beta_k(h,h')^{-1}B(k,h)B(k,h'),
\\
 B(kk',h)
   &=
 \beta_h(k,k')B(k,h)B(k',h),
\end{aligned}
\]
for \(k,k'\in K\) and \(h,h'\in H\).

\subsubsection{Twisted conjugation equivariance}
Define morphisms of finite schemes
\[
    \rho_1,\rho_2:K\times G\times H\rightarrow K\times H
\]
by
\[
    \rho_1(k,x,h):=(x^{-1}kx,h),
    \qquad
    \rho_2(k,x,h):=(k,xhx^{-1}).
\]
These morphisms are well defined since \(K\) and \(H\) are normal
in \(G\).

Also define
\[
    \xi_1,\xi_2,\xi_3:
       K\times G\times H\rightarrow G^3
\]
by
\[\xi_1(k,x,h):=(k,x,h),\qquad
    \xi_2(k,x,h):=(k,xh,x^{-1}),\qquad\xi_3(k,x,h):=(k,x,x^{-1}).\]
Set
\[
    \Xi_\omega^{K,H}
       :=
    \xi_1^*(\beta_\omega)\,
    \xi_2^*(\beta_\omega)\,
    \bigl(\xi_3^*(\beta_\omega)\bigr)^{-1}
       \in
    \Ocal(K\times G\times H)^\times.
\]
We say that \(B\) is {\bf \(G\)-invariant} if
\begin{equation}
\label{eq:twisted-equivariance}
    \rho_1^*(B)
       =
    \Xi_\omega^{K,H}\,\rho_2^*(B)
\qquad
\text{in }
\Ocal(K\times G\times H)^\times.
\end{equation}

There is an equivalent form which exhibits the symmetry between
\(K\) and \(H\).  Define
\[
    \widetilde\rho_1,\widetilde\rho_2:
       K\times G\times H\rightarrow K\times H
\]
by
\[
    \widetilde\rho_1(k,y,h):=(k,y^{-1}hy),
    \qquad
    \widetilde\rho_2(k,y,h):=(yky^{-1},h),
\]
and define
\[
    \zeta_1,\zeta_2,\zeta_3:
       K\times G\times H\rightarrow G^3
\]
by
\[\zeta_1(k,y,h):=(h,y,y^{-1}),\qquad
    \zeta_2(k,y,h):=(h,y,k),\qquad\zeta_3(k,y,h):=(h,yk,y^{-1}).\]
Set
\[
    \widetilde\Xi_\omega^{K,H}
       :=
    \zeta_1^*(\beta_\omega)\,
    \bigl(\zeta_2^*(\beta_\omega)\bigr)^{-1}
    \bigl(\zeta_3^*(\beta_\omega)\bigr)^{-1}.
\]
The alternative equivariance condition is
\begin{equation}
\label{eq:twisted-equivariance-symmetric}
    \widetilde\rho_1^*(B)
       =
    \widetilde\Xi_\omega^{K,H}\,
    \widetilde\rho_2^*(B).
\end{equation}

\begin{lemma}
\eqref{eq:twisted-equivariance} is equivalent to \eqref{eq:twisted-equivariance-symmetric}
as an identity of regular functions.
\end{lemma}

\begin{proof}
Set
$X:=K\times G\times H$,
and write $k,y,h:X\rightarrow G$
for the morphisms obtained from the three projections and the
inclusions \(K,H\hookrightarrow G\).  Since \(K\) and \(H\) are normal,
the conjugates
\[
yky^{-1}:X\rightarrow G,
    \qquad
    y^{-1}hy:X\rightarrow G
\]
factor through \(K\) and \(H\), respectively. Since \(K\) and \(H\)
centralize one another, the following are equalities of morphisms
\(X\to G\):
\begin{equation*}
\tag{E1}\label{eq:identity-E1}
kh=hk,\qquad
    (yky^{-1})h=h(yky^{-1}),\qquad
    k(y^{-1}hy)=(y^{-1}hy)k.
\end{equation*}
Thus every application of
Lemma~\ref{lem:scheme-theoretic-cocycle-identities} in this proof
is scheme-theoretically valid.

Apply \eqref{eq:identity-C2} with
$x=y^{-1}$, $h'=yky^{-1}$, and $k'=h$.
The first commutativity identity needed here follows from
\eqref{eq:identity-E1}.  We obtain, in \(\Ocal(X)^\times\),
\begin{equation*}
\tag{E2}\label{eq:identity-E2}
 \frac{
   \beta_\omega[k,y^{-1},y]
 }{
   \beta_\omega[k,y^{-1},h]\,
   \beta_\omega[k,y^{-1}h,y]
 }
 =
 \frac{
   \nu_\omega[y^{-1},yky^{-1},h]
 }{
   \nu_\omega[y^{-1},h,yky^{-1}]
 }.
\end{equation*}

Next apply \eqref{eq:identity-C2} with
$x=y$, $h'=y^{-1}hy$ and $k'=k$ to get
\begin{equation*}
\tag{E3}\label{eq:identity-E3}
 \frac{
   \beta_\omega[h,y,y^{-1}]
 }{
   \beta_\omega[h,y,k]\,
   \beta_\omega[h,yk,y^{-1}]
 }
 =
 \frac{
   \nu_\omega[y,y^{-1}hy,k]
 }{
   \nu_\omega[y,k,y^{-1}hy]
 }.
\end{equation*}

Finally, apply \eqref{eq:identity-C3} with
$x=y$, $h'=yky^{-1}$ and
$k'=h$ to obtain
\begin{equation*}
\tag{E4}\label{eq:identity-E4}
 \frac{
   \nu_\omega[y,k,y^{-1}hy]
 }{
   \nu_\omega[y,y^{-1}hy,k]
 }
 =
 \frac{
   \nu_\omega[y^{-1},h,yky^{-1}]
 }{
   \nu_\omega[y^{-1},yky^{-1},h]
 }.
\end{equation*}
Taking inverses in \eqref{eq:identity-E4} and comparing with
\eqref{eq:identity-E2} and \eqref{eq:identity-E3} yields
\begin{equation*}
\tag{E5}\label{eq:identity-E5}
 \frac{
   \beta_\omega[k,y^{-1},y]
 }{
   \beta_\omega[k,y^{-1},h]\,
   \beta_\omega[k,y^{-1}h,y]
 }
 =
 \frac{
   \beta_\omega[h,y,y^{-1}]
 }{
   \beta_\omega[h,y,k]\,
   \beta_\omega[h,yk,y^{-1}]
 }.
\end{equation*}
This is an identity in
\(\Ocal(K\times G\times H)^\times\), not merely an identity on
\(\kk\)-points.

To identify \eqref{eq:identity-E5} with the two equivariance correction
factors, define the inversion morphism in the middle variable
\[
    \iota:X\rightarrow X,
    \qquad
    \iota(k,y,h):=(k,y^{-1},h).
\]
From the definitions of \(\Xi_\omega^{K,H}\) and
\(\widetilde\Xi_\omega^{K,H}\), one has
\begin{equation*}
 \bigl(\iota^*(\Xi_\omega^{K,H})\bigr)^{-1}
 =
 \frac{
   \beta_\omega[k,y^{-1},y]
 }{
   \beta_\omega[k,y^{-1},h]\,
   \beta_\omega[k,y^{-1}h,y]
 },
\qquad
 \widetilde\Xi_\omega^{K,H}
 =
 \frac{
   \beta_\omega[h,y,y^{-1}]
 }{
   \beta_\omega[h,y,k]\,
   \beta_\omega[h,yk,y^{-1}]
 }.
\end{equation*}
Thus, \eqref{eq:identity-E5} is precisely
\begin{equation*}
\tag{E6}\label{eq:identity-E6}
    \widetilde\Xi_\omega^{K,H}
       =
    \bigl(\iota^*(\Xi_\omega^{K,H})\bigr)^{-1}
\qquad
\text{in }
\Ocal(K\times G\times H)^\times.
\end{equation*}

Moreover,
$\rho_1\circ\iota=\widetilde\rho_2$ and $\rho_2\circ\iota=\widetilde\rho_1$.
Pulling \eqref{eq:twisted-equivariance} back along \(\iota\) gives
\[
    \widetilde\rho_2^*(B)
       =
    \iota^*(\Xi_\omega^{K,H})\,
    \widetilde\rho_1^*(B).
\]
Using \eqref{eq:identity-E6}, this is equivalent to
\[
    \widetilde\rho_1^*(B)
       =
    \widetilde\Xi_\omega^{K,H}\,
    \widetilde\rho_2^*(B),
\]
which is \eqref{eq:twisted-equivariance-symmetric}.  Since \(\iota\) is an isomorphism and
\(\iota^2=\id_X\), the implication is reversible. Hence
\eqref{eq:twisted-equivariance} and
\eqref{eq:twisted-equivariance-symmetric} are equivalent identities of
invertible regular functions on \(K\times G\times H\).

All these equalities hold in coordinate algebras, so the proof
applies to nonreduced $G$, $K$ and $H$.
\end{proof}

For a {\bf constant} finite group, evaluating
\eqref{eq:twisted-equivariance} at
\((k,x,h)\in K\times G\times H\) gives
\begin{equation*}
 B(x^{-1}kx,h)
   =
 \frac{
   \beta_k(x,h)\,
   \beta_k(xh,x^{-1})
 }{
   \beta_k(x,x^{-1})
 }\,
 B(k,xhx^{-1}),
\end{equation*}
which is precisely the \(G\)-invariance condition of
\cite[Definition~5.4]{NNW}.

Also \eqref{eq:twisted-equivariance-symmetric} reads
\[
 B(k,y^{-1}hy)
   =
 \frac{
   \beta_h(y,y^{-1})
 }{
   \beta_h(y,k)\,
   \beta_h(yk,y^{-1})
 }\,
 B(yky^{-1},h).
\]
The equality of correction factors \eqref{eq:identity-E5} specializes to
\cite[Lemma~5.6(iii)]{NNW}.

\begin{definition}
\label{def:triple}
A {\bf $G$-invariant $\omega$-bicharacter triple} (or simply, {\bf triple}) $(K,H,B)$ consists of closed normal subgroup schemes $K,H\subseteq G$ which centralize one another, together with a normalized $G$-invariant $\omega$-bicharacter $B:\kk[H]\to\Ocal(K)$; that is, $B$ is convolution invertible and normalized and satisfies \eqref{eq:omega-bicharacter} and \eqref{eq:twisted-equivariance}. \qed
\end{definition}

\subsubsection{Interpretation}
Consider the subalgebra $\Ocal(G)\bowtie\kk[H]$ of $D^\omega(G)$.
Normality of $K$ makes $\ker q_K$ stable under the coadjoint
action, so $(\ker q_K)\bowtie\kk[H]$ is a two-sided ideal of
this subalgebra. Since $H$ centralizes $K$, the action on
$\Ocal(K)$ is trivial. The quotient is the crossed product algebra
\[
    \mathcal A_\omega(K,H)
       :=
    \Ocal(K)^{\cop}
       \#_{\Theta_\omega^{K,H}}
    \kk[H],
\]
with multiplication
\[
    (a\#v)(b\#w)
       =
ab\,
    \Theta_\omega^{K,H}(v_1,w_1)
       \#v_2w_2.
\]
The first identity in \eqref{eq:omega-bicharacter} says exactly that
\[
    \ev_B:
       \mathcal A_\omega(K,H)\rightarrow\Ocal(K),
    \qquad
    \ev_B(a\#v)=aB(v),
\]
is an algebra map. The second identity in
\eqref{eq:omega-bicharacter} is the corresponding compatibility with
the restricted coproduct correction
\(\Lambda_\omega^{K,H}\).

Condition \eqref{eq:twisted-equivariance} says that this
\(B\)-trivialization is compatible with the
\(\omega\)-twisted crossed-conjugation action induced by
\(D^\omega(G)\).  Equivalently, it is the condition ensuring that the
relations
\[
    1\bowtie v
       =
    \mu_K(B(v))\bowtie1,
    \qquad v\in\kk[H],
\]
are preserved, modulo $(\ker q_K)\bowtie\kk[G]$, by conjugation
with $\mathfrak j(x)$ for every group-scheme point $x$ of $G$.
Indeed, conjugating the left side at $v=h$ produces the factor
$\Xi_\omega^{K,H}(-,x,h)$ multiplying $\mathfrak j(xhx^{-1})$,
whereas the function on the right becomes $B(x^{-1}(-)x,h)$
after restriction to $K$.

When \(\omega=1\), one has
\[
    \beta_\omega=1,
    \qquad
    \Theta_\omega^{K,H}=1,
    \qquad
    \Lambda_\omega^{K,H}=1,
    \qquad
    \Xi_\omega^{K,H}=1.
\]
Here the two cochain units are
$\Theta_\omega^{K,H}(v,w)=\varepsilon_{\kk[H]}(v)
\varepsilon_{\kk[H]}(w)1$ and
$\Lambda_\omega^{K,H}(v)=\varepsilon_{\kk[H]}(v)(1\otimes1)$.
Thus \(B\) is a Hopf algebra map and
\eqref{eq:twisted-equivariance} reduces to ordinary
\(G\)-equivariance. In Hopf-algebraic pairing notation, the latter is
\[
 \left\langle
    B\bigl(\operatorname{ad}_{\ell}(u_1)(v)\bigr),
    \operatorname{ad}_{\ell}(u_2)(z)
 \right\rangle
 =
 \varepsilon_{\kk[G]}(u)\langle B(v),z\rangle,
\qquad
    u\in\kk[G],\,\,
    v\in\kk[H],
    \,\,
    z\in\kk[K].
\]

Here $\operatorname{ad}_{\ell}(u)(v)=u_1vS_{\kk[G]}(u_2)$
denotes the left adjoint action.

Finally, the two identities in
\eqref{eq:omega-bicharacter}, together with \eqref{eq:twisted-equivariance-symmetric}, show that
\[
    (B^{\op})^{-1}:=\tau(B^{-1})
       \in\Ocal(H\times K)^\times
\]
is a \(G\)-invariant \(\omega\)-bicharacter for the pair
\((H,K)\), where $\tau$ interchanges the two tensor factors.
On group-scheme points its value is
$(B^{\op})^{-1}(h,k)=B(k,h)^{-1}$.

\section{The explicit quasi-Hopf algebra quotient}
\label{sec:explicit-quotient}
Let $(K,H,B)$ be  a triple as in Definition~\ref{def:triple}. We now construct a quasi-Hopf algebra quotient of $D^{\omega}(G)$ in two stages.

\subsection{The quotient ideal}

Identify $\Ocal(G)^{\cop}\bowtie1$ with the
function quasi-Hopf subalgebra and use the canonical cleaving map
$\mathfrak j(u)=1\bowtie u$ for the second vector-space factor.
The latter is generally not an algebra embedding of $\kk[G]$.
Write $a\bowtie u=(a\bowtie1)\mathfrak j(u)$. Let
\[
I_K:=\ker(q_K)\bowtie1.
\]
The twisted $H$-relation is imposed by the elements
\begin{equation}
r_B(v):=\mu_K(B(v))\bowtie1-1\bowtie v,
\qquad v\in\kk[H].
\label{eq:rB}
\end{equation}
Let $I_{K,H,B}$ be the two-sided ideal of $D^\omega(G)$ generated
by $I_K$ and the $r_B(v)$. It is independent of the section $\mu_K$,
since replacing $\mu_K$ by another section changes each $r_B(v)$
by an element of $I_K$.

\begin{proposition}
\label{prop:quasi-hopf-ideal}
The ideal $I_{K,H,B}$ is a quasi-Hopf ideal of $D^{\omega}(G)$. Thus,
\[
D^\omega(K,H,B):=D^\omega(G)/I_{K,H,B}
\]
is a finite-dimensional quasi-Hopf algebra, and the canonical projection
is a surjective strict quasi-Hopf algebra map
\[
\theta_{K,H,B}:D^\omega(G)\twoheadrightarrow D^\omega(K,H,B).
\]
\end{proposition}

\begin{proof}
Let $J:=I_{K,H,B}$, and let
\[
    \theta:D^\omega(G)\twoheadrightarrow \overline{D^\omega(G)}:=D^\omega(G)/J
\]
be the canonical algebra quotient. By Schauenburg's quotient theorem
\cite[Theorem~2.1]{Scha1}, it suffices to show that $\varepsilon(J)=0$
and $(\theta\otimes\theta)\Delta_\omega(J)=0$. Since both maps are
algebra homomorphisms, we can check these conditions on the generators.

By \eqref{eq:universal-restriction-identities}, for $v,w\in\kk[H]$,
\begin{equation}
\label{eq:restricted-correction-cochains}
 q_K\bigl(\Theta_\omega^G(v,w)\bigr)=\Theta_\omega^{K,H}(v,w),
 \qquad
 (q_K\otimes q_K)\Gamma_\omega^G(v)=\Lambda_\omega^{K,H}(v)_{21}.
\end{equation}
The flip in the second identity reflects the opposite function
coproduct. Since $\theta$ kills $I_K$, the map $b\mapsto\theta(b\bowtie1)$
factors uniquely through an algebra map
$\jmath:\Ocal(K)\to\overline{D^\omega(G)}$. Thus
\begin{equation}
\label{eq:quotient-relations}
    \theta(b\bowtie 1)=\jmath(q_K(b)),
    \qquad
    \theta(1\bowtie v)=\jmath(B(v))
    \qquad
    (b\in\Ocal(G),\ v\in\kk[H]).
\end{equation}
The second identity follows from $\theta(r_B(v))=0$.
We do not assume here that $\jmath$ is injective. For later use,
the first identity in \eqref{eq:omega-bicharacter} is equivalent,
by convolution with $\Theta_\omega^{K,H}$, to
\begin{equation}
\label{eq:twisted-multiplicativity-convolution}
    \Theta_\omega^{K,H}(v_1,w_1)B(v_2w_2)
       =B(v)B(w).
\end{equation}
For $a\in\ker q_K$ one has $\varepsilon(a\bowtie1)=0$.
Moreover, $\varepsilon_G\mu_K=\varepsilon_K$ and
$\varepsilon_K B=\varepsilon_{\kk[H]}$, so
\[
 \varepsilon(r_B(v))
 =\varepsilon_K(B(v))-\varepsilon_{\kk[H]}(v)=0.
\]
By \eqref{eq:twisted-double-coproduct-explicit}, the normalization
of $\Gamma_\omega^G$ and \eqref{eq:quotient-relations}, we have
\[
 (\theta\otimes\theta)\Delta_\omega(b\bowtie1)
 =(\jmath\otimes\jmath)\Delta_K^{\cop}(q_K(b))
 \qquad(b\in\Ocal(G)).
\]
Here $\Delta_K$ is the ordinary coproduct on $\Ocal(K)$, and $q_K$
is a Hopf algebra map. This proves the required vanishing on $I_K$.

For the first term of $r_B(v)$, take $b=\mu_K(B(v))$ in this
formula. Since $q_K\mu_K=\id$, the result is
$(\jmath\otimes\jmath)\Delta_K^{\cop}(B(v))$.
For the second term, \eqref{eq:twisted-double-coproduct-explicit} gives
\[
\begin{aligned}
 &(\theta\otimes\theta)
   \Delta_\omega(1\bowtie v)=
 \theta\left(
   \Gamma_\omega^G(v_1)^{(1)}\bowtie v_2
 \right)
 \otimes
 \theta\left(
   \Gamma_\omega^G(v_1)^{(2)}\bowtie v_3
 \right)                                                 \\
 &\qquad =
 (\jmath\otimes\jmath)
 \left(
   q_K\bigl(\Gamma_\omega^G(v_1)^{(1)}\bigr)B(v_2)
   \otimes
   q_K\bigl(\Gamma_\omega^G(v_1)^{(2)}\bigr)B(v_3)
 \right)                                                 \\
 &\qquad =
 (\jmath\otimes\jmath)
 \left(
   \Lambda_\omega^{K,H}(v_1)_{21}
   \bigl(B(v_2)\otimes B(v_3)\bigr)
 \right),
\end{aligned}
\]
where the last equality follows from
\eqref{eq:restricted-correction-cochains}.

By the second identity in \eqref{eq:omega-bicharacter}, commutativity
of $\Ocal(K)$ and cocommutativity of $\kk[H]$,
\[
 \Delta_K^{\cop}(B(v))
 =\Lambda_\omega^{K,H}(v_2)_{21}\bigl(B(v_3)\otimes B(v_1)\bigr)
 =\Lambda_\omega^{K,H}(v_1)_{21}\bigl(B(v_2)\otimes B(v_3)\bigr).
\]
Thus the two terms have the same image, as required.

The quotient now inherits the coproduct, counit and associator,
with $\overline\Phi=\theta^{\otimes3}(\Phi_\omega)$. By
\cite[Theorem~2.1]{Scha1}, $S_\omega(J)=J$, and the inherited
quasi-antipode is
\[
 \overline S(\theta(x))=\theta(S_\omega(x)),\qquad
 \overline\alpha=\theta(\alpha_{D^\omega(G)}),\qquad
 \overline\beta=\theta(\beta_{D^\omega(G)}).
\]
This also proves strictness of the projection.
\end{proof}

\subsection{The mixed cleaving cochain and the normal form}
For the rest of this section, let
\[
    q:=q_K,\qquad
    \pi:=\pi_H,\qquad
    \gamma:=\gamma_H,\qquad
    \eta:=\eta_H,\qquad
    \mu:=\mu_K.
\]
Thus,
\[
    \eta(u)=u_1\gamma^{-1}(\pi(u_2)),
    \qquad
    u=\eta(u_1)\gamma(\pi(u_2)),
    \qquad u\in \kk[G].
\]
Let
\[
    D
    :=
    D^\omega(G)/I_{K,H,B}
    =
    D^\omega(K,H,B),\qquad
\theta:D^\omega(G)\twoheadrightarrow D
\]
be as in Proposition~\ref{prop:quasi-hopf-ideal}, and let
$\jmath:\Ocal(K)\to D$ be the algebra map of
\eqref{eq:quotient-relations}. In particular,
\begin{equation}
\label{eq:B-relation-in-quotient}
    \theta(1\bowtie v)=\jmath(B(v)),
    \qquad v\in \kk[H].
\end{equation}

We use the language of crossed products and cleft extensions of
\cite[Chapters~7 and~8]{Mo}. By
\eqref{eq:twisted-double-multiplication-explicit}, $D^\omega(G)$ is the
crossed product $\Ocal(G)\#_{\Theta_\omega^G}\kk[G]$ of
\cite[Definition~7.1.1]{Mo}, with the coadjoint action $\coadj$ as
crossed-product action, cocycle $\Theta_\omega^G$, and canonical
cleaving map $\mathfrak j(u)=1\bowtie u$. The argument has four steps.
Imposing only the function relations $\ker(q)\bowtie1$ gives a
crossed product $\mathcal E_{\Ocal(K)}$, which is a
$\kk[G/H]$-cleft extension of a subalgebra $\mathcal E_{\kk[H]}$
(\S\ref{subsubsec:intermediate-normal-basis}). The $B$-relations
generate an ideal $\mathfrak a_B$ of $\mathcal E_{\kk[H]}$, and
$G$-invariance of $B$ is exactly what makes
$\mathfrak a_B\mathcal E_{\Ocal(K)}$ a two-sided ideal
(\S\ref{subsubsec:B-compatibility}). The cleft structure then descends
to $D$ (\S\ref{subsubsec:quotient-normal-basis}), and the mixed
cleaving cochain $\kappa$ expresses $\theta\circ\mathfrak j$ in the
resulting normal basis (\S\ref{subsubsec:mixed-cleaving-cochain}).

\subsubsection{The quotient \(\kk[G/H]\)-coaction}

Define
\begin{equation}
\label{eq:prequotient-Q-coaction}
    \rho_{D^\omega(G)}:
       D^\omega(G)\rightarrow D^\omega(G)\otimes \kk[G/H],
    \qquad
    \rho_{D^\omega(G)}(a\bowtie u)
       =
    (a\bowtie u_1)\otimes\pi(u_2).
\end{equation}
This is the coaction that every crossed product with $\kk[G]$ inherits
from $\Delta_{\kk[G]}$ and the Hopf algebra map $\pi$
\cite[\S8.4]{Mo}. Explicitly, since $\pi$ is an
algebra map, \eqref{eq:twisted-double-multiplication-explicit} shows that
$\rho_{D^\omega(G)}\bigl((a\bowtie u)(b\bowtie v)\bigr)$ and
$\rho_{D^\omega(G)}(a\bowtie u)\rho_{D^\omega(G)}(b\bowtie v)$ are both
equal to
\[
    a(u_1\coadj b)\Theta_\omega^G(u_2,v_1)\bowtie u_3v_2
    \otimes\pi(u_4v_3),
\]
and $\rho_{D^\omega(G)}$ is coassociative and counital since $\pi$ is a
coalgebra map. Thus $\rho_{D^\omega(G)}$ is a right
$\kk[G/H]$-comodule-algebra structure on $D^\omega(G)$.

The generators $f\bowtie1$ ($f\in\ker(q)$) and $r_B(v)$
($v\in\kk[H]$) of $I_{K,H,B}$ are coinvariant: this is clear for the
first, and for the second it follows from
$\kk[H]=\kk[G]^{\co\kk[G/H]}$, which gives
\[
\rho_{D^\omega(G)}(1\bowtie v)=(1\bowtie v)\otimes1.
\]
If $r$ is
coinvariant, then
$\rho_{D^\omega(G)}(xry)=\rho_{D^\omega(G)}(x)(r\otimes1)\rho_{D^\omega(G)}(y)$
for all $x,y\in D^\omega(G)$, so an ideal generated by coinvariant
elements is a subcomodule. Hence \eqref{eq:prequotient-Q-coaction}
descends to a right $\kk[G/H]$-comodule-algebra structure
\begin{equation}
\label{eq:quotient-Q-coaction-detailed}
    \rho_{D}:D\rightarrow D\otimes \kk[G/H],\qquad
    \rho_{D}\bigl(\theta(a\bowtie u)\bigr)
       =
    \theta(a\bowtie u_1)\otimes\pi(u_2).
\end{equation}
Define
\begin{equation}
\label{eq:t-gamma-definition}
    t:\kk[G/H]\rightarrow D,
    \qquad
    t(x)=\theta(1\bowtie\gamma(x)).
\end{equation}
Since $\gamma$ is normalized and right $\kk[G/H]$-colinear, $t$ is unital and counital, and
\begin{equation*}
    \rho_{D}(t(x))
       =
    t(x_1)\otimes x_2.
\end{equation*}

\subsubsection{The intermediate cleft extension and normal basis}
\label{subsubsec:intermediate-normal-basis}
We first impose only the function relations $\ker(q)\bowtie1$.
Normality of $K$ makes $\ker(q)$ stable under the coadjoint action, so
by \eqref{eq:twisted-double-multiplication-explicit} the subspace
$\ker(q)\otimes\kk[G]$ is a two-sided ideal of $D^\omega(G)$. It is the
ideal generated by $\ker(q)\bowtie1$, since
\[
(f\bowtie1)(1\bowtie u)=f\bowtie u.
\]
Let
$\overline\Theta_\omega:=q\circ\Theta_\omega^G$. The quotient is the
coefficient-reduced crossed product
\begin{equation}
 \mathcal E_{\Ocal(K)}
   :=\Ocal(K)^{\cop}\#_{\overline\Theta_\omega}\kk[G],
 \qquad a\bowtie u\longmapsto q(a)\#u,
 \label{eq:coefficient-reduced-crossed-product}
\end{equation}
for the induced coadjoint action of $\kk[G]$ on $\Ocal(K)$. Its
canonical cleaving map
\[
 \mathfrak c:\kk[G]\rightarrow\mathcal E_{\Ocal(K)},
 \qquad
 \mathfrak c(u)=1\#u,
\]
is convolution invertible \cite[Proposition~7.2.7]{Mo}. Since
$\ker(q)\otimes\kk[G]$ is generated by coinvariant elements,
$\mathcal E_{\Ocal(K)}$ is a right $\kk[G/H]$-comodule algebra via
$\rho_{\mathcal E_{\Ocal(K)}}(a\#u)=(a\#u_1)\otimes\pi(u_2)$, and $\theta$ factors
through a surjection of comodule algebras
$\mathcal E_{\Ocal(K)}\twoheadrightarrow D$, $q(a)\#u\mapsto\theta(a\bowtie u)$.

Let $\mathcal E_{\kk[H]}$ denote the vector subspace
$\Ocal(K)^{\cop}\otimes\kk[H]$ of $\mathcal E_{\Ocal(K)}$.
Since $H$ centralizes $K$, the coadjoint action of $\kk[H]$ on
$\Ocal(K)$ is trivial, so $\mathcal E_{\kk[H]}$ is the subalgebra
$\mathcal A_\omega(K,H)=\Ocal(K)^{\cop}\#_{\Theta_\omega^{K,H}}\kk[H]$,
with multiplication
\begin{equation}
 (a\#v)(b\#w)
   =ab\,\Theta_\omega^{K,H}(v_1,w_1)\#v_2w_2.
 \label{eq:restricted-crossed-product}
\end{equation}

\begin{proposition}
\label{prop:intermediate-normal-basis}
The following statements hold.
\begin{enumerate}
\item The coinvariant subalgebra has underlying vector space
\begin{equation}
 \mathcal E_{\Ocal(K)}^{\co \kk[G/H]}=\Ocal(K)^{\cop}\otimes \kk[G]^{\co \kk[G/H]}=\Ocal(K)^{\cop}\otimes \kk[H]=\mathcal E_{\kk[H]}.
 \label{eq:intermediate-coinvariants}
\end{equation}
\item The map
\[
 \widetilde t:\kk[G/H]\to \mathcal E_{\Ocal(K)},\qquad
 \widetilde t(x):=\mathfrak c(\gamma(x))=1\#\gamma(x),
\]
is normalized, right $\kk[G/H]$-colinear, and convolution invertible.
Thus $\mathcal E_{\kk[H]}\subseteq\mathcal E_{\Ocal(K)}$ is a
right $\kk[G/H]$-cleft extension with cleaving map $\widetilde t$.
\item Thus, multiplication gives an isomorphism of left
$\mathcal E_{\kk[H]}$-modules and right $\kk[G/H]$-comodules
\begin{equation}
 \widetilde{\mathcal N}:\mathcal E_{\kk[H]}\otimes \kk[G/H]\xrightarrow{\cong}\mathcal E_{\Ocal(K)},
 \qquad z\otimes x\longmapsto z\widetilde t(x),
 \label{eq:intermediate-normal-basis}
\end{equation}
with inverse
$e\mapsto e_{(0)}\widetilde t^{-1}(e_{(1)1})\otimes e_{(1)2}$, and
$\mathcal E_{\kk[H]}\subseteq\mathcal E_{\Ocal(K)}$ is a right
$\kk[G/H]$-Galois extension.
\end{enumerate}
\end{proposition}

\begin{proof}
(1) Under $\mathcal E_{\Ocal(K)}=\Ocal(K)^{\cop}\otimes \kk[G]$,
the coaction is $\id_{\Ocal(K)}\otimes(\id\otimes\pi)\Delta_{\kk[G]}$.
Taking coinvariants gives
\eqref{eq:intermediate-coinvariants}, since $\kk[G]^{\co \kk[G/H]}=\kk[H]$.

(2) Clearly $\widetilde t(1)=1$, and right colinearity of $\gamma$ gives
$\rho_{\mathcal E_{\Ocal(K)}}(\widetilde t(x))=\widetilde t(x_1)\otimes x_2$. As in \S\ref{subsec:cleft-data}, the coradical of $\kk[G/H]$ is spanned by the grouplike elements $g\in(G/H)(\kk)$, and
$\gamma(g)=s(g)$ is grouplike. Since $\mathfrak c$ is convolution
invertible, $\widetilde t(g)=\mathfrak c(s(g))$ is a unit of
$\mathcal E_{\Ocal(K)}$, with inverse $\mathfrak c^{-1}(s(g))$.
Hence $\widetilde t$ is convolution invertible.

(3) By (1) and (2), this is \cite[Proposition~7.2.3]{Mo} (the
isomorphism and its inverse) and the theorem of Doi and Takeuchi
\cite[Theorem~8.2.4]{Mo} (the Galois property).
\end{proof}

\subsubsection{The compatibility required of \(B\)}
\label{subsubsec:B-compatibility}
Define
\begin{equation*}
    \ev_B:
       \mathcal E_{\kk[H]}\rightarrow \Ocal(K)^{\cop},
    \qquad
    \ev_B(a\#v)=aB(v).
\end{equation*}
By \eqref{eq:restricted-crossed-product} and
\eqref{eq:twisted-multiplicativity-convolution},
\[
 \ev_B\bigl((a\#v)(b\#w)\bigr)
   =
ab\,
 \Theta_\omega^{K,H}(v_1,w_1)B(v_2w_2)
=
aB(v)bB(w) = \ev_B(a\#v) \ev_B(b\#w),
\]
so \(\ev_B\) is a unital algebra map whose restriction to
\(\Ocal(K)^{\cop}\otimes1\) is the identity. Let
$\mathfrak a_B:=\ker(\ev_B)$, and set
\begin{equation*}
    s_B(v):=1\#v-B(v)\#1,
    \qquad v\in \kk[H].
\end{equation*}
Since $(a\#1)s_B(v)=a\#v-aB(v)\#1$, an element
$\sum_ia_i\#v_i$ of $\mathfrak a_B$ equals $\sum_i(a_i\#1)s_B(v_i)$.
Thus $\mathfrak a_B$ is the left ideal of $\mathcal E_{\kk[H]}$
generated by the elements $s_B(v)$.

For $u\in\kk[G]$, define the twisted crossed-conjugation operator
\begin{equation*}
    \operatorname{Ad}^{\omega}_u(z)
       :=
    \mathfrak c(u_1)z\mathfrak c^{-1}(u_2),
    \qquad
    z\in\mathcal E_{\Ocal(K)}.
\end{equation*}
It is a measuring, and it satisfies the crossed relation:
\begin{equation}
 \Ad^\omega_u(zz')=\Ad_{u_1}^\omega(z)\Ad_{u_2}^\omega(z'),\qquad
 \Ad^\omega_u(1)=\varepsilon(u)1,\qquad
 \mathfrak c(u)z=\Ad^\omega_{u_1}(z)\mathfrak c(u_2).
 \label{eq:crossed-relation-transitivity}
\end{equation}
Indeed, all three follow from
$\mathfrak c(u_1)\mathfrak c^{-1}(u_2)=\mathfrak c^{-1}(u_1)\mathfrak c(u_2)=\varepsilon(u)1$. Moreover, the
relation
\[
\mathfrak c(u)(a\#1)=(u_1\coadj a)\#u_2
\]
gives
$\Ad^\omega_u(a\#1)=(u\coadj a)\#1$ for $a\in\Ocal(K)$.

\Needspace{5\baselineskip}
\begin{lemma}
\label{lem:universal-crossed-conjugation}
Suppose that $B:\kk[H]\to\Ocal(K)$ is normalized,
convolution invertible, and satisfies the first identity in \eqref{eq:omega-bicharacter}, so
that $\ev_B$ is an algebra map. The convolution inverse of $\mathfrak c$ is
\begin{equation*}
   \mathfrak c^{-1}(u)
      =
   \overline\Theta_\omega^{-1}(S(u_2),u_3)\#S(u_1)
\end{equation*}
\cite[Proposition~7.2.7]{Mo}, and
$\Ad^\omega_u(\mathcal E_{\kk[H]})\subseteq\mathcal E_{\kk[H]}$ for every $u\in\kk[G]$.
For \(u\in\kk[G]\), \(v\in\kk[H]\), and
$\zeta\in\kk[K]$, let
\[
   \mathcal A_0(u,v)
      :=
   \ev_B\bigl(\Ad_u^\omega(B(v)\#1)\bigr),\qquad
   \mathcal A_1(u,v)
      :=
   \ev_B\bigl(\Ad_u^\omega(1\#v)\bigr).
\]
Then
\begin{align}
   \langle\mathcal A_0(u,v),\zeta\rangle
    &=\bigl\langle\rho_1^*(B),\zeta\otimes u\otimes v\bigr\rangle,
      \label{eq:ad-pairing-0}\\
   \langle\mathcal A_1(u,v),\zeta\rangle
    &=\bigl\langle\Xi_\omega^{K,H}\rho_2^*(B),
                         \zeta\otimes u\otimes v\bigr\rangle.
      \label{eq:ad-pairing-1}
\end{align}
Thus,
\[
   \ev_B\bigl(
      \Ad_u^\omega(s_B(v))
   \bigr)=0\qquad (u\in\kk[G],\quad v\in\kk[H])
\]
if and only if $B$ is $G$-invariant, that is, if and only if
$\rho_1^*(B)=\Xi_\omega^{K,H}\rho_2^*(B)$
in $\Ocal(K\times G\times H)^\times$.
\end{lemma}

\begin{proof}
Work after scalar extension to $T=\Ocal(G\times H)$, and let
$x\in G(T)$ and $h\in H(T)$ be the two universal points. Since $G$
is finite, such points are grouplike elements of $\kk[G]\otimes T$.
All the following coefficients are elements of
$\Ocal(K)\otimes T=\Ocal(K\times G\times H)$. The symbol $k$ denotes
the coefficient variable on $K$.

Write $\Theta$ for $\overline\Theta_\omega$ and extend $\mathfrak c$ by scalars.
For $y\in G(T)$ and $a\in\Ocal(K)\otimes T$, the crossed-product
relations give
\[
 \mathfrak c(x)\mathfrak c(y)=\Theta(x,y)\mathfrak c(xy),\qquad
 \mathfrak c(x)a=(x\coadj a)\mathfrak c(x).
\]
In particular,
\[
 \mathfrak c(x)^{-1}=\Theta(x^{-1},x)^{-1}\mathfrak c(x^{-1}).
\]
The coefficient identity
\begin{equation}\label{eq:arge9-inverse-coefficient}
 x\coadj\Theta(x^{-1},x)=\Theta(x,x^{-1})
\end{equation}
follows by applying the crossed cocycle identity to $(x,x^{-1},x)$
and using normalization; it also verifies that the displayed inverse
is two-sided.

Now compute, keeping the action on the inverse coefficient:
\begin{align*}
 \mathfrak c(x)\mathfrak c(h)\mathfrak c(x)^{-1}
 &=\Theta(x,h)\mathfrak c(xh)\Theta(x^{-1},x)^{-1}\mathfrak c(x^{-1})\\
 &=\Theta(x,h)
   \bigl((xh)\coadj\Theta(x^{-1},x)^{-1}\bigr)
   \Theta(xh,x^{-1})\mathfrak c(xhx^{-1}).
\end{align*}
In the coefficient variable $k$, the coefficient on the right is
\[
 \frac{\beta_k(x,h)\beta_k(xh,x^{-1})}
 {\beta_{(xh)^{-1}k(xh)}(x^{-1},x)}.
\]
Normality of $K$ and centralization by $H$ give the identity of scheme
morphisms
\[
 (xh)^{-1}k(xh)=h^{-1}(x^{-1}kx)h=x^{-1}kx.
\]
Equation~\eqref{eq:arge9-inverse-coefficient} then gives
\[
 \beta_{x^{-1}kx}(x^{-1},x)=\beta_k(x,x^{-1}).
\]
Thus the coefficient is precisely
\[
 \Xi_\omega^{K,H}(k,x,h)
  =\frac{\beta_k(x,h)\beta_k(xh,x^{-1})}{\beta_k(x,x^{-1})}.
\]
This is an identity of invertible regular functions, obtained from
crossed-product identities over the universal coordinate algebra.

Define the contraction $X_\omega:\kk[G]\otimes\kk[H]\to\Ocal(K)$ by
\[
 \langle X_\omega(u,v),\zeta\rangle
   =\langle\Xi_\omega^{K,H},\zeta\otimes u\otimes v\rangle.
\]
Taking coefficients in the universal identity above gives
\begin{equation}
 \mathfrak c(u_1)(1\#v)\mathfrak c^{-1}(u_2)
   =X_\omega(u_1,v_1)\#\operatorname{ad}_{\ell}(u_2)(v_2).
\label{eq:Ad-H-relation-source}
\end{equation}
Here $\operatorname{ad}_{\ell}(u)(v)=u_1vS(u_2)$; repeated occurrences
of the universal points account for the coproduct indices. Since $H$
is normal, $\operatorname{ad}_{\ell}(u)(v)\in\kk[H]$, so
$\Ad^\omega_u(1\#v)\in\mathcal E_{\kk[H]}$. Together with
\[
\Ad^\omega_u(a\#1)=(u\coadj a)\#1,
\]
the factorization
$a\#v=(a\#1)(1\#v)$, and the measuring property
\eqref{eq:crossed-relation-transitivity}, this proves that
$\Ad^\omega_u(\mathcal E_{\kk[H]})\subseteq\mathcal E_{\kk[H]}$.
Applying $\ev_B$ to \eqref{eq:Ad-H-relation-source} yields
\begin{equation*}
 \ev_B\bigl(\Ad^\omega_u(1\#v)\bigr)
   =X_\omega(u_1,v_1) B\bigl(\operatorname{ad}_{\ell}(u_2)(v_2)\bigr).
\end{equation*}
Its pairing with $\zeta\in\kk[K]$ is the contraction of
$\Xi_\omega^{K,H}\rho_2^*(B)$. On the other hand,
\[
 \ev_B\bigl(\Ad^\omega_u(B(v)\#1)\bigr)
       =u\coadj B(v),
\]
whose pairing is the contraction of $\rho_1^*(B)$, using the
conjugation comorphism \eqref{eq:conj-coaction}. Nondegeneracy of the tensorwise pairing
proves \eqref{eq:ad-pairing-0}--\eqref{eq:ad-pairing-1} and the claimed equivalence.
\end{proof}

Assume now, as in Definition~\ref{def:triple}, that $B$ is
$G$-invariant. By Lemma~\ref{lem:universal-crossed-conjugation},
$\Ad^\omega_u(s_B(v))\in\mathfrak a_B$ for all $u\in\kk[G]$ and
$v\in\kk[H]$. Since the $s_B(v)$ generate $\mathfrak a_B$ as a
left ideal of $\mathcal E_{\kk[H]}$, the measuring property and
the stability of $\mathcal E_{\kk[H]}$ give
\[
 \Ad^\omega_u(\mathfrak a_B)\subseteq\mathfrak a_B,\qquad u\in\kk[G].
\]
Every element of $\mathcal E_{\Ocal(K)}$ is a sum of products
$(a\#1)\mathfrak c(u)$ with $a\#1\in\mathcal E_{\kk[H]}$, so the
crossed relation in \eqref{eq:crossed-relation-transitivity} gives
\begin{equation}
 \mathcal E_{\Ocal(K)}\mathfrak a_B
 \subseteq\mathfrak a_B\mathcal E_{\Ocal(K)}.
 \label{eq:B-ideal-two-sided}
\end{equation}
Thus, $J_B:=\mathfrak a_B\mathcal E_{\Ocal(K)}$ is the two-sided
ideal of $\mathcal E_{\Ocal(K)}$ generated by $\mathfrak a_B$.
Conversely, if $J_B$ is two-sided, then
$\Ad^\omega_u(s_B(v))\in J_B\cap\mathcal E_{\kk[H]}=\mathfrak a_B$.
Indeed, \eqref{eq:intermediate-normal-basis} identifies $J_B$ with
$\mathfrak a_B\otimes\kk[G/H]$ and $\mathcal E_{\kk[H]}$ with
$\mathcal E_{\kk[H]}\otimes1$. Lemma~\ref{lem:universal-crossed-conjugation}
then gives $G$-invariance.

The image of $r_B(v)$ in $\mathcal E_{\Ocal(K)}$ is $-s_B(v)$, so
$J_B$ is also the two-sided ideal generated by the images of the
$r_B(v)$, and the surjection
$\mathcal E_{\Ocal(K)}\twoheadrightarrow D$ of
\S\ref{subsubsec:intermediate-normal-basis} induces an isomorphism of
right $\kk[G/H]$-comodule algebras
\begin{equation}
 \mathcal E_{\Ocal(K)}/J_B\xrightarrow{\cong}D,\qquad
 (a\#u)+J_B\longmapsto\theta(\mu(a)\bowtie u).
 \label{eq:D-as-quotient-of-E}
\end{equation}

\subsubsection{The particular normal-basis map}
\label{subsubsec:quotient-normal-basis}
The following descent lemma imposes the $B$-relations while keeping
the cleaving map.

\begin{lemma}
\label{lem:galois-descent}
Let $Q$ be a Hopf algebra, and let $A\subseteq E$ be a right
$Q$-cleft extension, with $A=E^{\co Q}$ and normalized cleaving map
$\widetilde t:Q\to E$. Let $I\subsetneq A$ be a two-sided ideal
such that $EI\subseteq IE$. Set
\[
 J:=IE,\qquad \overline A:=A/I,\qquad\overline E:=E/J,
\]
and let $p:E\twoheadrightarrow\overline E$ be the quotient map. Then
$J$ is a two-sided ideal and a $Q$-subcomodule of $E$, the induced map
$\overline A\to\overline E$ is injective, and
\[
 \overline{\mathcal N}:\overline A\otimes Q\xrightarrow{\cong}\overline E,
 \qquad
 \bar a\otimes x\longmapsto p\bigl(a\widetilde t(x)\bigr),
\]
is an isomorphism of left $\overline A$-modules and right
$Q$-comodules. Moreover, $\overline E^{\co Q}=\overline A$, and
$t:=p\circ\widetilde t$ is a normalized cleaving map, with convolution
inverse $p\circ\widetilde t^{-1}$. In particular,
$\overline A\subseteq\overline E$ is $Q$-cleft and $Q$-Galois.
\end{lemma}

\begin{proof}
The right ideal $J$ is two-sided, since $EJ=EIE\subseteq IE=J$. Since
$I\subseteq E^{\co Q}$ and the coaction $\rho_E$ is an algebra map,
$\rho_E(ie)=(i\otimes1)\rho_E(e)\in J\otimes Q$ for $i\in I$ and
$e\in E$. By \cite[Proposition~7.2.3]{Mo}, the map
$\mathcal N_E:A\otimes Q\to E$, $a\otimes x\mapsto a\widetilde t(x)$, is
an isomorphism of left $A$-modules and right $Q$-comodules. Hence
$J=I\mathcal N_E(A\otimes Q)=\mathcal N_E(I\otimes Q)$, so
$\mathcal N_E$ induces the isomorphism $\overline{\mathcal N}$. Since
$\overline{\mathcal N}(\bar a\otimes1)=p(a)$, the map
$\overline A\to\overline E$ is injective, and taking coinvariants of
$\overline A\otimes Q$ gives $\overline E^{\co Q}=\overline A$. Finally,
$t$ is normalized and right $Q$-colinear because $p$ is a colinear
unital map, and $p\circ\widetilde t^{-1}$ is its convolution inverse
because $p$ is an algebra map. The last assertion is
\cite[Theorem~8.2.4]{Mo}.
\end{proof}

Apply Lemma~\ref{lem:galois-descent} with $Q=\kk[G/H]$,
$A=\mathcal E_{\kk[H]}\subseteq E=\mathcal E_{\Ocal(K)}$, the
cleaving map $\widetilde t$ of
Proposition~\ref{prop:intermediate-normal-basis}, and
$I=\mathfrak a_B$. The required inclusion is
\eqref{eq:B-ideal-two-sided}, and $\mathfrak a_B$ is proper since
$\ev_B$ is a unital surjection onto $\Ocal(K)$. Moreover,
$\ev_B$ induces $\mathcal E_{\kk[H]}/\mathfrak a_B\cong\Ocal(K)$,
and $\mathcal E_{\Ocal(K)}/J_B\cong D$ by
\eqref{eq:D-as-quotient-of-E}. Under these identifications, the
induced map $\Ocal(K)\to D$ is $\jmath$, since $a\#1$ is the image of
$\mu(a)\bowtie1$, and $p\circ\widetilde t=t$ is the map
\eqref{eq:t-gamma-definition}. Hence
\begin{equation}
\label{eq:particular-normal-basis}
 \mathcal N:\Ocal(K)^{\cop}\otimes\kk[G/H]
      \xrightarrow{\cong}D,
 \qquad a\otimes x\longmapsto\jmath(a)t(x),
\end{equation}
is an isomorphism of left $\Ocal(K)$-modules and right
$\kk[G/H]$-comodules, $\jmath$ is injective,
\begin{equation}
 D^{\co\kk[G/H]}=\jmath(\Ocal(K)),
 \label{eq:coinvariants-in-explicit-D}
\end{equation}
and $t$ is a normalized cleaving map for the $\kk[G/H]$-cleft
extension $\jmath(\Ocal(K))\subseteq D$. In particular, $D$ is a
crossed product of $\Ocal(K)$ with $\kk[G/H]$
\cite[Proposition~7.2.3]{Mo}; its action and cocycle are computed in
\S\ref{subsec:induced-quasi-crossed-product}.

For $x\in\kk[G/H]$ we henceforth write
\begin{equation*}
    a\#x
       :=
    \mathcal N(a\otimes x)
       =
    \jmath(a)t(x).
\end{equation*}
In the intermediate crossed product the second factor of
$a\#u$ belongs to $\kk[G]$.

\subsubsection{The mixed cleaving cochain}
\label{subsubsec:mixed-cleaving-cochain}
Let
\[
    \ell:\kk[G]\rightarrow D,
    \qquad
    \ell(u):=\theta(1\bowtie u)=\theta(\mathfrak j(u)).
\]
Since \(\mathfrak j\) is convolution invertible and \(\theta\) is an
algebra map, \(\ell\) is convolution invertible, with inverse
\begin{equation*}
    \ell^{-1}=\theta\circ\mathfrak j^{-1}.
\end{equation*}
By \eqref{eq:quotient-Q-coaction-detailed},
$\rho_D(\ell(u))=\ell(u_1)\otimes\pi(u_2)$. We use the following
standard consequence of the uniqueness of convolution inverses
\cite[Lemma~7.2.6]{Mo}: if $C$ is a coalgebra, $\phi:C\to\kk[G/H]$ is a
coalgebra map, and $f:C\to D$ is convolution invertible with
$\rho_D(f(c))=f(c_1)\otimes\phi(c_2)$, then
\begin{equation}
\label{eq:inverse-coaction}
    \rho_D\bigl(f^{-1}(c)\bigr)=f^{-1}(c_2)\otimes S\bigl(\phi(c_1)\bigr).
\end{equation}
Indeed, $\rho_D\circ f^{-1}$ is the convolution inverse of
$\rho_D\circ f$, because $\rho_D$ is an algebra map, while the
right-hand side of \eqref{eq:inverse-coaction} is a right convolution
inverse of $\rho_D\circ f$:
$f(c_1)f^{-1}(c_4)\otimes\phi(c_2)S(\phi(c_3))=\varepsilon(c)1\otimes1$.
We apply this to $f=t$, with $\phi=\id$, and to $f=\ell$, with
$\phi=\pi$.

For $u\in\kk[G]$, the element $\ell(u_1)t^{-1}(\pi(u_2))$ is
coinvariant: by \eqref{eq:inverse-coaction}, its image under $\rho_D$
is $\ell(u_1)t^{-1}(\pi(u_4))\otimes\pi(u_2)S(\pi(u_3))
=\ell(u_1)t^{-1}(\pi(u_2))\otimes1$. By
\eqref{eq:coinvariants-in-explicit-D} and injectivity of $\jmath$, there
is a unique linear map
$\kappa=\kappa_{\omega,B,\gamma}:\kk[G]\to\Ocal(K)^{\cop}$ such that
\begin{equation}
\label{eq:kappa-detailed-definition}
    \jmath\bigl(\kappa(u)\bigr)
       =
    \ell(u_1)\,t^{-1}\bigl(\pi(u_2)\bigr),
    \qquad
    u\in \kk[G].
\end{equation}
Thus,
$\jmath(\kappa(u_1))t(\pi(u_2))=\ell(u_1)t^{-1}(\pi(u_2))t(\pi(u_3))=\ell(u)$, that is,
\begin{equation}
\label{eq:mixed-cleaving-factorization-algebra}
    \ell(u)
       =
    \jmath(\kappa(u_1))t(\pi(u_2)),
\end{equation}
or equivalently,
\begin{equation}
\label{eq:mixed-cleaving-factorization-vector}
    \mathcal N^{-1}(\ell(u))
       =
    \kappa(u_1)\otimes\pi(u_2),
    \qquad
    \kappa=(\id\otimes\varepsilon_{\kk[G/H]})\circ\mathcal N^{-1}\circ\ell.
\end{equation}
In the convolution algebra
\(\Hom_{\kk}(\kk[G],D)\), this reads
\begin{equation*}
    \ell
       =
    (\jmath\circ\kappa)*(t\circ\pi).
\end{equation*}

The cochain \(\kappa\) is convolution invertible. Indeed, by
\eqref{eq:inverse-coaction} the element
$t(\pi(u_1))\ell^{-1}(u_2)$ is coinvariant, since its image under
$\rho_D$ is
$t(\pi(u_1))\ell^{-1}(u_4)\otimes\pi(u_2)S(\pi(u_3))
=t(\pi(u_1))\ell^{-1}(u_2)\otimes1$. Hence there is a unique linear map
$\kappa^{-1}:\kk[G]\to\Ocal(K)^{\cop}$ with
\begin{equation*}
    \jmath(\kappa^{-1}(u))
       =
    t(\pi(u_1))\ell^{-1}(u_2),
\end{equation*}
and
\[
\begin{aligned}
 \jmath\bigl(\kappa(u_1)\kappa^{-1}(u_2)\bigr)
   &=\ell(u_1)t^{-1}(\pi(u_2))t(\pi(u_3))\ell^{-1}(u_4)
    =\varepsilon_{\kk[G]}(u)1,\\
 \jmath\bigl(\kappa^{-1}(u_1)\kappa(u_2)\bigr)
   &=t(\pi(u_1))\ell^{-1}(u_2)\ell(u_3)t^{-1}(\pi(u_4))
    =\varepsilon_{\kk[G]}(u)1.
\end{aligned}
\]
Since \(\jmath\) is an injective algebra map, \(\kappa^{-1}\) is the
convolution inverse of \(\kappa\).

Finally,
\begin{align}
    \kappa(1)&=1,
    &
    \varepsilon_K\circ\kappa&=\varepsilon_{\kk[G]}, \notag\\
    \kappa(v)&=B(v),
    &&v\in \kk[H], \notag\\
\label{eq:kappa-gamma-restriction-detailed}
    \kappa(\gamma(x)_1)\otimes
       \pi(\gamma(x)_2)
       &=1\otimes x,
    &&x\in \kk[G/H].
\end{align}
We have $\kappa(1)=1$ since $\ell(1)=t(1)=1$. The
counit $\varepsilon$ of $D$ satisfies $\varepsilon\jmath=\varepsilon_K$,
$\varepsilon\ell=\varepsilon_{\kk[G]}$, and $\varepsilon t=\varepsilon_{\kk[G/H]}$;
since $\varepsilon$ is an algebra map, also
$\varepsilon t^{-1}=\varepsilon_{\kk[G/H]}$, and
\eqref{eq:kappa-detailed-definition} gives the claim. For
\(v\in \kk[H]\), we have $\pi(v_2)=\varepsilon(v_2)1$ and
$\ell(v)=\jmath(B(v))$ by \eqref{eq:B-relation-in-quotient}, so
\eqref{eq:kappa-detailed-definition} gives $\kappa(v)=B(v)$. Finally,
$\ell(\gamma(x))=t(x)=\mathcal N(1\otimes x)$, and
\eqref{eq:mixed-cleaving-factorization-vector} with $u=\gamma(x)$ gives
\eqref{eq:kappa-gamma-restriction-detailed}.

One can compute $\kappa$ before passing to $D$. Indeed,
\[
 \kappa(u)=\ev_B\!\left(
 \mathfrak c(u_1)\widetilde t^{-1}(\pi(u_2))\right).
\]
The argument of $\ev_B$ belongs to $\mathcal E_{\kk[H]}$
by applying $\id\otimes\varepsilon_{\kk[G/H]}$ to
$\widetilde{\mathcal N}^{-1}(\mathfrak c(u))$ in
Proposition~\ref{prop:intermediate-normal-basis}. Its image in $D$
is both $\jmath$ of the right-hand side and
$\ell(u_1)t^{-1}(\pi(u_2))$. Now use
\eqref{eq:kappa-detailed-definition} and injectivity of $\jmath$.
Here $\widetilde t^{-1}$ is the convolution inverse of
$\mathfrak c\circ\gamma$. We do not require $\gamma$ to be a coalgebra map.

\begin{remark}
\label{rem:kappa-constant-case}
Suppose that \(G\) is a {\bf constant} finite group, and let
$s:G/H\hookrightarrow G$ be the normalized section of
\S\ref{subsec:cleft-data}, so that $\gamma(\overline g)=s(\overline g)$
and $t(\overline g)=\theta(1\bowtie s(\overline g))$. Write
$g=h_gs(\overline g)$, $h_g\in H$.
Then
\[
    (1\bowtie h_g)(1\bowtie s(\overline g))
       =
    \Theta_\omega^G(h_g,s(\overline g))
       \bowtie g.
\]
Thus,
\[
    1\bowtie g
       =
    \bigl(
       \Theta_\omega^G(h_g,s(\overline g))^{-1}
       \bowtie1
    \bigr)
    (1\bowtie h_g)
    (1\bowtie s(\overline g)).
\]
Passing to the quotient gives
\begin{equation*}
    \kappa(g)
       =
    q\bigl(
       \Theta_\omega^G(h_g,s(\overline g))
    \bigr)^{-1}
    B(h_g).
\end{equation*}
Equivalently,
\begin{equation*}
    \kappa(g)(k)
       =
    \beta_k(h_g,s(\overline g))^{-1}
    B(k,h_g)\qquad (k\in K).
\end{equation*}
\end{remark}

\begin{theorem}
\label{thm:corrected-normal-form}
For \(b\in\Ocal(G)\) and \(u\in \kk[G]\), the quotient map is given,
under the normal-basis identification
\eqref{eq:particular-normal-basis}, by
\begin{equation}
\label{eq:corrected-quotient-map}
    \theta_{K,H,B}(b\bowtie u)
       =
    q(b)\kappa(u_1)\#\pi(u_2).
\end{equation}
In particular,
\[
    D^\omega(K,H,B)
       \cong
    \Ocal(K)^{\cop}\otimes \kk[G/H]
\]
as vector spaces, and
$\ker(\theta_{K,H,B})=I_{K,H,B}$.
\end{theorem}

\begin{proof}
Since
$b\bowtie u=(b\bowtie1)(1\bowtie u)$,
\eqref{eq:mixed-cleaving-factorization-algebra} gives
\[
\begin{aligned}
    \theta(b\bowtie u)
      &=
    \theta(b\bowtie1)\theta(1\bowtie u)
=
    \jmath(q(b))
    \jmath(\kappa(u_1))
    t(\pi(u_2))
=
    q(b)\kappa(u_1)\#\pi(u_2),
\end{aligned}
\]
which proves \eqref{eq:corrected-quotient-map}.

The vector space statement follows from \eqref{eq:particular-normal-basis}.
Passing to normal coordinates by $\mathcal N^{-1}$ does not change
the kernel of the canonical projection.
\end{proof}

\begin{lemma}
\label{lem:function-augmentation-map}
The map $p_G:D^\omega(G)\twoheadrightarrow\kk[G]$ given by $p_G(a\bowtie u):=\varepsilon_G(a)u$ is a strict quasi-Hopf morphism to the ordinary Hopf algebra
$\kk[G]$. Its kernel is
\begin{equation}
 \begin{aligned}
 P_G:=\ker(p_G)&=\Ocal(G)^+\otimes\kk[G]\\
  &=D^\omega(G)(\Ocal(G)^+\bowtie1)
   =(\Ocal(G)^+\bowtie1)D^\omega(G).
 \end{aligned}
 \label{eq:function-augmentation-ideal}
\end{equation}
\end{lemma}
\begin{proof}
The normalization identities for the coadjoint action and for the
universal crossed-product cochains give
\begin{align}
\label{eq:augmentation-normalization-action}
    \varepsilon_G(u\coadj a)
       &=
    \varepsilon_{\kk[G]}(u)\varepsilon_G(a),\\
    \varepsilon_G\bigl(\Theta_\omega^G(u,v)\bigr)
       &=
    \varepsilon_{\kk[G]}(u)\varepsilon_{\kk[G]}(v), \notag
\end{align}
and
\begin{equation}
\label{eq:augmentation-normalization-gamma}
\begin{aligned}
 &\varepsilon_G\bigl(
      \Gamma_\omega^G(u_1)^{(1)}
   \bigr)u_2
 \otimes
 \varepsilon_G\bigl(
      \Gamma_\omega^G(u_1)^{(2)}
   \bigr)u_3
 =
 u_1\otimes u_2.
\end{aligned}
\end{equation}
Using the multiplication formula~\eqref{eq:twisted-double-multiplication-explicit}, we therefore obtain
\begin{align*}
 p_G\bigl((a\bowtie u)(b\bowtie v)\bigr)
   &=
 \varepsilon_G(a)\,
 \varepsilon_G(u_1\coadj b)\,
 \varepsilon_G\bigl(
    \Theta_\omega^G(u_2,v_1)
 \bigr)
 u_3v_2
\\
   &=
 \varepsilon_G(a)\varepsilon_G(b)\,uv=
 p_G(a\bowtie u)p_G(b\bowtie v).
\end{align*}
Likewise, formula~\eqref{eq:twisted-double-coproduct-explicit} and
\eqref{eq:augmentation-normalization-gamma} give
\begin{align*}
 (p_G\otimes p_G)\Delta_\omega(a\bowtie u)
   &=
 \varepsilon_G(a)\,u_1\otimes u_2
=
 \Delta_{\kk[G]}\bigl(p_G(a\bowtie u)\bigr).
\end{align*}
The counit is plainly preserved. Finally, since the associator
\(\Phi_\omega\) lies in \(\Ocal(G)^{\otimes3}\), its image is
\[
    p_G^{\otimes3}(\Phi_\omega)
       =
    (\varepsilon_G\otimes\varepsilon_G\otimes
       \varepsilon_G)(\omega_{321})\,
       1^{\otimes3}
       =
    1^{\otimes3}.
\]
Thus $p_G$ is a surjective quasi-bialgebra morphism.

Its vector-space kernel is $\Ocal(G)^+\otimes\kk[G]$.
The equality with the right ideal generated by the function
augmentation ideal follows from
$(a\bowtie1)(1\bowtie u)=a\bowtie u$.
For the left ideal, the crossed relation, cocommutativity of $\kk[G]$,
and the Hopf identities give
\[
 (a\bowtie1)\mathfrak j(u)
  =\mathfrak j(u_1)
       \bigl((S_{\kk[G]}(u_2)\coadj a)\bowtie1\bigr),
 \qquad \mathfrak j(u):=1\bowtie u.
\]
The coadjoint action preserves $\Ocal(G)^+$, by
\eqref{eq:augmentation-normalization-action}, proving
\eqref{eq:function-augmentation-ideal}.
The finite-dimensional quotient theorem
\cite[Theorem~2.1]{Scha1} gives the quotient quasi-antipode.
The distinguished elements satisfy $\alpha_{D^\omega(G)}=1$ and
$\beta_{D^\omega(G)}=S_G(b_\omega)\bowtie1$, with counit one, so their images
under $p_G$ are both $1$. Since the associator image is also
$1^{\otimes3}$, the inherited antipode is an ordinary Hopf antipode.
By uniqueness it is $S_{\kk[G]}$. Thus $p_G$ is strict for the
ordinary Hopf structure on $\kk[G]$.
\end{proof}

\begin{corollary}
\label{cor:function-augmentation-explicit}
There is a canonical surjective strict quasi-Hopf morphism
\[
 P_{K,H,B}:D^\omega(K,H,B)\longrightarrow\kk[G/H],
 \qquad P_{K,H,B}(a\#x)=\varepsilon_K(a)x.
\]
Its kernel is the two-sided ideal generated by
$\jmath(\Ocal(K)^+)$, and
\[
 P_{K,H,B}\theta_{K,H,B}(b\bowtie u)
       =\varepsilon_G(b)\pi_H(u).
\]
\end{corollary}

\begin{proof}
The strict morphism $\pi_Hp_G$ of
Lemma~\ref{lem:function-augmentation-map} annihilates
$\ker(q_K)\bowtie1$ and sends $r_B(v)$, for $v\in\kk[H]$, to
$\varepsilon_K(B(v))1-\pi_H(v)=0$.
Thus it induces $P_{K,H,B}$. Since $a\#x=\theta(\mu(a)\bowtie\gamma(x))$, its displayed
value follows from $\varepsilon_G\mu=\varepsilon_K$ and
$\pi\gamma=\id$.
Under the normal basis its kernel is
$\Ocal(K)^+\otimes\kk[G/H]$.
Each $a\#x$ with $a\in\Ocal(K)^+$ equals $\jmath(a)t(x)$,
so the kernel is exactly the ideal generated by
$\jmath(\Ocal(K)^+)$. Strictness follows from the factorization
through the surjective strict quotient $\theta_{K,H,B}$.
\end{proof}

\subsection{The induced quasi-crossed-product structure}
\label{subsec:induced-quasi-crossed-product}
We now transport the quasi-Hopf structure of
\(D=D^\omega(K,H,B)\) through the normal-basis isomorphism
\(\mathcal N\) of \eqref{eq:particular-normal-basis}. We compute the product and coproduct by applying
\eqref{eq:corrected-quotient-map} to lifts in $D^\omega(G)$.
We use two facts about the cleft section
\(\gamma=\gamma_H\). First, since \(\kk[G]\) is cocommutative, the
tensor factors of an iterated coproduct of an element of \(\kk[G]\) may
be permuted freely. Second, right \(\kk[G/H]\)-colinearity of
\(\gamma\) and coassociativity give, for \(r,s\geq1\) and
\(x\in\kk[G/H]\),
\begin{equation}
\label{eq:gamma-colinear-legs}
 \gamma(x)_1\otimes\cdots\otimes\gamma(x)_r
 \otimes\pi(\gamma(x)_{r+1})\otimes\cdots\otimes\pi(\gamma(x)_{r+s})
 =\gamma(x_1)_1\otimes\cdots\otimes\gamma(x_1)_r
 \otimes x_2\otimes\cdots\otimes x_{s+1}.
\end{equation}

\subsubsection{The induced action and multiplication cochain}
\label{subsubsec:multiplication-cochain}
For \(x,y\in \kk[G/H]\) and \(a\in\Ocal(K)\), define
\begin{align*}
    x\triangleright_{\omega,B}a
       &:=
    q\bigl(
       \gamma(x)_1\coadj\mu(a)
    \bigr)
    \kappa(\gamma(x)_2),
\\
    \sigma_{\omega,B}(x,y)
       &:=
    q\bigl(
       \Theta_\omega^G(
          \gamma(x)_1,\gamma(y)_1
       )
    \bigr)
    \kappa\bigl(
       \gamma(x)_2\gamma(y)_2
    \bigr),
\end{align*}
where \(\coadj\) is the coadjoint action appearing in
\eqref{eq:twisted-double-multiplication-explicit}. Then
\begin{align}
\label{eq:mixed-product-action}
    t(x)\jmath(a)
       &=
    \jmath\bigl(
       x_1\triangleright_{\omega,B}a
    \bigr)t(x_2),
\\
\label{eq:t-product-sigma}
    t(x)t(y)
       &=
    \jmath\bigl(
       \sigma_{\omega,B}(x_1,y_1)
    \bigr)t(x_2y_2).
\end{align}
Indeed, \(\jmath(a)=\theta(\mu(a)\bowtie1)\) and
\(t(x)=\theta(1\bowtie\gamma(x))\). By
\eqref{eq:twisted-double-multiplication-explicit} and the normalization
of \(\Theta_\omega^G\),
\[
 (1\bowtie u)(b\bowtie1)=(u_1\coadj b)\bowtie u_2,
 \qquad
 (1\bowtie u)(1\bowtie v)=\Theta_\omega^G(u_1,v_1)\bowtie u_2v_2.
\]
Applying \eqref{eq:corrected-quotient-map} gives
\[
\begin{aligned}
 t(x)\jmath(a)
   &=q\bigl(\gamma(x)_1\coadj\mu(a)\bigr)\kappa(\gamma(x)_2)
      \#\pi(\gamma(x)_3),\\
 t(x)t(y)
   &=q\bigl(\Theta_\omega^G(\gamma(x)_1,\gamma(y)_1)\bigr)
      \kappa\bigl(\gamma(x)_2\gamma(y)_2\bigr)
      \#\pi(\gamma(x)_3)\pi(\gamma(y)_3),
\end{aligned}
\]
and \eqref{eq:gamma-colinear-legs} with \(r=2\), \(s=1\), applied to
\(x\) and to \(y\), turns these into
\eqref{eq:mixed-product-action} and \eqref{eq:t-product-sigma}.
Since \(\jmath\) is an algebra map, it follows that for
\(a,\widetilde a\in\Ocal(K)\) and \(x,y\in \kk[G/H]\),
\begin{equation}
\label{eq:corrected-multiplication}
    (a\#x)(\widetilde a\#y)
       =
    a\,
    \bigl(
       x_1\triangleright_{\omega,B}\widetilde a
    \bigr)
    \sigma_{\omega,B}(x_2,y_1)
    \#x_3y_2.
\end{equation}

The action is the ordinary quotient-conjugation action.
Let $x\cdot a$ denote the action of $\kk[G/H]$ on $\Ocal(K)$
induced by conjugation. It is well defined since $H$ centralizes $K$.
By \eqref{eq:kappa-gamma-restriction-detailed} and cocommutativity of
$\kk[G]$,
\[
 \pi(\gamma(x)_1)\otimes\kappa(\gamma(x)_2)=x\otimes1.
\]
Thus
\begin{equation}
 \begin{aligned}
 x\triangleright_{\omega,B}a
   &=q\bigl(\gamma(x)_1\coadj\mu(a)\bigr)
       \kappa(\gamma(x)_2)\\
   &=\bigl(\pi(\gamma(x)_1)\cdot a\bigr)
       \kappa(\gamma(x)_2)=x\cdot a.
 \end{aligned}
 \label{eq:induced-action-is-conjugation}
\end{equation}
In particular, the action is independent of the auxiliary lift,
cleft section, and trivialization $B$.

By \S\ref{subsubsec:quotient-normal-basis},
\(\jmath(\Ocal(K))=D^{\co\kk[G/H]}\subseteq D\) is a
\(\kk[G/H]\)-cleft extension with normalized cleaving map \(t\).
Hence \cite[Proposition~7.2.3]{Mo} applies. The crossed-product action and
cocycle that it constructs from \(t\) are
\(\jmath(x\triangleright_{\omega,B}a)=t(x_1)\jmath(a)t^{-1}(x_2)\) and
\begin{equation}
 \jmath\bigl(\sigma_{\omega,B}(x,y)\bigr)
   =t(x_1)t(y_1)t^{-1}(x_2y_2).
 \label{eq:sigma-convolution-factorization}
\end{equation}
Indeed, applying \eqref{eq:mixed-product-action} gives
\[
 t(x_1)\jmath(a)t^{-1}(x_2)
   =\jmath(x_1\triangleright_{\omega,B}a)\,t(x_2)t^{-1}(x_3)
   =\jmath(x\triangleright_{\omega,B}a),
\]
and likewise \eqref{eq:t-product-sigma}, together with the fact that
multiplication of \(\kk[G/H]\) is a coalgebra map, gives
\[
 t(x_1)t(y_1)t^{-1}(x_2y_2)
   =\jmath\bigl(\sigma_{\omega,B}(x_1,y_1)\bigr)\,t(x_2y_2)t^{-1}(x_3y_3)
   =\jmath\bigl(\sigma_{\omega,B}(x,y)\bigr).
\]
In particular, \(\sigma_{\omega,B}\) is convolution invertible, and the
pair \((\triangleright_{\omega,B},\sigma_{\omega,B})\) satisfies the
normalization, twisted-module and cocycle identities of a crossed
product \cite[Lemma~7.1.2]{Mo}. Since \(\jmath\) is an injective
algebra map, \(\jmath\circ\sigma_{\omega,B}^{-1}\) is the convolution
inverse of \(\jmath\circ\sigma_{\omega,B}\) in
\(\Hom_\kk(\kk[G/H]\otimes\kk[G/H],D)\). The map
\((x,y)\mapsto t(x)t(y)\) has convolution inverse
\((x,y)\mapsto t^{-1}(y)t^{-1}(x)\), and \(t\circ m\) has convolution
inverse \(t^{-1}\circ m\), where \(m\) is the multiplication of
\(\kk[G/H]\), a coalgebra map. Hence
\eqref{eq:sigma-convolution-factorization} gives
\begin{equation}
 \jmath\bigl(\sigma_{\omega,B}^{-1}(x,y)\bigr)
   =t(x_1y_1)t^{-1}(y_2)t^{-1}(x_2).
 \label{eq:sigma-convolution-inverse}
\end{equation}

\subsubsection{The coproduct cochain}

Write
\(
    \Gamma_\omega^G(u)
       =
    \Gamma_\omega^G(u)^{(1)}
       \otimes
    \Gamma_\omega^G(u)^{(2)}
\)
and define
\begin{equation*}
    \tau_{\omega,B}(x)
       :=
    q\bigl(
       \Gamma_\omega^G(\gamma(x)_1)^{(1)}
    \bigr)
    \kappa(\gamma(x)_2)
\otimes
    q\bigl(
       \Gamma_\omega^G(\gamma(x)_1)^{(2)}
    \bigr)
    \kappa(\gamma(x)_3),
    \qquad x\in \kk[G/H].
\end{equation*}
Then
\begin{equation}
\label{eq:delta-t}
   \Delta_D(t(x))
      =
   \left(
      \tau_{\omega,B}(x_1)^{(1)}\#x_2
   \right)
   \otimes
   \left(
      \tau_{\omega,B}(x_1)^{(2)}\#x_3
   \right).
\end{equation}
Indeed, \eqref{eq:twisted-double-coproduct-explicit} and
\eqref{eq:corrected-quotient-map} give
\[
\begin{aligned}
 \Delta_D(t(x))
   &=(\theta\otimes\theta)\Delta_\omega(1\bowtie\gamma(x))
    =\theta\bigl(\Gamma_\omega^G(\gamma(x)_1)^{(1)}\bowtie\gamma(x)_2\bigr)
     \otimes
     \theta\bigl(\Gamma_\omega^G(\gamma(x)_1)^{(2)}\bowtie\gamma(x)_3\bigr)\\
   &=\Bigl(q\bigl(\Gamma_\omega^G(\gamma(x)_1)^{(1)}\bigr)
           \kappa(\gamma(x)_2)\#\pi(\gamma(x)_4)\Bigr)
     \otimes
     \Bigl(q\bigl(\Gamma_\omega^G(\gamma(x)_1)^{(2)}\bigr)
           \kappa(\gamma(x)_3)\#\pi(\gamma(x)_5)\Bigr),
\end{aligned}
\]
where cocommutativity was used to renumber the legs of
\(\gamma(x)\). Now \eqref{eq:gamma-colinear-legs} with \(r=3\),
\(s=2\) gives \eqref{eq:delta-t}.

Since the function part has the opposite coproduct,
\(\Delta_D(\jmath(a))=\jmath(a_2)\otimes\jmath(a_1)\). Multiplying
by \eqref{eq:delta-t} gives
\begin{equation}
\label{eq:corrected-coproduct}
    \Delta_{\omega,B}(a\#x)
       =
    \Bigl(
       a_2
       \tau_{\omega,B}(x_1)^{(1)}
       \#x_2
    \Bigr)\otimes
    \Bigl(
       a_1
       \tau_{\omega,B}(x_1)^{(2)}
       \#x_3
    \Bigr).
\end{equation}
By \S\ref{subsubsec:mixed-cleaving-cochain}, the counit of \(D\)
satisfies $\varepsilon\circ\jmath=\varepsilon_K$ and
$\varepsilon\circ t=\varepsilon_{\kk[G/H]}$, so
\begin{equation}
\label{eq:corrected-counit}
    \varepsilon_{\omega,B}(a\#x)
       =
    \varepsilon_K(a)\varepsilon_{\kk[G/H]}(x).
\end{equation}

The cochain \(\tau_{\omega,B}\) is convolution invertible. Let
\(T(x):=t(x_1)\otimes t(x_2)\); since \(\kk[G/H]\) is cocommutative,
\(T\) has convolution inverse \(T^{-1}(x)=t^{-1}(x_1)\otimes t^{-1}(x_2)\).
In \(\Hom_\kk(\kk[G/H],D\otimes D)\), \eqref{eq:delta-t} reads
\(\Delta_D\circ t=((\jmath\otimes\jmath)\circ\tau_{\omega,B})*T\), and
\(\Delta_D\circ t\) is invertible with inverse \(\Delta_D\circ t^{-1}\),
since \(\Delta_D\) is an algebra map. Hence
\((\jmath\otimes\jmath)\circ\tau_{\omega,B}=(\Delta_D\circ t)*T^{-1}\)
is convolution invertible in \(\Hom_\kk(\kk[G/H],D\otimes D)\). Its
inverse lies in the finite-dimensional unital subalgebra
\(\Hom_\kk\bigl(\kk[G/H],\jmath(\Ocal(K))\otimes\jmath(\Ocal(K))\bigr)\),
because a finite-dimensional unital subalgebra is closed under taking
inverses: left multiplication by an element that is invertible in the
larger algebra is injective, hence bijective, on the subalgebra.
Since \(\jmath\otimes\jmath\) is an injective algebra map, this inverse
is \((\jmath\otimes\jmath)\circ\tau_{\omega,B}^{-1}\) for a unique
convolution inverse \(\tau_{\omega,B}^{-1}\) of \(\tau_{\omega,B}\).

\subsubsection{The associator}

Let
\[
    \overline\omega
       :=
    (q\otimes q\otimes q)(\omega_{321})
       =
    \overline\omega^{(1)}
       \otimes
    \overline\omega^{(2)}
       \otimes
    \overline\omega^{(3)}
       \in
    \Ocal(K)^{\otimes3}.
\]
Since \(\theta(b\bowtie1)=q(b)\#1\), the quotient associator is
\begin{equation}
\label{eq:corrected-associator}
    \Phi_{K,H,B}
       :=
    \theta_{K,H,B}^{\otimes3}(\Phi_\omega)
       =
    \bigl(
       \overline\omega^{(1)}\#1
    \bigr)
    \otimes
    \bigl(
       \overline\omega^{(2)}\#1
    \bigr)
    \otimes
    \bigl(
       \overline\omega^{(3)}\#1
    \bigr).
\end{equation}
Thus, in normal form,
\[
    D^\omega(K,H,B)
       =
    \Ocal(K)^{\cop}
       \#_{\sigma_{\omega,B}}^{
          \tau_{\omega,B},\Phi_{K,H,B}}
    \kk[G/H].
\]
The identities satisfied by
\(\tau_{\omega,B}\) are the
\(\Phi_{K,H,B}\)-twisted crossed-coproduct identities. They follow
from the quasi-coassociativity and pentagon identities in the quotient.

\subsection{The transported quasi-Hopf structure}

\begin{proposition}
\label{prop:corrected-quotient-morphism}
Equip $\Ocal(K)^{\cop}\otimes \kk[G/H]$
with the multiplication
\eqref{eq:corrected-multiplication}, coproduct
\eqref{eq:corrected-coproduct}, counit
\eqref{eq:corrected-counit}, and associator
\eqref{eq:corrected-associator}.  Then the map
\[
    \theta_{K,H,B}:D^\omega(G)\rightarrow
       \Ocal(K)^{\cop}
       \#_{\sigma_{\omega,B}}^{
          \tau_{\omega,B},\Phi_{K,H,B}}
       \kk[G/H],\qquad
\theta_{K,H,B}(b\bowtie u)
       =
    q(b)\kappa(u_1)\#\pi(u_2)
\]
is a surjective strict quasi-Hopf algebra morphism for the transported
quasi-antipode \eqref{eq:transported-quotient-quasi-antipode}, with
kernel $I_{K,H,B}$. In particular,
\begin{equation}
\label{eq:quotient-structure-identities}
\begin{aligned}
    \theta_{K,H,B}\bigl(
       (b\bowtie u)(\widetilde b\bowtie v)
    \bigr)
       &=
    \theta_{K,H,B}(b\bowtie u)
    \theta_{K,H,B}(\widetilde b\bowtie v),
\\
    \Delta_{\omega,B}
    \theta_{K,H,B}(b\bowtie u)
       &=
    (\theta_{K,H,B}\otimes\theta_{K,H,B})
    \Delta_\omega(b\bowtie u),\\
    \Phi_{K,H,B}
       &=
    \theta_{K,H,B}^{\otimes3}(\Phi_\omega).
\end{aligned}
\end{equation}
\end{proposition}

\begin{proof}
Let $\Psi:=\mathcal N^{-1}$ be the normal-basis identification.
In normal coordinates the map in the statement is $\Psi\circ\theta$, where $\theta$ is the
canonical quotient morphism of
Proposition~\ref{prop:quasi-hopf-ideal}.
Surjectivity and the kernel statement follow from
Theorem~\ref{thm:corrected-normal-form}.

The computations in \S\ref{subsec:induced-quasi-crossed-product} identify
\eqref{eq:corrected-multiplication},
\eqref{eq:corrected-coproduct},
\eqref{eq:corrected-counit}, and
\eqref{eq:corrected-associator}
with the multiplication, coproduct, counit, and associator transported
through $\Psi$. Thus they give
\eqref{eq:quotient-structure-identities}.
If $(\overline S,\overline\alpha,\overline\beta)$ is the inherited
quotient quasi-antipode, the transported quasi-antipode is
\begin{equation}
 S_{\omega,B}:=\Psi\circ\overline S\circ\Psi^{-1},\qquad
 \alpha_{\omega,B}:=\Psi(\overline\alpha),\qquad
 \beta_{\omega,B}:=\Psi(\overline\beta).
 \label{eq:transported-quotient-quasi-antipode}
\end{equation}
The quasi-antipode identities follow by transport, and
$\Psi\circ\theta$ is strict by construction.
\end{proof}

\section{Classification of quasi-Hopf quotient pairs}
\label{sec:quasi-classification}
We recover the triple $(K,H,B)$ from an arbitrary quasi-Hopf quotient pair of $D^\omega(G)$.

\subsection{The classification theorem}
\label{subsec:classification-theorem}
\begin{definition}
\label{def:quotient-pair}
A \emph{quasi-Hopf quotient pair} of $D^\omega(G)$ is a pair $(D,\theta)$
consisting of a finite-dimensional quasi-Hopf algebra $D$ and a surjective
strict quasi-Hopf algebra morphism $\theta:D^\omega(G)\twoheadrightarrow D$.
Two quotient pairs $(D_1,\theta_1)$ and $(D_2,\theta_2)$ are
\emph{equivalent} if there is a strict quasi-Hopf algebra isomorphism
$f:D_1\xrightarrow{\cong}D_2$ such that $f\circ\theta_1=\theta_2$.
\end{definition}

The strictness requirement fixes the quasi-antipode on the target.
Indeed, for any surjective quasi-bialgebra morphism
$\theta:D^\omega(G)\twoheadrightarrow D$, we have
$S_\omega(\ker\theta)=\ker\theta$ by \cite[Theorem~2.1]{Scha1}.
Thus $D$ has a unique quasi-antipode $(S_D,\alpha,\beta)$ for which
$\theta$ is strict, determined by
\[
 S_D\theta=\theta S_\omega,\qquad
 \alpha=\theta(\alpha_{D^\omega(G)}),\qquad \beta=\theta(\beta_{D^\omega(G)}).
\]
Every other quasi-antipode on the same quasi-bialgebra $D$ has
the form $(uS_D(-)u^{-1},u\alpha,\beta u^{-1})$ for a unique unit
$u\in D$ \cite[Proposition~1.1]{Dr}.
Moreover, if $\theta_1,\theta_2$ are strict
and $f$ is a quasi-bialgebra isomorphism with $f\circ\theta_1=\theta_2$,
then $f$ is strict, since $\theta_1$ is surjective.

\begin{lemma}
\label{lem:uniqueness-triple}
The quotient pairs associated with
\((K,H,B)\) and \((K',H',B')\) are equivalent if and only if
$(K,H,B)=(K',H',B')$.
\end{lemma}

\begin{proof}
Equal triples give the same defining ideal and therefore equivalent
quotient pairs, independently of the normal-basis choices. Conversely,
write $\theta:=\theta_{K,H,B}$ and $\theta':=\theta_{K',H',B'}$, with
function-part embeddings $\jmath$ and $\jmath'$, and let $f$ be a strict
isomorphism with $f\theta=\theta'$. Then $\ker\theta=\ker\theta'$.
Since $\theta(b\bowtie1)=\jmath(q_K(b))$ and $\jmath$ is injective by
Theorem~\ref{thm:corrected-normal-form}, we have
$\ker\theta\cap(\Ocal(G)\bowtie1)=\ker(q_K)\bowtie1$, and similarly for
$\theta'$. Hence $\ker(q_K)=\ker(q_{K'})$, so $K=K'$. Moreover,
$f\circ\jmath=\jmath'$, since both send $q_K(b)$ to
$\theta'(b\bowtie1)$.

Thus, $f$ maps the ideal generated by $\jmath(\Ocal(K)^+)$ onto
the ideal generated by $\jmath'(\Ocal(K)^+)$. By
Corollary~\ref{cor:function-augmentation-explicit}, $f$ therefore induces
an isomorphism $g:\kk[G/H]\to\kk[G/H']$ with
$g\circ P_{K,H,B}=P_{K,H',B'}\circ f$. Evaluating on
$\theta(1\bowtie u)$ gives $g(\pi_H(u))=\pi_{H'}(u)$ for all
$u\in\kk[G]$. Since $g$ is an isomorphism with $g(1)=1$, the condition
$(\id\otimes\pi_H)\Delta(v)=v\otimes1$ is equivalent to
$(\id\otimes\pi_{H'})\Delta(v)=v\otimes1$. The respective coinvariant
subalgebras are $\kk[H]$ and $\kk[H']$ by the exact Hopf algebra
sequences of the two normal subgroup schemes. Hence $H=H'$.

Finally, for $v\in\kk[H]$,
\[
 \jmath'(B'(v))=\theta'(1\bowtie v)=f\theta(1\bowtie v)
   =f\jmath(B(v))=\jmath'(B(v)),
\]
and injectivity of $\jmath'$ gives $B=B'$.
\end{proof}

\begin{lemma}
\label{lem:function-quasi-hopf-subalgebra}
For the structure in \S\ref{subsubsec:double-structure}, the
function part $\Ocal(G)\bowtie1\subseteq D^\omega(G)$ satisfies
\[
 \Delta_\omega(a\bowtie1)=(a_2\bowtie1)\otimes(a_1\bowtie1),\qquad
 S_\omega(a\bowtie1)=S_G(a)\bowtie1,
\]
with $\Phi_\omega\in(\Ocal(G)\bowtie1)^{\otimes3}$ and
$\alpha_{D^\omega(G)},\beta_{D^\omega(G)}\in\Ocal(G)\bowtie1$.
Thus it is a quasi-Hopf subalgebra, with opposite function coproduct
and associator $\omega_{321}$.
Its image under a strict quasi-Hopf quotient is again a quasi-Hopf
subalgebra. When that image is identified with $\Ocal(K)$,
its associator is $(q_K^{\otimes3})(\omega_{321})$.
\end{lemma}
\begin{proof}
All assertions follow from \S\ref{subsubsec:double-structure}
except possibly the restriction of the inverse antipode.
The restriction of $s_0$ to the function part is $S_G$,
and $S_G^2=\id$. Thus $s_0^{-1}$ has the same restriction.
The quasi-Hopf identities restrict to the function part since its
coproduct and antipode take values in the indicated spaces and all
distinguished tensors belong to the corresponding tensor powers of
this subalgebra. A strict quotient preserves these identities.
\end{proof}

\begin{lemma}[Coinvariants of a quotient]
\label{lem:coinvariants-of-reconstructed-quotient}
Let $\varphi:D^\omega(G)\twoheadrightarrow D$ be a surjective strict
quasi-Hopf algebra morphism. Suppose its function image is identified with
$\Ocal(K)$ for a closed subgroup scheme $K\subseteq G$,
so that $\varphi(a\bowtie1)=q_K(a)$.
Let $H\subseteq G$ be a normal closed subgroup scheme and suppose
there is a surjective strict quasi-Hopf algebra morphism
$\overline q:D\twoheadrightarrow\kk[G/H]$ satisfying
\begin{equation}
 \overline q\circ\varphi=\pi_H\circ p_G,
 \label{eq:qbar-phi-factorization}
\end{equation}
where $p_G$ is the map of Lemma~\ref{lem:function-augmentation-map}.
Assume
\begin{equation}
 \dim_\kk D=\dim_\kk\Ocal(K)\,\dim_\kk\kk[G/H].
 \label{eq:dimension-D-AK-Q}
\end{equation}
Define
$\rho:D\rightarrow D\otimes \kk[G/H]$, $\rho(d)=(\id_D\otimes\overline q)\Delta_D(d)$,
and let
\[
    \ell:=\varphi\circ\mathfrak j:\kk[G]\rightarrow D,
    \qquad
    \ell^{-1}:=\varphi\circ\mathfrak j^{-1},
\]
where $\mathfrak j(u)=1\bowtie u$ is the canonical cleaving map of
$D^\omega(G)$ and $\mathfrak j^{-1}$ is its convolution inverse.
Then the following hold.

\begin{enumerate}
\item
The map \(\rho\) is an ordinary right \(\kk[G/H]\)-comodule-algebra
structure on \(D\).  More explicitly,
\begin{equation}
\label{eq:rho-explicit-arbitrary-quotient}
    \rho\bigl(\varphi(a\bowtie u)\bigr)
       =
    \varphi(a\bowtie u_1)\otimes\pi_H(u_2),
    \qquad
    a\in\Ocal(G),\qquad u\in\kk[G].
\end{equation}

\item
The canonical map
\begin{equation*}
\operatorname{can}:
D\otimes_{\Ocal(K)}D
\rightarrow D\otimes \kk[G/H],\qquad
    d\otimes_{\Ocal(K)}e\mapsto
    d e_{(0)}\otimes e_{(1)},
\end{equation*}
where
$\rho(e)=e_{(0)}\otimes e_{(1)}$,
is a vector-space isomorphism.

\item
The map $t:=\ell\circ\gamma_H:\kk[G/H]\to D$ is a normalized cleaving map
for $\rho$, and the coinvariant subalgebra is precisely the function part:
\begin{equation*}
    D^{\co \kk[G/H]}
       :=
    \left\{
       d\in D
       \ \middle|\
       \rho(d)=d\otimes1
    \right\}
       =
    \Ocal(K).
\end{equation*}
In particular, $\Ocal(K)\subseteq D$ is a $\kk[G/H]$-cleft extension.

\item
The map $\ell$ is convolution invertible, with convolution inverse
$\ell^{-1}$, and
\begin{equation}
\label{eq:ell-H-values-in-AK}
    \ell\bigl(\kk[H]\bigr)\subseteq \Ocal(K),
    \qquad
    \ell^{-1}\bigl(\kk[H]\bigr)\subseteq \Ocal(K).
\end{equation}
Thus, the restricted map
\[
    \ell_H:=\ell|_{\kk[H]}:
       \kk[H]\rightarrow \Ocal(K)
\]
is convolution invertible as an \(\Ocal(K)\)-valued map.
\end{enumerate}
\end{lemma}

\begin{proof}
We first verify that \(\rho\) is an ordinary coaction. The
associator of \(D\) is
$ \Phi_D
       =
    \varphi^{\otimes3}(\Phi_\omega)$,
and, since \(\Phi_\omega\) belongs to the function-algebra part,
$\Phi_D\in \Ocal(K)^{\otimes3}$.
By \eqref{eq:qbar-phi-factorization},
$\overline q(q_K(a))=\overline q\varphi(a\bowtie1)=\varepsilon_G(a)1$
for $a\in\Ocal(G)$, so $\overline q(b)=\varepsilon_K(b)1$ for $b\in\Ocal(K)$.
Hence normalization of the
associator gives
\begin{equation}
\label{eq:associator-killed-by-qbar}
    (\id_D\otimes\overline q\otimes\overline q)(\Phi_D)
       =1\otimes1\otimes1
       =(\id_D\otimes\overline q\otimes\overline q)(\Phi_D^{-1}).
\end{equation}
Applying
\(\id_D\otimes\overline q\otimes\overline q\)
to the quasi-coassociativity identity for \(\Delta_D\), and using
\eqref{eq:associator-killed-by-qbar}, gives
\[
    (\rho\otimes\id_{\kk[G/H]})\rho
       =
    (\id_D\otimes\Delta_{\kk[G/H]})\rho.
\]
The counit identity is immediate. Since both \(\Delta_D\) and
\(\overline q\) are algebra maps, \(\rho\) is also an algebra map.

We next prove the explicit formula
\eqref{eq:rho-explicit-arbitrary-quotient}.  The normalization of the
coproduct correction \(\Gamma_\omega^G\) in~\eqref{eq:twisted-double-coproduct-explicit} gives
\begin{equation*}
    (\id_{D^\omega(G)}\otimes p_G)
    \Delta_\omega(a\bowtie u)
       =
    (a\bowtie u_1)\otimes u_2.
\end{equation*}
Using \eqref{eq:qbar-phi-factorization}, we obtain
\begin{align*}
    \rho\bigl(\varphi(a\bowtie u)\bigr)
       &=
    \bigl(\varphi\otimes(\overline q\circ\varphi)\bigr)
    \Delta_\omega(a\bowtie u)\\
   &=
    \bigl(\varphi\otimes(\pi_H\circ p_G)\bigr)
    \Delta_\omega(a\bowtie u)
    =\varphi(a\bowtie u_1)\otimes\pi_H(u_2),
\end{align*}
as claimed.

For \(a\in \Ocal(K)\), the opposite function-algebra coproduct gives
$\Delta_D(a)=a_2\otimes a_1$.
Hence
\[
    \rho(a)
       =
    a_2\otimes\overline q(a_1)
       =
    a_2\otimes\varepsilon_K(a_1)1
       =
    a\otimes1.
\]
Thus
\begin{equation}
\label{eq:AK-contained-in-coinvariants}
    \Ocal(K)\subseteq D^{\co \kk[G/H]}.
\end{equation}
We now prove (3) and the first assertion of (4). Since $\varphi$ is an
algebra map and $\mathfrak j^{-1}$ is the convolution inverse of
$\mathfrak j$, the map $\ell^{-1}$ is the convolution inverse of $\ell$,
and \eqref{eq:rho-explicit-arbitrary-quotient} gives
\[
    \rho(\ell(u))
       =
    \ell(u_1)\otimes\pi_H(u_2).
\]
Since $\gamma_H$ is unital, counital and right $\kk[G/H]$-colinear,
$t=\ell\circ\gamma_H$ satisfies $t(1)=1$,
$\varepsilon\circ t=\varepsilon_{\kk[G/H]}$ and
\[
\rho(t(x))=\ell(\gamma_H(x)_1)\otimes\pi_H(\gamma_H(x)_2)
=t(x_1)\otimes x_2.
\]
By Takeuchi's criterion
\cite[Lemma~5.2.10]{Mo}, $t$ is convolution invertible as soon as its
restriction to the coradical of $\kk[G/H]$ is. By
\S\ref{subsec:cleft-data}, this coradical is spanned by the grouplike
elements $g\in(G/H)(\kk)$, and $\gamma_H(g)=s(g)$ is grouplike.
Thus $t(g)=\ell(s(g))$ is a unit with inverse $\ell^{-1}(s(g))$. Hence $t$ is
a normalized cleaving map, $D^{\co \kk[G/H]}\subseteq D$ is a
$\kk[G/H]$-cleft extension, and
$D^{\co \kk[G/H]}\otimes\kk[G/H]\to D$, $z\otimes x\mapsto zt(x)$,
is a linear isomorphism \cite[Proposition~7.2.3]{Mo}. Comparing
dimensions with \eqref{eq:dimension-D-AK-Q} gives
$\dim_\kk D^{\co \kk[G/H]}=\dim_\kk\Ocal(K)$. Together with
\eqref{eq:AK-contained-in-coinvariants}, this proves
$D^{\co \kk[G/H]}=\Ocal(K)$.

For (2), the canonical map is balanced over $\Ocal(K)$ since
$\rho(ae)=(a\otimes1)\rho(e)$ for every $a\in\Ocal(K)$. It is
surjective since the map
\[
 d\otimes x\longmapsto dt^{-1}(x_1)\otimes_{\Ocal(K)}t(x_2)
\]
is a right inverse.
Indeed, the image of this tensor under $\operatorname{can}$ is
$dt^{-1}(x_1)t(x_2)\otimes x_3=d\otimes x$. The normal basis in
(3) makes $D$ a free left $\Ocal(K)$-module of rank $[G:H]$.
Thus $D\otimes_{\Ocal(K)}D$ and $D\otimes\kk[G/H]$
have the same dimension, proving bijectivity.

Finally, let \(v\in\kk[H]\).  The standard coinvariant
description of the Hopf algebra exact sequence
\[
    \kk[H]\rightarrow
    \kk[G]\overset{\pi_H}{\rightarrow}
    \kk[G/H]
\]
gives
$(\id\otimes\pi_H)\Delta(v)=v\otimes1$.
Therefore, by
\eqref{eq:rho-explicit-arbitrary-quotient},
\[
\begin{aligned}
    \rho(\ell(v))
       &=
    \ell(v_1)\otimes\pi_H(v_2)
       =
    \ell(v)\otimes1.
\end{aligned}
\]
Thus
$\ell(v)\in D^{\co \kk[G/H]}=\Ocal(K)$.

It remains to check the convolution inverse. Since \(\rho\) is an
algebra map, the map
\[
    \rho\circ\ell^{-1}:
       \kk[H]\rightarrow D\otimes \kk[G/H]
\]
is the convolution inverse of
$\rho\circ\ell|_{\kk[H]}:
       v\mapsto\ell(v)\otimes1$.
But $v\mapsto\ell^{-1}(v)\otimes1$
is also a convolution inverse of the latter map. Uniqueness of the
convolution inverse therefore gives
$\rho(\ell^{-1}(v))
       =
    \ell^{-1}(v)\otimes1$.
Hence
$ \ell^{-1}(v)\in D^{\co \kk[G/H]}=\Ocal(K)$.
This proves \eqref{eq:ell-H-values-in-AK} and completes the proof.
\end{proof}

\begin{theorem}
\label{thm:quotient-classification}
The assignment $(K,H,B)\mapsto\bigl(D^\omega(K,H,B),\theta_{K,H,B}\bigr)$
constructed in \S\ref{sec:explicit-quotient} determines a bijection between
the set of triples $(K,H,B)$ as in Definition~\ref{def:triple} and the set
of equivalence classes of quasi-Hopf quotient pairs of $D^\omega(G)$.
\end{theorem}

\begin{proof}
By Proposition~\ref{prop:quasi-hopf-ideal} and Theorem~\ref{thm:corrected-normal-form}, every triple $(K,H,B)$ as in the statement determines a quasi-Hopf quotient pair
\[
\theta_{K,H,B}:D^\omega(G)\twoheadrightarrow D^\omega(K,H,B).
\]
By Lemma~\ref{lem:uniqueness-triple}, two such quasi-Hopf quotient pairs are equivalent if and only if their triples coincide. Thus, it remains to prove that every quasi-Hopf quotient pair of $D^\omega(G)$ is obtained in this way.

Let $\varphi:D^\omega(G)\twoheadrightarrow D$
be a surjective strict quasi-Hopf algebra morphism, so that $(D,\varphi)$ is a quasi-Hopf quotient pair. We will recover successively $K$, $H$ and $B$ from $\varphi$, and then show that $\varphi$ factors through $\theta_{K,H,B}$ by an isomorphism.

\medskip
\noindent
\emph{Step 1. Construction and normality of $K$.}
Consider the restriction of \(\varphi\) to the function algebra part
\[
    \varphi_0:
    \Ocal(G)^{\cop}
       \rightarrow D,
    \qquad
    \varphi_0(a)=\varphi(a\bowtie1).
\]
For \(a\in\Ocal(G)\), formula~\eqref{eq:twisted-double-coproduct-explicit} and the normalization
of \(\Gamma_\omega^G\) give
\[
    \Delta_\omega(a\bowtie1)
       =
    (a_2\bowtie1)\otimes(a_1\bowtie1),
    \qquad
    \varepsilon_\omega(a\bowtie1)=\varepsilon_G(a).
\]
Thus $\varphi_0$ is a unital algebra map compatible with the
coproduct and counit, and its image has a coassociative coproduct.
We do not regard the whole quasi-Hopf algebra $D$ as an ordinary
bialgebra. Set
\[
    J_K:=\ker(\varphi_0)\subseteq\Ocal(G).
\]
Then \(J_K\) is an ideal and a coideal of
\(\Ocal(G)^{\cop}\).  By
Lemma~\ref{lem:function-quasi-hopf-subalgebra}, the restriction of the
quasi-antipode to the function part is the ordinary antipode of
\(\Ocal(G)^{\cop}\).  Hence, for \(a\in J_K\),
\[
   \varphi_0(S_G(a))
      =S_D(\varphi_0(a))
      =0.
\]
Thus \(S_G(J_K)\subseteq J_K\), so \(J_K\) is a Hopf ideal. Hence
there is a unique closed subgroup scheme \(K\subseteq G\) such that
\[
    J_K=\ker(q_K),
    \qquad
    q_K:\Ocal(G)\twoheadrightarrow\Ocal(K).
\]
Identifying the image of \(\varphi_0\) with
\(\Ocal(K)^{\cop}\), we have
\[
    \varphi(\Ocal(G)\bowtie1)=\Ocal(K),
    \qquad
    \varphi(a\bowtie1)=q_K(a).
\]

It remains to prove that \(K\) is normal in \(G\). Let
$\mathfrak j(u)=1\bowtie u$ be the canonical cleaving map of the crossed
product $D^\omega(G)=\Ocal(G)^{\cop}\#_{\Theta_\omega^G}\kk[G]$,
and let $\mathfrak j^{-1}$ be its convolution inverse
(\S\ref{subsubsec:double-structure}). In general
$\mathfrak j^{-1}(u)\neq 1\bowtie S_{\kk[G]}(u)$. By
\eqref{eq:twisted-double-multiplication-explicit} and the normalization
$\Theta_\omega^G(u,1)=\varepsilon(u)1$,
\begin{equation}
\label{eq:crossed-relation-cleaving}
    \mathfrak j(u)(a\bowtie1)
       =
    \bigl((u_1\coadj a)\bowtie1\bigr)
    \mathfrak j(u_2),
\end{equation}
and hence, applying \eqref{eq:crossed-relation-cleaving} to $u_1$ and
using $\mathfrak j(u_1)\mathfrak j^{-1}(u_2)=\varepsilon(u)1$,
\begin{equation}
\label{eq:action-recovered-cleaving}
    \mathfrak j(u_1)(a\bowtie1)\mathfrak j^{-1}(u_2)
       =
    \bigl((u_1\coadj a)\bowtie1\bigr)\mathfrak j(u_2)\mathfrak j^{-1}(u_3)
       =
    (u\coadj a)\bowtie1.
\end{equation}
This is the computation of $\Ad^\omega_u(a\#1)$ in
\S\ref{subsubsec:B-compatibility}, carried out in $D^\omega(G)$.

Now let \(a\in J_K\) and \(u\in \kk[G]\). Since
$a\bowtie1\in\ker(\varphi)$
and \(\ker(\varphi)\) is a two-sided ideal of \(D^\omega(G)\), we have
\[
    \mathfrak j(u_1)(a\bowtie1)\mathfrak j^{-1}(u_2)
       \in\ker(\varphi).
\]
Using \eqref{eq:action-recovered-cleaving}, this says
$(u\coadj a)\bowtie1\in\ker(\varphi)$.
Applying the restriction of \(\varphi\) to the function part yields
$q_K(u\coadj a)=0$.
Therefore,
$u\coadj J_K\subseteq J_K$ for every $u\in\kk[G]$.

The coadjoint action of \(\kk[G]\) on \(\Ocal(G)\) is dual
to the conjugation morphism
\[
    G\times G\rightarrow G,
    \qquad
    (x,g)\mapsto x^{-1}gx.
\]
Thus, stability of \(J_K\) under the coadjoint action is equivalent to
the assertion that conjugation restricts to a morphism
$G\times K\rightarrow K$.
Hence, \(K\) is a normal closed subgroup scheme of \(G\).

\medskip
\noindent
\emph{Step 2. Construction of \(H\).}
Let $I:=\ker(\varphi)$.
By Step~1, we identify the image
$\varphi(\Ocal(G)^{\cop}\bowtie1)$ with $\Ocal(K)^{\cop}$.
Its augmentation ideal is
$\Ocal(K)^+:=\ker(\varepsilon_K:\Ocal(K)\to\kk)$.

By Lemma~\ref{lem:function-augmentation-map},
$p_G:D^\omega(G)\twoheadrightarrow\kk[G]$ is a strict quasi-Hopf
morphism with kernel $P_G$ given by
\eqref{eq:function-augmentation-ideal}.
We use this map to construct the quotient by the function
augmentation ideal in $D$.

Now set $J:=I+P_G\subseteq D^\omega(G)$.
Both $I$ and $P_G$ are kernels of strict quasi-Hopf morphisms.
Their sum is a two-sided ideal and coideal stable under $S_\omega$.
Thus
\[
 \overline D:=D^\omega(G)/J
\]
inherits the quasi-Hopf structure of $D^\omega(G)$.
We identify $D$ with $D^\omega(G)/I$ to compute $\overline D$.
Since \(q_K\) is
surjective and preserves the counit,
\[
    q_K\bigl(\Ocal(G)^+\bigr)
       =
    \Ocal(K)^+.
\]
Using the surjectivity of \(\varphi\), equation
\eqref{eq:function-augmentation-ideal} therefore gives
\begin{align*}
    \varphi(P_G)
       &=
    D\,q_K\bigl(\Ocal(G)^+\bigr)
=
    D\Ocal(K)^+.
\end{align*}
This now yields a canonical isomorphism
\begin{equation*}
    \overline D
       \cong
    D/D\Ocal(K)^+.
\end{equation*}
In particular, \(D\Ocal(K)^+\) is the kernel of the induced
surjective quasi-Hopf algebra morphism
$\overline q:D\twoheadrightarrow\overline D$.

Since \(P_G\subseteq J\), the quotient map \(D^\omega(G)\twoheadrightarrow
\overline D\) factors uniquely through \(D^\omega(G)/P_G\cong \kk[G]\).  Thus there
is a unique surjective morphism of quasi-bialgebras
$\pi:\kk[G]\twoheadrightarrow\overline D$
such that
\begin{equation*}
    \overline q\circ\varphi
       =
    \pi\circ p_G.
\end{equation*}
Equivalently,
\begin{equation}
\label{eq:Dbar-map-explicit}
    \overline q\bigl(
       \varphi(a\bowtie u)
    \bigr)
       =
    \varepsilon_G(a)\pi(u),
    \qquad
    a\in\Ocal(G),\qquad u\in\kk[G].
\end{equation}

The associator of \(\overline D\) is trivial, since
\[
    \Phi_{\overline D}
       =
    (\overline q\circ\varphi)^{\otimes3}(\Phi_\omega)
       =
    \pi^{\otimes3}
       \bigl(p_G^{\otimes3}(\Phi_\omega)\bigr)
       =
    1^{\otimes3}.
\]
The distinguished elements of the ambient double are
$\alpha_{D^\omega(G)}=1$ and $\beta_{D^\omega(G)}=S_G(b_\omega)\bowtie1$, and the latter
has counit one. Their images in the quotient by the function
augmentation ideal are both $1$. Thus the inherited quasi-antipode
already satisfies the ordinary Hopf antipode identities on
$\overline D$. By uniqueness of the Hopf antipode, $\pi$ is a
surjective Hopf morphism, and $\overline q$ is strict when
$\overline D$ is equipped with this ordinary Hopf structure.

A Hopf algebra quotient of \(\kk[G]\) is dual to a Hopf subalgebra
of \(\Ocal(G)\), that is, to a quotient morphism of \(G\) onto a finite group
scheme. The kernel of this faithfully flat morphism is a normal closed
subgroup scheme, and the target is the quotient of \(G\) by this
kernel (see \cite{J,W}).
Hence there is a unique normal closed subgroup scheme
$H\subseteq G$
and a Hopf algebra isomorphism
$\overline D\cong\kk[G/H]$
under which
$\pi=\pi_H:
       \kk[G]\twoheadrightarrow\kk[G/H]$.
Thus
\begin{equation*}
    D/D\Ocal(K)^+
       \cong
    \kk[G/H].
\end{equation*}
Under this identification, equation
\eqref{eq:Dbar-map-explicit} becomes
\begin{equation}
\label{eq:quotient-to-G-over-H}
    \overline q\bigl(
       \varphi(a\bowtie u)
    \bigr)
       =
    \varepsilon_G(a)\pi_H(u).
\end{equation}

The exact Hopf algebra sequence associated with \(H\subseteq G\)
gives
\begin{equation*}
    \ker(\pi_H)
       =
    \kk[G]\kk[H]^+
       =
    \kk[H]^+\kk[G],
\end{equation*}
and
\begin{equation}
\label{eq:H-as-coinvariants-in-group-algebra}
    \kk[H]
       =
    \left\{
       v\in\kk[G]
       \ \middle|\
       (\id\otimes\pi_H)\Delta(v)=v\otimes1
    \right\}.
\end{equation}
In particular, for every \(v\in\kk[H]\),
\begin{equation*}
    \overline q\bigl(\varphi(1\bowtie v)\bigr)
       =
    \pi_H(v)
       =
    \varepsilon_{\kk[H]}(v)1.
\end{equation*}

We finally record the dimension formula, which will also be used in Step~5 below. By Lemma~\ref{lem:function-quasi-hopf-subalgebra}, the function part
$\Ocal(K)^{\cop}$
is a quasi-Hopf subalgebra of \(D\), with associator
$\omega_K:=q_K^{\otimes3}(\omega_{321})$. By the quasi-Hopf freeness
theorem \cite[Theorem~3.2]{Scha2}, $D$ is free as a right
$\Ocal(K)$-module. Let $r$ be its rank. Since
$\overline D=D/D \Ocal(K)^+\cong D\otimes_{\Ocal(K)}\kk$,
where \(\kk\) is the trivial \(\Ocal(K)\)-module defined by the
counit, we have
$\dim_{\kk}(\overline D)=r$.
Thus,
\begin{equation}
\label{eq:dimension-of-arbitrary-quotient}
\begin{aligned}
    \dim_{\kk}D
       &=
    \dim_{\kk}\Ocal(K)\,
    \dim_{\kk}\overline D
=
    |K|\,[G:H].
\end{aligned}
\end{equation}
This completes the construction of $H$.
Equations~\eqref{eq:quotient-to-G-over-H} and
\eqref{eq:dimension-of-arbitrary-quotient} are the hypotheses
\eqref{eq:qbar-phi-factorization} and \eqref{eq:dimension-D-AK-Q} of
Lemma~\ref{lem:coinvariants-of-reconstructed-quotient}.
Thus its coinvariant identity and the assertions about $\ell$ and
$\ell^{-1}$ are available for Steps~3 and~4.

\medskip
\noindent
\emph{Step 3. \(K\) and \(H\) centralize each other.}
Let \(\ell=\varphi\circ\mathfrak j\) and \(\ell^{-1}=\varphi\circ\mathfrak j^{-1}\)
be as in Lemma~\ref{lem:coinvariants-of-reconstructed-quotient}. By that
lemma, both
$\ell\bigl(\kk[H]\bigr)$ and $\ell^{-1}\bigl(\kk[H]\bigr)$
are contained in the commutative function algebra
$\Ocal(K)^{\cop}$.

Let \(v\in\kk[H]\), let \(a\in\Ocal(K)\), and choose
\(\widetilde a\in\Ocal(G)\) with
$q_K(\widetilde a)=a$.
The cleft crossed-product identity established in Step~1 gives
\[
    \mathfrak j(v_1)
    (\widetilde a\bowtie1)
    \mathfrak j^{-1}(v_2)
       =
    (v\coadj\widetilde a)\bowtie1.
\]
Applying \(\varphi\), we obtain
\[
    q_K(v\coadj\widetilde a)
       =
    \ell(v_1)a\ell^{-1}(v_2).
\]
All three factors on the right belong to the commutative algebra
\(\Ocal(K)\).  Therefore,
\begin{align*}
    q_K(v\coadj\widetilde a)
       &=
    a\,\ell(v_1)\ell^{-1}(v_2)
=
    \varepsilon_{\kk[H]}(v)a.
\end{align*}
Thus the coadjoint action of \(\kk[H]\) on
\(\Ocal(K)\) is trivial, or equivalently, the conjugation
morphism
$H\times K\rightarrow K$
is the projection onto \(K\).  Hence \(K\) and \(H\) centralize each
other.

\medskip
\noindent
\emph{Step 4. Construction of \(B\).}
By Lemma~\ref{lem:coinvariants-of-reconstructed-quotient},
$\ell|_{\kk[H]}$ takes values in $\Ocal(K)$ and is convolution
invertible there. Define
\begin{equation}
\label{eq:B-reconstructed-from-quotient}
    B:\kk[H]\rightarrow\Ocal(K),\qquad
    B(v):=\ell(v)=\varphi(1\bowtie v).
\end{equation}
Moreover,
\[
    B(1)=1,
    \qquad
    \varepsilon_K(B(v))
       =
    \varepsilon_{\kk[H]}(v),
\]
since \(\varphi\) preserves the unit and counit. It remains to
verify that \(B\) satisfies the two \(\omega\)-bicharacter identities
and the twisted \(G\)-equivariance identity.

We show that $B$ is an $\omega$-bicharacter. For $v,w\in\kk[H]$, the multiplication in $D^\omega(G)$ gives
\[
(1\bowtie v)(1\bowtie w)
=
\Theta_\omega^G(v_1,w_1)\bowtie v_2w_2.
\]
Applying $\varphi$ and using \eqref{eq:B-reconstructed-from-quotient} gives
\[
B(v)B(w)
=
q_K(\Theta_\omega^G(v_1,w_1))B(v_2w_2).
\]
By the definition of $\Theta_\omega$ and
\eqref{eq:universal-restriction-identities}, this is equivalent to
\[
B(vw)
=
\bigl(\Theta_\omega^{K,H}\bigr)^{-1}(v_1,w_1)B(v_2)B(w_2),
\]
which is precisely the twisted multiplicativity identity
\eqref{eq:omega-bicharacter}.

The function part of $D$ has coproduct $\Delta_K^{\cop}$.
Applying $\varphi\otimes\varphi$ to the coproduct of $1\bowtie v$
therefore gives
\begin{align*}
   \Delta_K^{\cop}(B(v))
      &=
   q_K\!\left(
      \Gamma_\omega^G(v_1)^{(1)}
   \right)B(v_2)
   \otimes
   q_K\!\left(
      \Gamma_\omega^G(v_1)^{(2)}
   \right)B(v_3)\\
      &=
   \Lambda_\omega^{K,H}(v_1)_{21}
   \bigl(B(v_2)\otimes B(v_3)\bigr).
\end{align*}
Applying the flip, using the commutativity of \(\Ocal(K)\), and then using
the cocommutativity of \(\kk[H]\), gives
\begin{align*}
   \Delta_K(B(v))
      &=
   \bigl(B(v_3)\otimes B(v_2)\bigr)
   \Lambda_\omega^{K,H}(v_1)=
   \bigl(B(v_1)\otimes B(v_3)\bigr)
   \Lambda_\omega^{K,H}(v_2).
\end{align*}
This is precisely the second identity in the definition of an
\(\omega\)-bicharacter.

It remains to prove $G$-invariance. For \(v\in\kk[H]\),
Lemma~\ref{lem:coinvariants-of-reconstructed-quotient} and the definition
of \(B\) give that \(\ell(v)=B(v)\in \Ocal(K)\).
Since $\ker(q_K)\bowtie1\subseteq\ker(\varphi)$ and
$a\bowtie u=(a\bowtie1)(1\bowtie u)$, the whole subspace
$\ker(q_K)\otimes\kk[G]$ lies in $\ker\varphi$. Thus $\varphi$ factors through the coefficient-reduced crossed product
\eqref{eq:coefficient-reduced-crossed-product}:
\[
   \varphi_K:\mathcal E_{\Ocal(K)}\twoheadrightarrow D,
   \qquad
   \varphi_K(q_K(a)\#u)=\varphi(a\bowtie u).
\]
For \(a\in \Ocal(K)\) and \(v\in\kk[H]\),
\(\varphi_K(a\#v)=a\,\ell(v)=aB(v)\), so the restriction of
\(\varphi_K\) to \(\mathcal E_{\kk[H]}\) is \(\ev_B\).
We have shown that \(B\) is normalized, convolution invertible, and
satisfies the first identity in \eqref{eq:omega-bicharacter}, so
Lemma~\ref{lem:universal-crossed-conjugation} applies. Since
\(\varphi_K\) is an algebra map and
\(\varphi_K(1\#v)=B(v)=\varphi_K(B(v)\#1)\),
\[
   \varphi_K\bigl(\Ad_u^\omega(1\#v)\bigr)
     =\varphi_K(\mathfrak c(u_1))\,B(v)\,\varphi_K(\mathfrak c^{-1}(u_2))
     =\varphi_K\bigl(\Ad_u^\omega(B(v)\#1)\bigr)
\]
for all \(u\in\kk[G]\) and \(v\in\kk[H]\). By
Lemma~\ref{lem:universal-crossed-conjugation}, both crossed conjugates lie
in \(\mathcal E_{\kk[H]}\), where \(\varphi_K\) is
\(\ev_B\). Hence
\[
   \ev_B\bigl(\Ad_u^\omega(s_B(v))\bigr)=0,
   \qquad u\in\kk[G],\quad v\in\kk[H],
\]
and Lemma~\ref{lem:universal-crossed-conjugation} gives
\[
   \rho_1^*(B)
      =
   \Xi_\omega^{K,H}\rho_2^*(B)
   \qquad
   \text{in }\Ocal(K\times G\times H)^\times.
\]
Thus \(B\) satisfies the full scheme-theoretic twisted equivariance
condition, without reducing to \(\kk\)-points.

\medskip
\noindent
\emph{Step 5. Factorization through $D^\omega(K,H,B)$.}
Let $I_{K,H,B}\subseteq D^\omega(G)$
be the quasi-Hopf ideal defined in \S\ref{sec:explicit-quotient}.  By construction,
\[
\ker q_K\bowtie1\subseteq\ker\varphi.
\]
Moreover, for $v\in\kk[H]$, equation
\eqref{eq:B-reconstructed-from-quotient} gives
\[
\varphi\bigl(\mu_K(B(v))\bowtie1-1\bowtie v\bigr)=0.
\]
Hence, $I_{K,H,B}\subseteq\ker\varphi$.
Therefore, $\varphi$ factors uniquely through the quotient:
\[
\begin{tikzcd}[column sep=large]
D^\omega(G)
\arrow[two heads]{r}{\theta_{K,H,B}}
\arrow[two heads,swap]{dr}{\varphi}
&
D^\omega(K,H,B)
\arrow[two heads,dashed]{d}{F}
\\
&
D .
\end{tikzcd}
\]
Thus, $F\theta_{K,H,B}=\varphi$.

It remains to show that $F$ is an isomorphism. By \eqref{eq:dimension-of-arbitrary-quotient},
\[
    \dim_{\kk}D=|K|[G:H].
\]
On the other hand, the normal-form theorem gives
\[
    \dim_{\kk}D^\omega(K,H,B)=|K|[G:H].
\]
Hence the surjective morphism
\[
    F:D^\omega(K,H,B)\twoheadrightarrow D
\]
is an isomorphism. It is a strict quasi-Hopf algebra isomorphism since $F\theta_{K,H,B}=\varphi$, both $\theta_{K,H,B}$ and $\varphi$ are strict,
and $\theta_{K,H,B}$ is surjective.

Thus every quotient pair $(D,\varphi)$ determines a triple $(K,H,B)$
and an isomorphism of quotient pairs
\[
\bigl(D^\omega(K,H,B),\theta_{K,H,B}\bigr)
\cong
(D,\varphi).
\]
Together with Lemma~\ref{lem:uniqueness-triple}, this proves the
bijection.
\end{proof}

\subsection{Quotients of quotients and common quotients}
\label{subsec:quotients-of-quotients}
We now record several consequences of Theorem~\ref{thm:quotient-classification}, which are the twisted analogues of \cite[Corollaries~3.10--3.11, Proposition~3.12, and Corollary~3.13]{AG}.

\begin{corollary}
\label{cor:quotient-of-quotient}
Let $\bigl(D^\omega(K,H,B),\theta_{K,H,B}\bigr)$
be a quasi-Hopf quotient pair of $D^\omega(G)$, and let
\[\varphi:D^\omega(K,H,B)\twoheadrightarrow D\]
be a surjective strict quasi-Hopf algebra morphism. Then the quasi-Hopf quotient pair
$(D,\varphi\theta_{K,H,B})$
is equivalent to $\bigl(D^\omega(K',H',B'),\theta_{K',H',B'}\bigr)$
for a unique triple consisting of normal closed subgroup schemes
$K',H'$ of $G$ which centralize each other and satisfy $K'\subseteq K$
and $H\subseteq H'$, and a $G$-invariant $\omega$-bicharacter
$B':\kk[H']\rightarrow\Ocal(K')$
such that
\begin{equation}
\iota_{K',K}^*\circ B
=
B'\circ\iota_{H,H'}
:
\kk[H]\rightarrow\Ocal(K').
\label{eq:twisted-quotient-order}
\end{equation}
(Here $\iota_{K',K}^*:\Ocal(K)\twoheadrightarrow\Ocal(K')$
is restriction of functions and $\iota_{H,H'}:\kk[H]\hookrightarrow\kk[H']$
is induced by the inclusion $H\subseteq H'$.)
\end{corollary}

\begin{proof}
The composite $\varphi\theta_{K,H,B}:D^\omega(G)\twoheadrightarrow D$
is a quasi-Hopf quotient map. By Theorem~\ref{thm:quotient-classification}, there is a unique triple
$(K',H',B')$ and an equivalence of quasi-Hopf quotient pairs
\[
f:D^\omega(K',H',B')\xrightarrow{\cong}D
\]
such that $\varphi\theta_{K,H,B}=f\theta_{K',H',B'}$.
Restricting this equality to the function algebra $\Ocal(G)$ gives
\[\varphi|_{\Ocal(K)}\circ q_K
=
f|_{\Ocal(K')}\circ q_{K'},\]
hence
\[
(f|_{\Ocal(K')})^{-1}\circ\varphi|_{\Ocal(K)}
:
\Ocal(K)\twoheadrightarrow\Ocal(K')
\]
is a surjective Hopf algebra map whose composite with $q_K$ is $q_{K'}$.
Thus $\ker q_K\subseteq\ker q_{K'}$, so $K'\subseteq K$ inside $G$.

Next let $v\in\kk[H]^+$. Since $\theta_{K,H,B}(1\bowtie v)=B(v)\#1$,
we have
\[
f^{-1}\varphi(B(v)\#1)
=
\theta_{K',H',B'}(1\bowtie v).
\]
By the first step, the left-hand side belongs to the function part
$\Ocal(K')\#1$ of $D^\omega(K',H',B')$. Since $v\in\kk[H]^+$ and all maps
preserve the counit, it lies in $\Ocal(K')^+\#1$. Applying the map
$P_{K',H',B'}$ of Corollary~\ref{cor:function-augmentation-explicit}, which
kills $\Ocal(K')^+\#1$, gives
$$\pi_{H'}(v)=P_{K',H',B'}\theta_{K',H',B'}(1\bowtie v)=0.$$
Thus $\pi_{H'}(v)=\varepsilon_{\kk[H]}(v)1$ for every
$v\in\kk[H]$. In particular
$(\id\otimes\pi_{H'})\Delta(v)=v\otimes1$, so
\eqref{eq:H-as-coinvariants-in-group-algebra} gives
$\kk[H]\subseteq\kk[H']$ and hence $H\subseteq H'$.

Finally, let $r:=(f|_{\Ocal(K')})^{-1}\circ\varphi|_{\Ocal(K)}$ be the
surjection of the first step. Since $r\circ q_K=q_{K'}$, it is restriction
of functions, i.e., $r=\iota_{K',K}^*$. Let $v\in\kk[H]\subseteq\kk[H']$.
Evaluating $\varphi\theta_{K,H,B}=f\theta_{K',H',B'}$ on $1\bowtie v$ and
using $\theta_{K,H,B}(1\bowtie v)=B(v)\#1$ and
$\theta_{K',H',B'}(1\bowtie v)=B'(v)\#1$ gives
\[
 f\bigl(\iota_{K',K}^*(B(v))\#1\bigr)=\varphi\bigl(B(v)\#1\bigr)
   =f\bigl(B'(v)\#1\bigr).
\]
Since $f$ and $a\mapsto a\#1$ are injective
(Theorem~\ref{thm:corrected-normal-form}),
$\iota_{K',K}^*(B(v))=B'(v)$ for every $v\in\kk[H]$. This is
\eqref{eq:twisted-quotient-order}.
\end{proof}

\begin{corollary}
\label{cor:converse-quotient-map}
Let $\bigl(D^\omega(K,H,B),\theta_{K,H,B}\bigr)$ and
$\bigl(D^\omega(K',H',B'),\theta_{K',H',B'}\bigr)$
be two quasi-Hopf quotient pairs of $D^\omega(G)$.  Suppose
$K\subseteq K'$, $H'\subseteq H$, and
\begin{equation}
q\circ B'
=
B\circ\iota_{H',H}
:
\kk[H']\rightarrow\Ocal(K),
\label{eq:twisted-map-compatibility}
\end{equation}
where $q=\iota_{K,K'}^*:\Ocal(K')\twoheadrightarrow\Ocal(K)$.
Then there is a unique surjective strict quasi-Hopf algebra morphism
\[
\varphi:
D^\omega(K',H',B')
\twoheadrightarrow
D^\omega(K,H,B)
\]
such that $\theta_{K,H,B}=\varphi\theta_{K',H',B'}$.
\end{corollary}

\begin{proof}
We compare the quasi-Hopf ideals in $D^\omega(G)$.  Since $K\subseteq K'$, one has
\[
\ker q_{K'}\subseteq\ker q_K.
\]
Let $v\in\kk[H']$.  The $B'$-relation defining
$I_{K',H',B'}$ is
\[
r'_v
=
\mu_{K'}(B'(v))\bowtie1-1\bowtie v.
\]
Applying $\theta_{K,H,B}$ gives
$\theta_{K,H,B}(1\bowtie v)=B(v)\#1$,
since $v\in\kk[H']\subseteq\kk[H]$.  On the other hand,
\[
\theta_{K,H,B}(\mu_{K'}(B'(v))\bowtie1)
=
q_K(\mu_{K'}(B'(v)))\#1.
\]
Using $q_K=q\,q_{K'}$, $q_{K'}\mu_{K'}=\id_{\Ocal(K')}$, and
\eqref{eq:twisted-map-compatibility}, we obtain
\[
q_K(\mu_{K'}(B'(v)))
=
q(B'(v))
=
B(v).
\]
Hence, $\theta_{K,H,B}(r'_v)=0$.  Therefore,
\[
I_{K',H',B'}\subseteq I_{K,H,B}
=
\ker\theta_{K,H,B}.
\]
The universal property of the quotient yields a unique surjective algebra map
\[
\varphi:
D^\omega(K',H',B')\twoheadrightarrow D^\omega(K,H,B)
\]
satisfying $\theta_{K,H,B}=\varphi\theta_{K',H',B'}$.
Since both quasi-Hopf algebra structures are induced from $D^\omega(G)$, the same equality implies
\[
\Delta_{\omega,B}\varphi
=
(\varphi\otimes\varphi)\Delta_{\omega,B'},
\qquad
\Phi_{K,H,B}
=
\varphi^{\otimes3}(\Phi_{K',H',B'}),
\]
and similarly for the counit and quasi-antipode. Thus $\varphi$ is
a strict quasi-Hopf algebra morphism.

Finally, uniqueness follows from the surjectivity of $\theta_{K',H',B'}$.
\end{proof}

\begin{lemma}
\label{lem:gluing-identities}
Let \(L,H,H'\subseteq G\) be normal closed subgroup schemes and suppose that \(L\) centralizes
both \(H\) and \(H'\).   The following are identities of invertible regular functions on $L\times L\times H\times H'$ and on
$L\times G\times H\times H'$, respectively:
\begin{equation}
\label{eq:glue-first-variable}
 \beta_h(a,b)\beta_{h'}(a,b)
 \beta_a(h,h')\beta_b(h,h')
 =\beta_{ab}(h,h')\beta_{hh'}(a,b),
\end{equation}
and
\begin{equation}
\label{eq:glue-equivariance-factor}
 \beta_{x^{-1}ax}(h,h')^{-1}
 \Xi_\omega^{L,H}(a,x,h)
 \Xi_\omega^{L,H'}(a,x,h')
 =
 \Xi_\omega^{L,HH'}(a,x,hh')
 \beta_a(xhx^{-1},xh'x^{-1})^{-1}.
\end{equation}
\end{lemma}

\begin{proof}
We derive the identities from the already constructed double, using
universal points over coordinate algebras. This makes the argument
valid for nonreduced schemes as well.

Recall from Remark~\ref{rem:cop-gauge-equivalent} that $\mathcal D_0$ has
the same algebra as $D^\omega(G)$, with $a\#u=a\bowtie u$.
Restrict its function part to $\Ocal(L)$ by the quotient map $q_L$.
Normality of $L$ makes $\ker(q_L)\otimes\kk[G]$ a two-sided ideal
generated by $\ker(q_L)\#1$. It is a coideal since $\ker(q_L)$ is a
Hopf ideal of $\Ocal(G)$ and $\Delta_0$ is multiplicative. In the
quotient $\Ocal(L)$ embeds by $f\mapsto f\#1$, and we keep writing
$\mathfrak j(u)$ for the image of $1\#u$.

Let $\Theta_\omega^L=q_L\circ\Theta_\omega^G$ and
$\Upsilon_\omega^L=(q_L\otimes q_L)\circ\Upsilon_\omega$.
For points $h\in H$ and $h'\in H'$ over a common commutative
$\kk$-algebra, the product and coproduct formulas give
\[
 \mathfrak j(h)\mathfrak j(h')=\Theta_\omega^L(h,h')\mathfrak j(hh'),\qquad
 \Delta_0\mathfrak j(h)=\Upsilon_\omega^L(h)(\mathfrak j(h)\otimes \mathfrak j(h)),
\]
where each group-scheme point is viewed as a grouplike element
after base change. Since $L$ centralizes $H$ and $H'$, the units
$\mathfrak j(h),\mathfrak j(h')$ commute with functions on $L$.
Computing $\Delta_0(\mathfrak j(h)\mathfrak j(h'))$ in two ways and
cancelling $\mathfrak j(hh')\otimes\mathfrak j(hh')$ on the right gives
\[
 \Delta_L\bigl(\Theta_\omega^L(h,h')\bigr)
                 \Upsilon_\omega^L(hh')
 =\Upsilon_\omega^L(h)\Upsilon_\omega^L(h')
       \bigl(\Theta_\omega^L(h,h')\otimes
             \Theta_\omega^L(h,h')\bigr).
\]
On $L\times L\times H\times H'$ its two sides are, respectively,
\[
 \beta_{ab}(h,h')\beta_{hh'}(a,b),\qquad
 \beta_h(a,b)\beta_{h'}(a,b)\beta_a(h,h')\beta_b(h,h'),
\]
by \eqref{eq:beta-gamma-centralizing-restriction}.
This proves \eqref{eq:glue-first-variable}.

For the second identity, let $x$ be a point of $G$ over the same
base. Write $\Xi_\omega$ for $\Xi_\omega^{L,HH'}$ and its restrictions.
Conjugation by the unit $\mathfrak j(x)$ is an algebra automorphism.
The computation in the proof of
Lemma~\ref{lem:universal-crossed-conjugation}, with $L$ in place of $K$,
gives
\[
 \Ad_{\mathfrak j(x)}\mathfrak j(h)
      =\Xi_\omega(a,x,h)\mathfrak j(xhx^{-1}),\qquad
 \bigl(\Ad_{\mathfrak j(x)}f\bigr)(a)=f(x^{-1}ax).
\]
Applying this automorphism to $\mathfrak j(h)\mathfrak j(h')$ in the two
possible ways and comparing the coefficient of $\mathfrak j(xhh'x^{-1})$
gives
\begin{equation*}
\beta_{x^{-1}ax}(h,h')\Xi_\omega(a,x,hh')=\Xi_\omega(a,x,h)\Xi_\omega(a,x,h')
                   \beta_a(xhx^{-1},xh'x^{-1}).
\end{equation*}
Rearrangement proves \eqref{eq:glue-equivariance-factor}.

More precisely, for the first calculation take the universal
$h,h'$ over $\Ocal(H\times H')$ and compare coefficients in
$\Ocal(L)^{\otimes2}\otimes\Ocal(H\times H')$.
For the second use the universal $x,h,h'$ over
$\Ocal(G\times H\times H')$ and compare coefficients in
$\Ocal(L\times G\times H\times H')$.
Both identities therefore hold over the entire schemes, including
their nonreduced components.
\end{proof}

\begin{lemma}
\label{lem:twisted-gluing}
Let \(H,H'\subseteq G\) be normal closed subgroup schemes, let \(L\subseteq G\) be a normal closed subgroup scheme which centralizes
both \(H\) and \(H'\), and let
\[
   B:\kk[H]\to\Ocal(L),
   \qquad
   B':\kk[H']\to\Ocal(L)
\]
be \(G\)-invariant \(\omega\)-bicharacters whose restrictions to
\(\kk[H\cap H']\) agree. Then there is a unique \(G\)-invariant
\(\omega\)-bicharacter
\[
   \Psi_{B,B'}:\kk[HH']\longrightarrow\Ocal(L)
\]
whose restrictions to \(H\) and \(H'\) are \(B\) and \(B'\).  If
\(m:H\times H'\to HH'\) is multiplication, then
\begin{equation}
\label{eq:twisted-gluing}
   (\id_L\times m)^*(\Psi_{B,B'})(a,h,h')
      =\beta_a(h,h')^{-1}B(a,h)B'(a,h').
\end{equation}
\end{lemma}

\begin{proof}
Let $T:=HH'$ and $I:=H\cap H'$. The multiplication map
$m:H\times H'\to T$ is faithfully flat. Indeed, $H'/I\cong T/H$,
and $m$ identifies with the base change of $H'\to T/H$ along
$T\to T/H$ via $(h,h')\mapsto(hh',h')$.

Work over $L$, write $T_L:=L\times T$, and let $a$ denote the
universal point of $L$. Since $L$ centralizes $T$, the restriction
$\beta_a(h,k)$ is a normalized $2$-cocycle on $T_L$ with values in
$\mathbb G_{m,L}$. Indeed, restricting the associativity identity for
\eqref{eq:twisted-double-multiplication-explicit} to $L\times T^3$
gives
\[
 \beta_a(h,k)\beta_a(hk,r)=\beta_a(k,r)\beta_a(h,kr)
\]
because $T$ acts trivially on $\Ocal(L)$. This defines a central
extension over $L$,
\[
 \widetilde T=T_L\times_L\mathbb G_{m,L},\qquad
 (h,z)(k,w)=(hk,zw\beta_a(h,k)).
\]
Write $\widetilde H,\widetilde H'$ for the inverse images of
$H_L,H'_L$. These normal subgroup schemes intersect in the inverse
image $\widetilde I$ of $I_L$. The multiplicativity identities in
the second variable for $B,B'$ say precisely that
\[
 \chi(h,z)=zB(a,h),\qquad \chi'(h',z)=zB'(a,h')
\]
are characters of $\widetilde H$ and $\widetilde H'$. They agree
on $\widetilde I$. Moreover, $G$-invariance of $B$, restricted to
conjugation by $H'$, says that $\chi$ is invariant under conjugation
by $\widetilde H'$. Indeed the first variable $a$ is fixed, and
conjugation of $(h,1)$ has central factor
\[
 \frac{\beta_a(x,h)\beta_a(xh,x^{-1})}
      {\beta_a(x,x^{-1})}=\Xi_\omega(a,x,h),
 \qquad x\in H'.
\]
The equivariance equation for $B$ is exactly that the value of
$\chi$ is unchanged.

The map $\widetilde H\times_L\widetilde H'\to\widetilde T$ given
by multiplication is faithfully flat. Indeed, in the coordinates
$(h,h',z,zw\beta_a(h,h'))$ on its source it is the product of the
base change of $m$ with the projection onto the last coordinate.
If $uv=u'v'$ then $u^{-1}u'=vv'^{-1}$ belongs to $\widetilde I$.
Thus $\chi(u)\chi'(v)=\chi(u')\chi'(v')$ on the fiber product,
since $\chi$ and $\chi'$ agree on $\widetilde I$. Faithfully flat
descent defines a unique regular morphism
$\widetilde\Psi:\widetilde T\to\mathbb G_{m,L}$ with
$\widetilde\Psi(uv)=\chi(u)\chi'(v)$. It is a character.
In fact, rewriting
\[
 (uv)(u'v')=u(vu'v^{-1})(vv')
\]
and using the preceding conjugation invariance proves
multiplicativity after the faithfully flat pullback, hence on
$\widetilde T$ itself. Its restriction to the central
$\mathbb G_{m,L}$ is the identity.

Let $\Psi(a,h)=\widetilde\Psi(h,1)$. Then
$\Psi(a,hk)=\beta_a(h,k)^{-1}\Psi(a,h)\Psi(a,k)$,
so the second-variable bicharacter identity is established. Taking
$h\in H$ and $k=h'\in H'$ gives
\eqref{eq:twisted-gluing}, and proves that the restrictions
are $B,B'$. Thus $\Psi$ is an invertible regular function on
$L\times HH'$ with the required normalization.

The first-variable identity follows by pulling back along
$\id_{L\times L}\times m$. Indeed,
\begin{align*}
 \Psi(ab,hh')
  &=\beta_{ab}(h,h')^{-1}\beta_h(a,b)\beta_{h'}(a,b)
         B(a,h)B(b,h)B'(a,h')B'(b,h')\\
  &=\beta_{hh'}(a,b)\Psi(a,hh')\Psi(b,hh'),
\end{align*}
where the second equality is \eqref{eq:glue-first-variable}.
Finally, the equivariance identities for $B,B'$ and
\eqref{eq:glue-equivariance-factor} give
\[
 \Psi(x^{-1}ax,hh')=
       \Xi_\omega(a,x,hh')\Psi(a,xhh'x^{-1})
\]
on $L\times G\times H\times H'$. Faithfully flat descent gives
both identities on their stated domains. Every morphism and every
product used above is over its indicated base scheme, so the proof
also applies to nonreduced $L,H,H'$. Any other bicharacter with the
same restrictions has the same pullback \eqref{eq:twisted-gluing};
faithful flatness proves uniqueness.
\end{proof}

\begin{lemma}
\label{lem:twisted-equalizer}
Let $(K,H,B)$ and $(K',H',B')$ be triples. Set
\[
 R(a,t):=B(a,t)B'(a,t)^{-1}\qquad\text{on }(K \cap K')\times(H\cap H'),
\]
and let $L\subseteq K \cap K'$ be the closed subscheme cut out by the
coefficients of $R-1$ in the $H\cap H'$ variable, that is, the kernel of
\[
K \cap K' \longrightarrow\underline{\Hom}_{\mathrm{gp}}(H\cap H',\GGm),
 \qquad a\longmapsto R(a,-).
\]
Then $L$ is a normal closed subgroup scheme of $G$ which centralizes both
$H$ and $H'$, and there is a unique $G$-invariant $\omega$-bicharacter
\[
   \Psi_{B,B'}:\kk[HH']\to\Ocal(L)
\]
whose restrictions to $H$ and $H'$ are the restrictions of $B$ and $B'$
to $L$. After pullback to \(L\times H\times H'\) it is given by
\eqref{eq:twisted-gluing}.
\end{lemma}

\begin{proof}
The identical cocycle corrections in the two bicharacter identities
cancel, so $R$ is an ordinary bicharacter; in particular $L$ is a closed
subgroup scheme. The corrections in the two equivariance identities cancel
as well, giving
\[
 R(x^{-1}ax,t)=R(a,xtx^{-1})
\]
as an identity of regular functions on $(K \cap K')\times G\times(H\cap H')$.
To verify normality, take any commutative $\kk$-algebra $T$,
$a\in L(T)$ and $x\in G(T)$. For every $T$-algebra $T'$ and
$t\in (H\cap H')(T')$, normality of $H\cap H'$ and the preceding identity give
\[
 R(x^{-1}ax,t)=R(a,xtx^{-1})=1.
\]
Thus $x^{-1}ax\in L(T)$. This is the functor-of-points
criterion for normality, and proves $L\subseteq G$ is normal without
assuming reducedness. Since $L\subseteq K\cap K'$, it centralizes
both $H$ and $H'$. The restrictions of $B$ and $B'$ to $L\times H$ and
$L\times H'$ are $G$-invariant $\omega$-bicharacters which agree on
$L\times(H\cap H')$ by the definition of $L$. Hence
Lemma~\ref{lem:twisted-gluing} applies and gives $\Psi_{B,B'}$.
\end{proof}

\begin{proposition}
\label{prop:maximal-common-quotient}
Let $(K,H,B)$ and $(K',H',B')$ be triples, let $L$ and $\Psi_{B,B'}$ be as
in Lemma~\ref{lem:twisted-equalizer}, and set
$I_1:=I_{K,H,B}$ and  $I_2:=I_{K',H',B'}$.
Then
$I_1+I_2=I_{L,HH',\Psi_{B,B'}}$,
and hence
\[
   D^\omega(G)/(I_1+I_2)
      \cong
   D^\omega(L,HH',\Psi_{B,B'}).
\]
It is the maximal common quotient of the two quotient pairs.
Here a common quotient is required to give the same composite
map from $D^\omega(G)$ through either pair.
\end{proposition}

\begin{proof}
Let $I_*:=I_{L,HH',\Psi_{B,B'}}$.
By Corollary~\ref{cor:converse-quotient-map}, the quotient associated
with \((L,HH',\Psi_{B,B'})\) is a common quotient of the two original
quotient pairs. Hence
$I_1+I_2\subseteq I_*$,
and there is a canonical surjection
\[
   D^\omega(G)/(I_1+I_2)
      \twoheadrightarrow
   D^\omega(L,HH',\Psi_{B,B'}).
\]

Let $J:=I_1+I_2$. Since each $I_i$ is a quasi-Hopf ideal, $J$ is a
two-sided ideal with
\[
 \varepsilon(J)=0,\qquad
 \Delta_\omega(J)\subseteq J\otimes D^\omega(G)+D^\omega(G)\otimes J,
 \qquad S_\omega(J)\subseteq J.
\]
Thus $D^\omega(G)/J$, with its induced quasi-Hopf structure and the
canonical map from $D^\omega(G)$, is a quotient pair to which
Theorem~\ref{thm:quotient-classification} applies.

Denote the reconstructed triple by
\((\widetilde L,\widetilde H,\widetilde B)\). Since this quotient is
a quotient of both original quotient pairs,
Corollary~\ref{cor:quotient-of-quotient}, applied to each of them, gives
\[
   \widetilde L\subseteq K\cap K',
   \qquad HH'\subseteq\widetilde H,
\]
and shows that the restrictions of \(\widetilde B\) to
\(\widetilde L\times H\) and \(\widetilde L\times H'\) are the restrictions
of \(B\) and \(B'\). In particular \(B\) and \(B'\) agree on
\(\widetilde L\times(H\cap H')\), so \(\widetilde L\subseteq L\) by the
definition of \(L\) in Lemma~\ref{lem:twisted-equalizer}. The uniqueness in
Lemma~\ref{lem:twisted-gluing}, applied with \(\widetilde L\) in place of
\(L\), shows that the restriction of \(\widetilde B\) to
\(\widetilde L\times HH'\) is the restriction of \(\Psi_{B,B'}\).

Applying Corollary~\ref{cor:quotient-of-quotient} to the displayed
canonical surjection gives the reverse inclusions
$L\subseteq\widetilde L$ and
$\widetilde H\subseteq HH'$.
Thus
\[
   \widetilde L=L,
   \qquad \widetilde H=HH',
   \qquad \widetilde B=\Psi_{B,B'}.
\]
By Theorem~\ref{thm:quotient-classification}, the quotient pair
$D^\omega(G)\twoheadrightarrow D^\omega(G)/(I_1+I_2)$ is therefore
equivalent to
\[
 \bigl(D^\omega(L,HH',\Psi_{B,B'}),\theta_{L,HH',\Psi_{B,B'}}\bigr),
\]
and equivalent quotient pairs have the same kernel. Hence
\(I_1+I_2=I_*\).  The universal property follows since the kernel
of every common quotient contains \(I_1+I_2\).
\end{proof}

\section{Quasitriangular and ribbon structures}
\label{sec:ribbon}
In this section we determine when the twisted double is ribbon, and we show that the quasi-Hopf quotients of \S\ref{sec:quasi-classification} inherit its quasitriangular structure and any chosen ribbon element.

\subsection{The ribbon criterion for the twisted double}
\label{subsec:ambient-ribbon-criterion}
A \emph{ribbon element} of $D^\omega(G)$ is a central invertible element $V_\omega$ satisfying
\[
 \begin{gathered}
 \varepsilon_\omega(V_\omega)=1,\qquad S_\omega(V_\omega)=V_\omega,\qquad
 V_\omega^2=\mathfrak u S_\omega(\mathfrak u),\\
 \Delta_\omega(V_\omega)=(V_\omega\otimes V_\omega)
                         (R_{\omega,21}R_\omega)^{-1},
 \end{gathered}
\]
where $\mathfrak u$ is the Drinfeld element of $D^\omega(G)$. For a central unit fixed by the antipode, the coproduct
identity implies the square identity by \cite[Theorem~3.1]{BP2}.
It also gives the counit identity upon applying $\varepsilon_\omega\otimes\id$.

The existence and all choices of such $V_\omega$ are
specified by Theorem~\ref{thm:ambient-ribbon-criterion} and
Corollary~\ref{cor:explicit-ribbon-criterion} below, and
Corollary~\ref{cor:ribbon-cases} gives useful sufficient conditions.

Recall from Remark~\ref{rem:cop-gauge-equivalent} that $D^\omega(G)$ is the co-opposite of
$\mathcal D_0:=\Ocal(G)\#_{\Theta_\omega^G}\kk[G]$.

Let
$\mu_{\kk[G]}:\kk[G]\to\kk$ be the modular character, characterized by
\[
 t u=\mu_{\kk[G]}(u)t\qquad(u\in \kk[G])
\]
for a left integral $t\ne 0$ of $\kk[G]$.
We regard $\mu_{\kk[G]}$ as an invertible grouplike element of $\Ocal(G)$.
Let $\mathfrak u_0$ be the Drinfeld element of $\mathcal D_0$. Explicitly, if
$\Phi_0^{-1}=x^1\otimes x^2\otimes x^3$ and
$R_0=R_0^1\otimes R_0^2$, then
\[
 \mathfrak u_0=
 s_0\bigl(R_0^2x^2\beta_0s_0(x^3)\bigr)\alpha_0R_0^1x^1,
 \qquad \alpha_0=1,\quad\beta_0=b_\omega\#1.
\]

\begin{theorem}
\label{thm:ambient-ribbon-criterion}
The quasi-Hopf algebra $D^\omega(G)$ is ribbon if and only if there
is a central invertible element $z\in\mathcal D_0$ such that
\begin{equation}
 \Delta_0(z)=z\otimes z,\qquad
 \varepsilon_0(z)=1,\qquad z^2=\mu_{\kk[G]}\#1.
 \label{eq:central-grouplike-ribbon-criterion}
\end{equation}
Its ribbon elements are precisely
\begin{equation*}
 V_z:=\mathfrak u_0\,z\,(b_\omega\#1)
\end{equation*}
as $z$ ranges over the solutions of
\eqref{eq:central-grouplike-ribbon-criterion}.
The same elements are ribbon for $\mathcal D_0=(D^\omega(G))^{\cop}$.
\end{theorem}

\begin{proof}
We first work in $\mathcal D_0$, with its fixed quasi-antipode
$(s_0,\alpha_0,\beta_0)=(s_0,1,b_\omega\#1)$.
Write
\[
\Phi_0^{-1}=\sum x^1\otimes x^2\otimes x^3
\]
and define
\[
 \begin{aligned}
 \sum a^1\otimes a^2\otimes a^3\otimes a^4
   &:= (\Phi_0\otimes1)
        (\Delta_0\otimes\id\otimes\id)(\Phi_0^{-1}),\\
 \mathfrak c_0&:=\sum
       s_0(a^2)\alpha_0a^3\otimes s_0(a^1)\alpha_0a^4.
 \end{aligned}
\]
Following \cite[(2.8)--(2.13)]{BC} define the canonical tensor
\begin{equation*}
 \mathfrak f
 :=\sum (s_0\otimes s_0)\bigl(\Delta_0^{\cop}(x^1)\bigr)
       \mathfrak c_0\,
       \Delta_0\bigl(x^2\beta_0s_0(x^3)\bigr)
 \in(\mathcal D_0\otimes\mathcal D_0)^\times.
\end{equation*}
This tensor $\mathfrak f$ satisfies
\begin{align*}
 (\varepsilon_0\otimes\id)(\mathfrak f)
   &=(\id\otimes\varepsilon_0)(\mathfrak f)=1,
       \\
 \mathfrak f\,\Delta_0(s_0(d))\,\mathfrak f^{-1}
   &=(s_0\otimes s_0)\bigl(\Delta_0^{\cop}(d)\bigr)
       \qquad(d\in\mathcal D_0).
\end{align*}
(In general $\mathfrak f$ need not be an ordinary Hopf $2$-cocycle.)
Let
\[
 W:=(s_0\otimes s_0)(\mathfrak f_{21}^{-1})\mathfrak f.
\]
Let $b:=b_\omega\#1\in\mathcal D_0$, and let
$\underline g_{\mathcal D_0}$ be the modular element of $\mathcal D_0$
as in \cite{BC}. Its formula in terms of a left integral and a left
cointegral is recalled in \cite[\S5]{BP2}. In our notation, the
element $\beta$ of \cite[\S4]{BP2} is $b_\omega$, since
$\Phi_0=\omega^{-1}$. By \cite[(4.11), Corollary~5.2, (5.1) and the
proof of Theorem~5.3]{BP2}, $\mathcal D_0$ is unimodular and
\begin{equation}
 \underline g_{\mathcal D_0}=b^2(\mu_{\kk[G]}\#1),\qquad
 s_0^2(d)=b^{-1}db,\qquad
 \Delta_0(b)=(b\otimes b)W.
 \label{eq:BP-ribbon-inputs}
\end{equation}
By \cite[Corollary~3.3]{BP2}, every ribbon element of $\mathcal D_0$ is
uniquely of the form $\mathfrak u_0l$, where $l$ satisfies
\begin{equation}
 l^2=b^2(\mu_{\kk[G]}\#1),\qquad
 \Delta_0(l)=(l\otimes l)W,\qquad
 l s_0^2(d)=d l\quad(d\in\mathcal D_0).
 \label{eq:BP-l-criterion}
\end{equation}
The square identity makes $l$ invertible.
Set $z:=lb^{-1}$. Substituting the middle identity of
\eqref{eq:BP-ribbon-inputs} into the last identity of
\eqref{eq:BP-l-criterion} gives $zd=dz$ for every $d$.
Moreover,
\[
 \Delta_0(z)
   =(l\otimes l)W\,W^{-1}(b^{-1}\otimes b^{-1})
   =z\otimes z.
\]
Since $z$ is invertible, its counit is $1$. Centrality of $z$ gives
$l=zb$ and hence $z^2=\mu_{\kk[G]}\#1$.

Conversely, suppose that $z$ satisfies
\eqref{eq:central-grouplike-ribbon-criterion}, and set $l:=zb$.
Then $l^2=z^2b^2=b^2(\mu_{\kk[G]}\#1)$ and
\[
 \Delta_0(l)=(z\otimes z)(b\otimes b)W=(l\otimes l)W.
\]
Also $l s_0^2(d)=zb b^{-1}db=zdb=dl$.
Thus \eqref{eq:BP-l-criterion} holds. This proves the criterion and
the parametrization for $\mathcal D_0$.

By Remark~\ref{rem:cop-gauge-equivalent},
$\Delta_\omega=\tau\Delta_0$, $S_\omega=s_0^{-1}$ and
$R_\omega=R_{0,21}$. Thus $s_0(V)=V$ if and only if
$S_\omega(V)=V$. Applying the flip to the coproduct identity for
$V$ in $\mathcal D_0$ gives
\[
 \Delta_\omega(V)
 =(V\otimes V)(R_0R_{0,21})^{-1}
 =(V\otimes V)(R_{\omega,21}R_\omega)^{-1}.
\]
The flip is involutive, so the two coproduct identities are equivalent.
The algebras have the same central units. By \cite[Theorem~3.1]{BP2}
these observations identify their ribbon elements, without having to
identify their Drinfeld elements.
\end{proof}

\begin{remark}
Since $\Delta_\omega=\tau\Delta_0$,
the grouplike condition on $z$ can equally be written
$\Delta_\omega(z)=z\otimes z$. \qed
\end{remark}

The criterion can also be expressed directly in finite group-scheme
data. All equations in the next corollary are coordinate-algebra
identities.

\begin{corollary}
\label{cor:explicit-ribbon-criterion}
The quasitriangular quasi-Hopf algebra $D^\omega(G)$ is ribbon if and only if there exist an element
$r\in Z(G)(\kk)$ with $r^2=1$ and $a\in\Ocal(G)^\times$ with
$\varepsilon_G(a)=1$ satisfying
\begin{align}
 \Delta_G(a)\,\Upsilon_\omega(r)&=a\otimes a,
       \label{eq:ribbon-pair-coalgebra}\\
 (u_1\coadj a)\Theta_\omega^G(u_2,r)
       &=a\Theta_\omega^G(r,u)\qquad(u\in \kk[G]),
       \label{eq:ribbon-pair-centrality}\\
 a^2\Theta_\omega^G(r,r)&=\mu_{\kk[G]}.
       \label{eq:ribbon-pair-square}
\end{align}
The corresponding element in
\eqref{eq:central-grouplike-ribbon-criterion} is $z=a\#r$.
\end{corollary}

\begin{proof}
The projection $P:\mathcal D_0\to\kk[G]$ given by
$P(f\#u)=\varepsilon_G(f)u$ preserves multiplication,
coproduct and counit by the cochain normalizations. Since
$P^{\otimes3}(\Phi_0)=1^{\otimes3}$, it is a quasi-bialgebra map
with target the ordinary Hopf algebra $\kk[G]$. Also,
\[
 \rho:=(\id\otimes P)\Delta_0,\qquad
 \rho(f\#u)=(f\#u_1)\otimes u_2.
\]

Let $z$ be as in \eqref{eq:central-grouplike-ribbon-criterion}. Then
$r:=P(z)$ is grouplike in $\kk[G]$, that is, $r\in G(\kk)$, and
$\rho(z)=z\otimes r$. Writing $z=\sum_ia_i\#u_i$ and applying
$\id_{\Ocal(G)}\otimes\varepsilon_{\kk[G]}\otimes\id_{\kk[G]}$ to
$\rho(z)=z\otimes r$ gives $z=a\#r$ with $a:=\sum_i a_i\varepsilon_{\kk[G]}(u_i)$.
The convolution inverse of the cleaving map
gives $(1\#r)^{-1}=\mathfrak j^{-1}(r)$, since $r$ is grouplike. Hence
$a\#1=z(1\#r)^{-1}$ is a unit. Its inverse belongs to the
finite-dimensional subalgebra $\Ocal(G)\#1$ by the minimal
polynomial of $a\#1$. Thus $a\in\Ocal(G)^\times$ and
$\varepsilon_G(a)=\varepsilon_0(z)=1$.

Commuting $z$ with $f\#1$ gives $a(r\coadj f)=af$, hence $r\coadj f=f$ for all
$f\in\Ocal(G)$. Thus conjugation by $r$ is the identity of $G$, so
$r\in Z(G)(\kk)$. In particular $ru=ur$ for all $u\in\kk[G]$.
Applying $P$ to
$z^2=\mu_{\kk[G]}\#1$ gives $r^2=1$. The identity $\Delta_0(z)=z\otimes z$ is
exactly \eqref{eq:ribbon-pair-coalgebra}. The remaining commutation
relation is
\[
 (u_1\coadj a)\Theta_\omega^G(u_2,r)\#u_3r
 =a\Theta_\omega^G(r,u_1)\#ru_2 .
\]
Applying $\id\otimes\varepsilon_{\kk[G]}$ gives
\eqref{eq:ribbon-pair-centrality}. Conversely, applying
\eqref{eq:ribbon-pair-centrality} to $u_1$ and adjoining the second
factor $u_2r=ru_2$ recovers the displayed equality. Finally,
\[
 z^2=a(r\coadj a)\Theta_\omega^G(r,r)\#r^2
     =a^2\Theta_\omega^G(r,r)\#1 ,
\]
which gives \eqref{eq:ribbon-pair-square}.

The same computations show that if $r$ and $a$ satisfy the stated conditions,
then $z:=a\#r$ commutes with the two generating subspaces
$\Ocal(G)\#1$ and $1\#\kk[G]$, is grouplike and satisfies
$z^2=\mu_{\kk[G]}\#1$. Its square is a unit, so $z$ is a unit.
\end{proof}

\begin{corollary}
\label{cor:ribbon-cases}
Let $X(G):=\Hom_{\mathrm{gp}}(G,\GGm)$ be the group of
characters of the group scheme $G$. It identifies with the algebra
maps $\kk[G]\to\kk$ under convolution.
\begin{enumerate}
\item
If $\mu_{\kk[G]}$ has a square root $\zeta\in X(G)$, then
$V_\zeta=\mathfrak u_0(\zeta b_\omega\#1)$
is a ribbon element. In particular, $D^\omega(G)$ is ribbon whenever
$\kk[G]$ is unimodular, or whenever $\mu_{\kk[G]}$ has odd order.
\item
The conditions in (1) apply if $G$ is commutative, if $G$ is
constant, if $|G|$ is odd, or if $\kk[G]$ is semisimple. In particular they
apply in characteristic zero and to every connected finite group
scheme in odd characteristic.
\item
If $Z(G)(\kk)$ has no nontrivial element of order two,
then the square-root condition in (1) is also necessary. In
particular, for connected $G$,
$D^\omega(G)$ is ribbon if and only if
$\mu_{\kk[G]}\in X(G)^2$.
This condition is independent of the normalized cocycle $\omega$.
\end{enumerate}
\end{corollary}

\begin{proof}
For $r=1$, the first identity of
Corollary~\ref{cor:explicit-ribbon-criterion} says that $a$ is a
character $\zeta$ of $G$. Such a character is invariant under
conjugation, so the second identity is automatic, and the third is
$\zeta^2=\mu_{\kk[G]}$. This recovers
\cite[Theorem~5.3]{BP2}. If $\mu_{\kk[G]}$ has order $2n+1$, take
$\zeta:=\mu_{\kk[G]}^{n+1}$. If $G$ is commutative, the Hopf algebra
$\kk[G]$ is commutative and hence unimodular. For a constant group,
$\sum_{g\in G}g$ is a nonzero two-sided integral of $\kk[G]$, so
$\kk[G]$ is unimodular in every characteristic. A semisimple Hopf
algebra is unimodular. The grouplike elements of $\Ocal(G)$ form the finite group $X(G)$
and are linearly independent. Their span is a Hopf subalgebra
of dimension $|X(G)|$, so Hopf-algebra freeness gives
$|X(G)|\mid |G|$ (see \cite[Examples~5.4--5.8]{BP2}).
If $G$ is connected in characteristic $p>0$, its order is a power
of $p$, so it is odd when $p$ is odd. In characteristic zero a finite
group scheme over $\kk$ is constant. Finally, under (3) the point
$r$ of Corollary~\ref{cor:explicit-ribbon-criterion} must be the
identity. A connected finite group scheme over $\kk$ has only its
identity as a $\kk$-point, proving the last assertion.
\end{proof}

\begin{example}
\label{ex:nonribbon-char-two}
Unconditional ribbonness fails for finite group schemes. In
characteristic $2$ let $\mathfrak g$ be the restricted Lie algebra
spanned by $x=E_{11}$ and $y=E_{12}$ in $\mathfrak{gl}_2(\kk)$.
Then
\[
 [x,y]=y,\qquad x^{[2]}=x,\qquad y^{[2]}=0,
\]
and let $G$ be the connected height-one group scheme with
$\kk[G]=u(\mathfrak g)$. Then
\[
 \kk[G]=\kk\langle x,y\rangle/(x^2-x,\ y^2,\ xy-yx-y)
\]
has basis $1,x,y,xy$ by the restricted PBW theorem, and $x,y$ are
primitive. The element $t:=(1+x)y$ is nonzero. The relations
$x^2=x$, $yx=xy+y$ and $y^2=0$ give $xt=yt=0$, so $t$ is a left
integral. They also give $tx=t$ and $ty=0$. Thus
$\mu_{\kk[G]}(x)=1$ and $\mu_{\kk[G]}(y)=0$.
Every algebra map $\zeta:\kk[G]\to\kk$ has $\zeta(y)=0$, and
primitivity of $x$ gives
\[
 (\zeta*\zeta)(x)=2\zeta(x)=0\ne\mu_{\kk[G]}(x).
\]
Thus $\mu_{\kk[G]}$ has no square root in $X(G)$. By
Corollary~\ref{cor:ribbon-cases}, $D^\omega(G)$ is not ribbon for
any normalized $\omega$, including $\omega=1$. \qed
\end{example}

\begin{remark}
Example~\ref{ex:nonribbon-char-two} corrects the unconditional ribbon
assertion in \cite[Introduction and Corollary~3.13]{AG}, already for
the identity quotient of $D(G)$. When $\omega=1$,
$\Upsilon_1(r)=1\otimes1$ and
$$\Theta_1^G(u,v)=\varepsilon_{\kk[G]}(u)\varepsilon_{\kk[G]}(v)1.$$
Thus \eqref{eq:ribbon-pair-coalgebra}--\eqref{eq:ribbon-pair-square}
reduce to $a\in X(G)$ and $a^2=\mu_{\kk[G]}$. The central point $r$
with $r^2=1$ still parametrizes choices of ribbon element, but one can
always take $r=1$ for existence. Hence, for every finite group scheme
$G$, the untwisted double $D(G)$ is ribbon if and only if
$\mu_{\kk[G]}\in X(G)^2$. This is the cocommutative case of the
Kauffman--Radford criterion \cite[\S4]{KR}. \qed
\end{remark}

\subsection{Inheritance by quotients}
\label{subsec:quotient-ribbon}
Let $(K,H,B)$ be a triple as in Definition~\ref{def:triple}.
We use the strict quotient map
$\theta_{K,H,B}:D^\omega(G)\twoheadrightarrow D^\omega(K,H,B)$
with the transported quasi-antipode
\eqref{eq:transported-quotient-quasi-antipode}.
Choose a basis $\mathcal B_K$ of $\kk[K]$ and extend it to a basis
$\mathcal B$ of $\kk[G]$.  Let
$\{\delta_u\mid u\in\mathcal B\}$ be the dual basis of $\Ocal(G)$.
Recall the canonical $R$-matrix is
\[
 R_\omega=\sum_{u\in\mathcal B}(1\bowtie u)\otimes(\delta_u\bowtie1).
\]

\begin{corollary}
\label{cor:quasitriangular-ribbon-quotient}
Every quasi-Hopf quotient $D^\omega(K,H,B)$ is quasitriangular, with
\begin{equation}
 R_\omega(K,H,B)=\sum_{u\in\mathcal B_K}
 \bigl(\kappa_{\omega,B,\gamma_H}(u_1)\#\pi_H(u_2)\bigr)
 \otimes\bigl(q_K(\delta_u)\#1\bigr).
 \label{eq:quotient-R-matrix}
\end{equation}
If $D^\omega(G)$ is equipped with a ribbon element $V_\omega$, then
$D^\omega(K,H,B)$ is ribbon with
\begin{equation}
 V_\omega(K,H,B):=\theta_{K,H,B}(V_\omega).
 \label{eq:quotient-ribbon-element}
\end{equation}
\Needspace{5\baselineskip}
For any dual bases $\{u_i\}$ of $\kk[G]$ and $\{f_i\}$ of $\Ocal(G)$,
\begin{equation}
 R_\omega(K,H,B)^{-1}
  =\sum_i\theta_{K,H,B}\bigl(\mathfrak j^{-1}(u_i)\bigr)
          \otimes\theta_{K,H,B}(f_i\bowtie1),
 \label{eq:add-R-quotient-inverse}
\end{equation}
where $\mathfrak j(u)=1\bowtie u$ and the inverse is a convolution inverse.
\end{corollary}

\begin{proof}
Applying $\theta_{K,H,B}\otimes\theta_{K,H,B}$ to the universal
$R$-matrix gives an $R$-matrix for the quotient. The normal-form
formula gives
\begin{align*}
 (\theta_{K,H,B}\otimes\theta_{K,H,B})(R_\omega)
  &=\sum_{u\in\mathcal B}
     \theta_{K,H,B}(1\bowtie u)\otimes\theta_{K,H,B}(\delta_u\bowtie1)\\
  &=\sum_{u\in\mathcal B}
      \bigl(\kappa_{\omega,B,\gamma_H}(u_1)\#\pi_H(u_2)\bigr)
        \otimes\bigl(q_K(\delta_u)\#1\bigr).
\end{align*}
Only $u\in\mathcal B_K$ contribute after restriction in the second
factor. This proves \eqref{eq:quotient-R-matrix}.
Applying the same tensor-square map to
\eqref{eq:add-R-inverse-intrinsic} proves
\eqref{eq:add-R-quotient-inverse}.

The image of $V_\omega$ is a unit and is central by surjectivity.
Strictness ensures that $\theta_{K,H,B}$ preserves the antipode
and the distinguished elements, so the Drinfeld element maps to the
Drinfeld element of the quotient. Applying $\theta_{K,H,B}$ and its
tensor square to the ribbon identities gives
\eqref{eq:quotient-ribbon-element}. The converse fails. In
Example~\ref{ex:nonribbon-char-two} the counit quotient is ribbon
although the double has no ribbon element.
\end{proof}

\section{\texorpdfstring{Tensor subcategories of $\Z_\omega(G)$}{Tensor subcategories of the twisted center}}
\label{sec:reconstruction}
Fix a finite group scheme $G$ and a normalized $3$-cocycle
$\omega\in Z^3(G,\GGm)$. Let
\[
\Z_\omega(G):=\Rep(D^\omega(G))
\simeq \Z(\Coh(G,\omega^{-1})).
\]
In this section we apply the classification of quasi-Hopf quotient pairs from
\S\ref{sec:quasi-classification} to obtain the twisted analogue of
\cite[Section~4]{AG}.  In particular, the construction and classification of
tensor subcategories are obtained directly from the explicit quasi-Hopf
quotients of \S\ref{sec:explicit-quotient} and
\S\ref{sec:quasi-classification}.

\subsection{Construction and classification}
\label{subsec:twisted-construction-classification}
For a triple $(K,H,B)$ as in Definition~\ref{def:triple}, set
\begin{equation*}
\Z_\omega(K,H,B):=\Rep(D^\omega(K,H,B)).
\end{equation*}

Restriction of scalars along the surjective quasi-Hopf algebra morphism
\[
\theta_{K,H,B}:D^\omega(G)\twoheadrightarrow D^\omega(K,H,B)
\]
is fully faithful and identifies $\Z_\omega(K,H,B)$ with a tensor
subcategory of $\Z_\omega(G)$.

\begin{corollary}
\label{cor:twisted-fpdim}
For every triple $(K,H,B)$, the category $\Z_\omega(K,H,B)$ is braided
and
\[
 \FPdim\Z_\omega(K,H,B)=|K|[G:H].
\]
If the ambient double is equipped with a chosen ribbon structure, then
this subcategory inherits it and its inclusion is ribbon.
\end{corollary}
\begin{proof}
The $R$-matrix in Corollary~\ref{cor:quasitriangular-ribbon-quotient} induces the braiding.
The ribbon assertion follows from that corollary whenever the
criterion of Theorem~\ref{thm:ambient-ribbon-criterion} holds. Theorem~\ref{thm:corrected-normal-form} gives
\[
 \dim D^\omega(K,H,B)=\dim\Ocal(K)\,\dim\kk[G/H]=|K|[G:H].
\]
For a finite-dimensional quasi-Hopf algebra $A$, ordinary vector
space dimension is additive, multiplicative and positive on nonzero
objects, so it agrees with Frobenius--Perron dimension on $\Rep(A)$.
For each simple $A$-module $X$, its projective cover occurs in
the regular module with multiplicity $\dim X$. Thus
$\FPdim\Rep(A)=\dim A$, as required.
\end{proof}

\begin{proposition}
\label{prop:subcategory-quotient}
Let \(A\) be a finite-dimensional quasi-Hopf algebra.
There is a bijection between the following two sets.
\begin{enumerate}
\item Tensor subcategories $\mathscr T\subseteq\Rep(A)$.
\item Equivalence classes of strict quasi-Hopf quotient
pairs $(Q,q)$ of $A$ in the sense of Definition~\ref{def:quotient-pair},
with $A$ in place of $D^\omega(G)$.
\end{enumerate}
Here tensor subcategories are full and replete and are closed under
finite direct sums, subquotients, tensor products, and duals. They contain
the tensor unit. Closure under extensions in the ambient category is
not required. For the pair $(Q,q)$ corresponding to $\mathscr T$,
restriction of scalars along $q$ identifies $\Rep(Q)$ with
$\mathscr T$ inside $\Rep(A)$.
\end{proposition}

\begin{proof}
Let $\mathscr T\subseteq\Rep(A)$ be a tensor subcategory.
Regard each $A$-module $X$ as a right $A^*$-comodule and let $C(X)$ be
the subcoalgebra spanned by the functions $a\mapsto\lambda(ax)$ for
$x\in X$ and $\lambda\in X^*$. Let
\[
   C_{\mathscr T}:=\sum_{X\in\mathscr T}C(X)\subseteq A^*.
\]
Closure under finite sums and subquotients identifies $\mathscr T$
with the category of finite-dimensional right $C_{\mathscr T}$-comodules.
Indeed, the coefficient map $X^*\otimes X\to C(X)$ is a surjective
comodule map when $X^*$ is regarded as a multiplicity space. Thus
$C(X)$ belongs to $\mathscr T$. Since $A^*$ is finite-dimensional,
a finite sum of these coefficient coalgebras equals $C_{\mathscr T}$,
so $C_{\mathscr T}$ itself belongs to $\mathscr T$. Every finite
$C_{\mathscr T}$-comodule embeds, by its coaction, into a finite
direct sum of copies of $C_{\mathscr T}$, proving the assertion.

The dual \(A^*\) is a finite-dimensional coquasi-Hopf algebra. Tensor
closure gives
\[
   C(X)C(Y)\subseteq C(X\otimes Y),
\]
the unit object supplies the unit, and closure under duals gives
stability under the coquasi-antipode. The reassociator, its
inverse and the distinguished functionals restrict to $C_{\mathscr T}$.
Hence
\(C_{\mathscr T}\subseteq A^*\) is a finite-dimensional
coquasi-Hopf subalgebra. Dualizing its inclusion gives a surjective
strict quasi-Hopf algebra morphism
$q_{\mathscr T}:A\twoheadrightarrow
   Q_{\mathscr T}:=C_{\mathscr T}^*$.
The coefficient-coalgebra correspondence then gives
$\mathscr T=\Rep(Q_{\mathscr T})$
inside \(\Rep(A)\).

Conversely, if \(q:A\twoheadrightarrow Q\) is a surjective
strict quasi-Hopf algebra morphism, restriction of scalars identifies
\(\Rep(Q)\) with a full replete abelian subcategory of
\(\Rep(A)\) closed under subquotients, tensor products, and duals. Its coefficient coalgebra is
$C_{\Rep(Q)}=q^*(Q^*)$.
Indeed, the coefficient coalgebra of the regular $Q$-module is all of
$Q^*$. For $\lambda\in Q^*$, the matrix coefficient obtained from
$1\in Q$ and $\lambda$ pulls back to $a\mapsto\lambda(q(a))$ on $A$.
Thus the two constructions are mutually inverse.

Finally, \(C_{\mathscr T}\) is determined intrinsically by the
embedded subcategory and the restricted forgetful functor. Thus two
quotient maps determine the same embedded tensor subcategory if and
only if they are related by a unique strict quasi-Hopf isomorphism
commuting with the quotient maps, which is the strict equivalence of
Definition~\ref{def:quotient-pair}.
\end{proof}

\begin{theorem}
\label{thm:twisted-tensor-subcategory-classification}
The assignment
$(K,H,B)\mapsto\Z_\omega(K,H,B)$
determines a bijection between $G$-invariant $\omega$-bicharacter triples
and tensor subcategories of $\Z_\omega(G)$.
\end{theorem}

\begin{proof}
Apply Proposition~\ref{prop:subcategory-quotient} to $A=D^\omega(G)$.  By
Theorem~\ref{thm:quotient-classification}, equivalence classes of
quasi-Hopf quotient pairs of $D^\omega(G)$ are in bijection with the
triples $(K,H,B)$.  Under this bijection the quasi-Hopf quotient associated to
$(K,H,B)$ is precisely $D^\omega(K,H,B)$,
and hence the corresponding tensor subcategory is
$\Z_\omega(K,H,B)$.
\end{proof}

\subsection{\texorpdfstring{M\"uger centralizers, lattice operations and M\"uger centers}{Muger centralizers, lattice operations and Muger centers}}
\label{subsec:centralizers}
For a tensor subcategory $\mathscr T\subseteq\Z_\omega(G)$, let
$\mathscr T'$ denote the full subcategory of objects $W$ satisfying
$c_{W,V}c_{V,W}=\id_{V\otimes W}$ for every $V\in\mathscr T$.
Its intersection with $\mathscr T$ is the M\"uger center
$\Z_2(\mathscr T):=\mathscr T\cap\mathscr T'$.

Recall from \S\ref{subsec:triple} that $(B^{\op})^{-1}:=\tau(B^{-1})$ is a $G$-invariant $\omega$-bicharacter on $H\times K$, with
$(B^{\op})^{-1}(h,k)=B(k,h)^{-1}$ on group-scheme points.

\begin{theorem}
\label{thm:twisted-centralizer}
For every tensor subcategory
$\Z_\omega(K,H,B)\subseteq\Z_\omega(G)$, we have
\[
\Z_\omega(K,H,B)'
=
\Z_\omega(H,K,(B^{\op})^{-1}).
\]
\end{theorem}

\begin{proof}
Let $C:=(B^{\op})^{-1}$ and write
\[
 \begin{aligned}
 D&:=D^\omega(K,H,B),& \overline D&:=D^\omega(H,K,C),\\
 \mathscr T&:=\Rep(D), &\overline{\mathscr T}&:=\Rep(\overline D).
 \end{aligned}
\]
The quotient maps are
\[
   \theta:=\theta_{K,H,B}:D^\omega(G)\twoheadrightarrow D,
   \qquad
   \overline{\theta}:=\theta_{H,K,C}:
      D^\omega(G)\twoheadrightarrow \overline{D}.
\]
Let
\[
   \jmath_K:\Ocal(K)^{\cop}\hookrightarrow D,
   \qquad
   \jmath_H:\Ocal(H)^{\cop}\hookrightarrow \overline{D}
\]
be the canonical algebra embeddings of the function parts. We prove first that
\(\mathscr T\) and \(\overline{\mathscr T}\) centralize each other by computing the
image of the universal monodromy element
$M_\omega:=R_{\omega,21}R_\omega$.

Let \(\{u_i\}_{i\in\mathcal I}\) be a basis of \(\kk[G]\), and let
\(\{f_i\}_{i\in\mathcal I}\) be the dual basis of \(\Ocal(G)\).  By \eqref{eq:add-R-omega},
\[
   R_\omega
      =
   \sum_{i\in\mathcal I}
       (1\bowtie u_i)\otimes(f_i\bowtie1).
\]
Choose a basis \(\{v_\alpha\}_\alpha\) of \(\kk[H]\), with dual basis
\(\{g_\alpha\}_\alpha\) of \(\Ocal(H)\).  Under the canonical
identification
\[
   \Hom_\kk\bigl(\kk[H],\Ocal(K)\bigr)
      \cong
   \Ocal(K)\otimes\Ocal(H),
\]
the map \(B\) corresponds to
\begin{equation*}
   \mathcal B_B
      :=
   \sum_\alpha B(v_\alpha)\otimes g_\alpha
      \in
   \Ocal(K)\otimes\Ocal(H).
\end{equation*}

Since $q_H:\Ocal(G)\twoheadrightarrow\Ocal(H)$
is dual to the inclusion
$\kk[H]\hookrightarrow\kk[G]$,
the canonical tensors satisfy, after identifying \(\kk[H]\) with its
image in \(\kk[G]\),
\[
   \sum_i u_i\otimes q_H(f_i)
      =
   \sum_\alpha v_\alpha\otimes g_\alpha
   \qquad
   \text{in }\kk[G]\otimes\Ocal(H).
\]
Using the defining quotient relation
$\theta(1\bowtie v)=\jmath_K(B(v))$, $v\in\kk[H]$,
we therefore obtain
\begin{align}
 (\theta\otimes\overline{\theta})(R_\omega)
   &=
   \sum_i
      \theta(1\bowtie u_i)
      \otimes
      \jmath_H(q_H(f_i)) \notag\\
   &=
   \sum_\alpha
      \jmath_K(B(v_\alpha))
      \otimes
      \jmath_H(g_\alpha)
      =
   (\jmath_K\otimes\jmath_H)(\mathcal B_B).
   \label{eq:mixed-R-image-B}
\end{align}

Choose a basis \(\{w_\lambda\}_\lambda\) of \(\kk[K]\), with dual
basis \(\{h_\lambda\}_\lambda\) of \(\Ocal(K)\).  The tensor
corresponding to \(C\) is
\[
   \mathcal B_C
      :=
   \sum_\lambda C(w_\lambda)\otimes h_\lambda
      \in
   \Ocal(H)\otimes\Ocal(K).
\]
By the definition of \((B^{\op})^{-1}\),
\begin{equation*}
   (\mathcal B_C)_{21}
      =
   \mathcal B_B^{-1}
   \qquad
   \text{in }\Ocal(K)\otimes\Ocal(H).
\end{equation*}
Similarly, after identifying \(\kk[K]\) with its image in \(\kk[G]\), we have
\[
   \sum_i q_K(f_i)\otimes u_i
      =
   \sum_\lambda h_\lambda\otimes w_\lambda
   \qquad
   \text{in }\Ocal(K)\otimes\kk[G].
\]
Using the defining relation in the second quotient,
$\overline{\theta}(1\bowtie w)=\jmath_H(C(w))$, $w\in\kk[K]$,
we find
\begin{align}
 (\theta\otimes\overline{\theta})(R_{\omega,21})
   &=
   \sum_i
      \jmath_K(q_K(f_i))
      \otimes
      \overline\theta(1\bowtie u_i) \notag\\
   &=
   \sum_\lambda
      \jmath_K(h_\lambda)
      \otimes
      \jmath_H(C(w_\lambda))
      =
   (\jmath_K\otimes\jmath_H)
      \bigl((\mathcal B_C)_{21}\bigr)
      =
   (\jmath_K\otimes\jmath_H)
      (\mathcal B_B^{-1}).
   \label{eq:mixed-R21-image-B-inverse}
\end{align}

Multiplying \eqref{eq:mixed-R21-image-B-inverse} and
\eqref{eq:mixed-R-image-B}, and using that the quotient maps and
$\jmath_K\otimes\jmath_H$ are algebra maps, gives
\begin{equation*}
 (\theta\otimes\overline\theta)(R_{\omega,21}R_\omega)=1\otimes1.
\end{equation*}

For arbitrary $V\in\mathscr T$ and
$W\in\overline{\mathscr T}$, their monodromy is the action of
$R_{\omega,21}R_\omega$, and the two actions factor through the two
quotient maps. Hence
$c_{W,V}c_{V,W}=\id_{V\otimes W}$ and $\overline{\mathscr T}\subseteq\mathscr T'$.

By Corollary~\ref{cor:twisted-fpdim},
\[
 \FPdim(\mathscr T)=|K|[G:H],\qquad
 \FPdim(\overline{\mathscr T})=|H|[G:K],
\]
so their product is $|G|^2=\FPdim\Z_\omega(G)$.
The ambient category $\Z_\omega(G)$ is factorizable
by Proposition~\ref{prop:double-center-comparison} and
\cite[Proposition~8.6.3]{EGNO}, hence non-degenerate by
\cite[Theorem~1.1]{Sh}. The centralizer dimension formula
\cite[Theorem~4.9]{Sh} gives
\[
 \FPdim(\mathscr T')
       =\frac{\FPdim\Z_\omega(G)}{\FPdim\mathscr T}
       =\FPdim(\overline{\mathscr T}).
\]
By Proposition~\ref{prop:subcategory-quotient}, the inclusion
$\overline{\mathscr T}\subseteq\mathscr T'$ induces a surjection
from the quotient algebra for $\mathscr T'$ onto $\overline D$.
The two algebras have the same dimension by the preceding equality,
so the surjection is an isomorphism. Hence
$\mathscr T'=\overline{\mathscr T}$.
\end{proof}

Write $\mathscr T\vee\mathscr U$ for the smallest tensor subcategory
containing both $\mathscr T$ and $\mathscr U$. We use the order on
quotients from \S\ref{sec:quasi-classification} to compute the lattice
operations.

\begin{corollary}
\label{cor:twisted-inclusion-intersection}
Let $(K,H,B)$ and $(K',H',B')$ be two $G$-invariant
$\omega$-bicharacter triples.
Then the following statements hold.
\begin{enumerate}
\item
$
\Z_\omega(K',H',B')
\subseteq
\Z_\omega(K,H,B)
$
if and only if
$
K'\subseteq K$, $H\subseteq H'$,
and
\begin{equation*}
\iota_{K',K}^*\circ B
=
B'\circ\iota_{H,H'}
:
\kk[H]\rightarrow\Ocal(K').
\end{equation*}

\item 
Let $L\subseteq K\cap K'$ and
$\Psi_{B,B'}:\kk[HH']\to\Ocal(L)$ be as in
Lemma~\ref{lem:twisted-equalizer}. Then
\[
\Z_\omega(K,H,B)\cap\Z_\omega(K',H',B')
=
\Z_\omega(L,HH',\Psi_{B,B'}).
\]
For constant groups,
$\Psi_{B,B'}(a,hh')=\beta_a(h,h')^{-1}B(a,h)B'(a,h')$.

\item 
Let $M\subseteq H\cap H'$ be the kernel of
\[
 H\cap H'\longrightarrow\underline{\Hom}_{\mathrm{gp}}(K\cap K',\GGm),\qquad
 a\longmapsto B(-,a)\,B'(-,a)^{-1},
\]
that is, the largest closed subgroup scheme on which $B$ and $B'$ agree against
$K\cap K'$. Let $m:K\times K'\to KK'$ be multiplication.
There is a unique
$G$-invariant $\omega$-bicharacter
$$\Phi_{B,B'}:\kk[M]\to\Ocal(KK')$$
satisfying
\[
 (m\times\id)^*(\Phi_{B,B'})(k,k',a)=\beta_a(k,k')\,B(k,a)\,B'(k',a)
 \qquad\text{on }K\times K'\times M .
\]
Then
\[
\Z_\omega(K,H,B) \vee \Z_\omega(K',H',B') = \Z_\omega(KK',M,\Phi_{B,B'}).
\]
\end{enumerate}
\end{corollary}

\begin{proof}
(1) For the ``if'' direction, apply Corollary~\ref{cor:converse-quotient-map} with the primed and
unprimed triples interchanged. Its hypotheses give a surjective
strict quasi-Hopf morphism
\[
 D^\omega(K,H,B)\longrightarrow D^\omega(K',H',B')
\]
commuting with the maps from $D^\omega(G)$. Restriction of scalars
therefore gives the required inclusion of tensor subcategories.

Conversely, suppose
$\Z_\omega(K',H',B')\subseteq\Z_\omega(K,H,B)$.
The regular module of $D^\omega(K',H',B')$, viewed as a
$D^\omega(G)$-module, belongs to the smaller category and hence to
the larger one. It is annihilated by $I_{K,H,B}$. Its annihilator
in $D^\omega(G)$ is exactly $I_{K',H',B'}$, by
Theorem~\ref{thm:corrected-normal-form}. Thus,
$I_{K,H,B}\subseteq I_{K',H',B'}$,
which gives the same commuting surjective quotient morphism.
Corollary~\ref{cor:quotient-of-quotient} now yields
$K'\subseteq K$, $H\subseteq H'$, and $\iota_{K',K}^*\circ B=B'\circ\iota_{H,H'}$.
This proves the ``only if'' direction.

(2) A module belongs to both subcategories precisely when it is
annihilated by $I_{K,H,B}+I_{K',H',B'}$. By
Proposition~\ref{prop:maximal-common-quotient}, the quotient by this
ideal is $D^\omega(L,HH',\Psi_{B,B'})$ with its specified quotient
map. This proves the intersection formula.

(3) Taking M\"uger centralizers reverses inclusions of tensor
subcategories of $\Z_\omega(G)$, and it is an involution by
Theorem~\ref{thm:twisted-centralizer}. Hence it exchanges
intersections with joins. Let
$$C:=(B^{\op})^{-1},\qquad C':=(B'^{\op})^{-1},\qquad \Psi:=\Psi_{C,C'}.$$
Then
\begin{align*}
 \Z_\omega(K,H,B)\vee\Z_\omega(K',H',B')
 &=\bigl(\Z_\omega(K,H,B)'\cap\Z_\omega(K',H',B')'\bigr)'\\
 &=\bigl(\Z_\omega(H,K,C)\cap\Z_\omega(H',K',C')\bigr)'\\
 &=\Z_\omega(M,KK',\Psi)'
  =\Z_\omega\bigl(KK',M,(\Psi^{\op})^{-1}\bigr).
\end{align*}
The second and fourth equalities are Theorem~\ref{thm:twisted-centralizer}.
The third is (2) applied to the triples $(H,K,C)$ and
$(H',K',C')$: for these, the character of
Lemma~\ref{lem:twisted-equalizer} is
$a\mapsto C(a,-)C'(a,-)^{-1}=B(-,a)^{-1}B'(-,a)$ on $H\cap H'$,
whose kernel is $M$, and \eqref{eq:twisted-gluing} reads
\[
 (\id\times m)^*\Psi(a,k,k')=\beta_a(k,k')^{-1}B(k,a)^{-1}B'(k',a)^{-1}
 \qquad\text{on }M\times K\times K'.
\]
Hence $(m\times\id)^*(\Psi^{\op})^{-1}(k,k',a)=\beta_a(k,k')B(k,a)B'(k',a)$,
so $(\Psi^{\op})^{-1}=\Phi_{B,B'}$. This also shows that $\Phi_{B,B'}$
exists. Uniqueness follows because $m^*:\Ocal(KK')\to\Ocal(K\times K')$
is injective by the definition of the scheme-theoretic image, and
tensoring with $\Ocal(M)$ preserves this injection.
\end{proof}

The intersection $K\cap H$ is a commutative normal finite group
scheme, since $K$ and $H$ centralize each other. Thus its Cartier
dual $(K\cap H)^\vee$ is defined. The product
\begin{equation*}
 Q_B:=BB^{\op}:(K\cap H)\times(K\cap H)\longrightarrow\GGm,
 \qquad Q_B(a,b)=B(a,b)B(b,a),
\end{equation*}
is an ordinary symmetric bicharacter. Indeed, it is the ratio of
the restrictions of $B$ and $(B^{\op})^{-1}$ to $(K\cap H)^2$,
so the corrections in both identities of \eqref{eq:omega-bicharacter}
cancel. Define
\[
 \Rad(Q_B):=\ker\bigl(K\cap H\longrightarrow(K\cap H)^\vee,
                      \ a\longmapsto Q_B(a,-)\bigr).
\]
Applying Corollary~\ref{cor:twisted-inclusion-intersection} to a
subcategory and its centralizer gives the following more precise
description of its M\"uger center.

\begin{theorem}
\label{thm:muger}
One has
$
\Z_2(\Z_\omega(K,H,B))
=
\Z_\omega(\Rad(Q_B),HK,\Psi_B)$,
where $\Psi_B$ is the glued $\omega$-bicharacter obtained by applying
Lemma~\ref{lem:twisted-gluing} to the restrictions of $B$ and
$(B^{\op})^{-1}$ to $\Rad(Q_B)\times H$ and
$\Rad(Q_B)\times K$, respectively. Thus
$\Psi_B:=\Psi_{B,(B^{\op})^{-1}}$ on $\Rad(Q_B)\times HK$.
For the multiplication morphism $m:H\times K\to HK$,
\eqref{eq:twisted-gluing} gives the regular-function identity
\[
 (\id_{\Rad(Q_B)}\times m)^*(\Psi_B)(a,h,k)
   =\beta_a(h,k)^{-1}B(a,h)B(k,a)^{-1}.
\]
In constant-group notation,
$\Psi_B(a,hk)=\beta_a(h,k)^{-1}B(a,h)B(k,a)^{-1}$.
\end{theorem}

\begin{proof}
By Theorem~\ref{thm:twisted-centralizer},
\[
\Z_2(\Z_\omega(K,H,B))
=
\Z_\omega(K,H,B)
\cap
\Z_\omega(H,K,(B^{\op})^{-1}).
\]
The homomorphism defining the equalizer in
Corollary~\ref{cor:twisted-inclusion-intersection}(2) is
\[
 K\cap H\longrightarrow (K\cap H)^\vee,\qquad
 a\longmapsto B(a,-)\bigl((B^{\op})^{-1}(a,-)\bigr)^{-1}=Q_B(a,-).
\]
Its scheme-theoretic kernel is $\Rad(Q_B)$, and the second subgroup
in the intersection formula is $HK$. Substitution into
\eqref{eq:twisted-gluing} gives the claimed formula for $\Psi_B$.
\end{proof}

\subsection{Symmetry, non-degeneracy, and Lagrangian subcategories}

Recall that a tensor subcategory $\mathscr L$ of a non-degenerate
braided finite tensor category is called \emph{Lagrangian} if
$\mathscr L'=\mathscr L$. (Some authors require the additional assumption that $\mathscr L$ is Tannakian.)

\begin{corollary}
\label{cor:twisted-symmetry-nondegeneracy}
For $\Z_\omega(K,H,B)$ the following hold:
\begin{enumerate}
\item
$\Z_\omega(K,H,B)$ is symmetric if and only if
$K\subseteq H$ and $B(a,b)B(b,a)=1$
as an identity on $K^2$.

\item
$\Z_\omega(K,H,B)$ is non-degenerate if and only if
$HK=G$
and the ordinary symmetric bicharacter
$Q_B=BB^{\op}$
on $K\cap H$ is non-degenerate, equivalently the morphism
\[
K\cap H\rightarrow(K\cap H)^\vee,\qquad
a\mapsto Q_B(a,-)
\]
is an isomorphism.

\item
$\Z_\omega(K,H,B)$ is Lagrangian if and only if $K=H$ and
$B(a,b)B(b,a)=1$ on $K\times K$.
\end{enumerate}
\end{corollary}

\begin{proof}
(1) Symmetry is equivalent to
$\Z_\omega(K,H,B)\subseteq\Z_\omega(K,H,B)'$.
By Corollary~\ref{cor:twisted-inclusion-intersection} and Theorem~\ref{thm:twisted-centralizer}, this is equivalent
to $K\subseteq H$ and
$B=(B^{\op})^{-1}$
on $K\times K$, which is the stated identity.

(2) Non-degeneracy means that the M\"uger center is $\operatorname{Vec}$.
By Theorem~\ref{thm:muger} and Corollary~\ref{cor:twisted-fpdim},
its Frobenius--Perron dimension is $|\Rad(Q_B)|[G:HK]$.
This product is $1$ precisely when $HK=G$ and $\Rad(Q_B)=1$.
A homomorphism of finite group schemes with trivial scheme-theoretic
kernel is a closed immersion. Since $K\cap H$ and its Cartier dual
have the same order, the latter condition is equivalent to the
displayed morphism being an isomorphism.

(3) The category is Lagrangian precisely when it equals its
M\"uger centralizer. Theorem~\ref{thm:twisted-tensor-subcategory-classification} and
Theorem~\ref{thm:twisted-centralizer} show that
this is equivalent to
$(K,H,B)=(H,K,(B^{\op})^{-1})$,
as claimed.
\end{proof}

\begin{remark}
If $\omega=1$, $B$ is an ordinary bicharacter and
$(B^{\op})^{-1}$ is the Hopf algebra map denoted by $\overline B$ in
\cite{AG}.  Thus, Theorem~\ref{thm:twisted-centralizer} and
Corollary~\ref{cor:twisted-symmetry-nondegeneracy} specialize to
\cite[Theorem~4.5 and Corollary~4.6]{AG}. \qed
\end{remark}

\subsection{Classification of braided group scheme-theoretical
categories}
\label{subsec:braided-gst}
Recall that a finite tensor category is \emph{group scheme-theoretical} if it is
tensor equivalent to a category $\mathscr C(G,\eta,L,\psi)$ in the notation
of \cite[\S2.12]{GS}. Here $G$ is a finite group scheme, $\eta$ is a
normalized $3$-cocycle on $G$, $L\subseteq G$ is a closed subgroup
scheme, and $\psi$ is a normalized $2$-cochain on $L$ with
$d\psi=\eta|_{L^3}$. Equivalently, the category is categorically Morita
equivalent to some $\Coh(G,\eta)$
\cite[Theorem~5.3 and Definition~5.4]{Ge}. This is a property of the
underlying tensor category. We now show that the finite braided tensor
categories that are group scheme-theoretical are exactly the categories
$\Z_\omega(K,H,B)$.

\begin{theorem}
\label{thm:group-scheme-theoretical}
A finite braided tensor category $\mathscr B$ is group scheme-theoretical if
and only if it is braided tensor equivalent to $\Z_\omega(K,H,B)$ for some
finite group scheme $G$, some normalized $\omega\in Z^3(G,\GGm)$ and some
triple $(K,H,B)$. Under a fixed braided equivalence
$\Z(\mathscr B)\simeq\Z_\omega(G)$, the image of the canonical
embedding $\mathscr B\hookrightarrow\Z(\mathscr B)$ determines the
triple uniquely.
\end{theorem}

\begin{proof}
First, suppose $\mathscr B$ is group scheme-theoretical, so that it is
categorically Morita equivalent to $\Coh(G,\eta)$ for some finite group scheme
$G$ and normalized $\eta\in Z^3(G,\GGm)$. Let $\omega:=\eta^{-1}$. Morita invariance of the center \cite[Theorem~8.12.3]{EGNO} and
Proposition~\ref{prop:double-center-comparison} give braided equivalences
\[
 \Z(\mathscr B)\simeq\Z(\Coh(G,\eta))\simeq\Rep(D^{\eta^{-1}}(G))
 =\Rep(D^\omega(G)).
\]
In the convention of Proposition~\ref{prop:double-center-comparison},
the canonical fully faithful braided functor sends $X\in\mathscr B$ to
$(X,c_{-,X})$. Its essential image is closed under tensor products and
duals, and also under subquotients. Indeed, if $(Y,\gamma)$ is a
subobject of $(X,c_{-,X})$ with inclusion $i$, then for every $U$
\[
 (i\otimes\id_U)\gamma_U
 =c_{U,X}(\id_U\otimes i)
 =(i\otimes\id_U)c_{U,Y}.
\]
The forgetful functor is exact and tensor products are exact, so we
may cancel the monomorphism $i\otimes\id_U$. The quotient case
follows by cancelling the corresponding epimorphism on the right.
Thus the image is a tensor subcategory of $\Z(\mathscr B)$.
Transporting it through a fixed braided equivalence
$\Z(\mathscr B)\simeq\Rep(D^\omega(G))$,
Theorem~\ref{thm:twisted-tensor-subcategory-classification} gives a unique
triple $(K,H,B)$ with image $\Z_\omega(K,H,B)$. Since
$\mathscr B\hookrightarrow\Z(\mathscr B)$ is a fully faithful braided tensor
functor, it is a braided equivalence onto its image, so
$\mathscr B\simeq\Z_\omega(K,H,B)$ as braided tensor categories.

Conversely, fix a triple $(K,H,B)$ and let
\[
 D:=D^\omega(K,H,B),\qquad \mathscr T:=\Rep(D),\qquad
 A:=\jmath(\Ocal(K)),\qquad Q:=\kk[G/H],\qquad P:=P_{K,H,B}.
\]
Also let $K^{\op}$ be the opposite group
scheme, so that $\Ocal(K^{\op})=(\Ocal(K),\Delta_K^{\cop})$, and let
$\omega_K:=q_K^{\otimes3}(\omega_{321})$. By
Theorem~\ref{thm:corrected-normal-form},
Lemma~\ref{lem:function-quasi-hopf-subalgebra} and
\eqref{eq:corrected-associator}, $\jmath$ is an isomorphism of quasi-bialgebras
from $(\Ocal(K^{\op}),\omega_K)$ onto the quasi-Hopf subalgebra
$(A,\Phi_{K,H,B})$ of $D$. Since $A$ is commutative, the pentagon identity for
$\Phi_{K,H,B}$ is the $3$-cocycle identity for $\omega_K$, and
$\Rep(A)=\Coh(K^{\op},\omega_K)$. Thus restriction is a tensor functor
$F:\mathscr T\to\Coh(K^{\op},\omega_K)$. By
Corollary~\ref{cor:function-augmentation-explicit}, $P$ is a surjective strict
quasi-Hopf morphism onto the Hopf algebra $Q$, so
$P^{\otimes3}(\Phi_{K,H,B})=1\otimes1\otimes1$, and inflation along $P$ is an
injective tensor functor $\iota:\Rep(G/H)\to\mathscr T$.

Since $(P\circ\jmath)(a)=\varepsilon_K(a)1_Q$, the composite
$F\circ\iota$ is the standard fiber functor of $\Rep(G/H)$ followed
by the inclusion of $\operatorname{Vec}$ as the trivial objects of
$\Coh(K^{\op},\omega_K)$. In fact the kernel of $F$ is exactly the
image of $\iota$. A $D$-module restricts to a trivial $A$-module
precisely when $\jmath(\Ocal(K)^+)$ acts by zero, and this subspace
generates $\ker P$ as a two-sided ideal by
Corollary~\ref{cor:function-augmentation-explicit}.

By \eqref{eq:particular-normal-basis},
$D$ is a free left $A$-module of rank $[G:H]$. Every finite-dimensional
$A$-module is a quotient of a free $A$-module of finite rank, hence of some
$F(D^{\oplus n})$. Thus $F$ is surjective. Moreover, by Corollary~\ref{cor:twisted-fpdim},
\[
 \FPdim\mathscr T=|K|[G:H]=\FPdim\Rep(G/H)\cdot\FPdim\Coh(K^{\op},\omega_K).
\]
By \cite[Theorem~3.4]{EG2},
$\Rep(G/H)\xrightarrow{\iota}\mathscr T\xrightarrow{F}\Coh(K^{\op},\omega_K)$
is an exact sequence of finite tensor categories with respect to the standard
fiber functor of $\Rep(G/H)$. Apply the Morita equivalence in the
proof of \cite[Corollary~6.4(1)]{BG} with $G_1=G/H$ and
$G_2=K^{\op}$. It identifies the dual of $\mathscr T$ with respect
to $\Coh(K^{\op},\omega_K)$ with $\Coh(\widetilde G,\widetilde\omega)$
for a finite group scheme $\widetilde G$ and a $3$-cocycle
$\widetilde\omega$. Thus $\mathscr T$ is group scheme-theoretical.
\end{proof}

\begin{remark}
\label{rem:braided-gst-fusion}
For fusion categories over $\mathbb C$, the ``only if'' direction of
Theorem~\ref{thm:group-scheme-theoretical} is \cite[Remark~5.12]{NNW},
combined with \cite[Theorem~5.11]{NNW}. The ``if'' direction is an immediate
consequence of \cite[Proposition~9.7.9(i)]{EGNO}.
The proof of Theorem~\ref{thm:group-scheme-theoretical}
uses the exact sequence above and requires no assumption that group
scheme-theoretical categories are closed under tensor subcategories.
\qed
\end{remark}

\section{Simple objects and projective covers}
\label{sec:simples-projectives}
We now give the twisted analogue of \cite[Section~4.3]{AG}.
The ambient orbit-supported equivalences, inverse-orbit duality, and
projective covers are described in \cite[Theorem~7.3]{GS}.
For the quotient category we use its own crossed-product algebra on
$K$. The relative projective construction below follows the
nilpotent-ideal and idempotent-lifting method of
\cite[Proposition~5.3 and Theorem~5.4]{GS}.
The construction uses full infinitesimal neighborhoods in $K$.

The main result is Theorem~\ref{thm:twisted-simples-projectives}.
The simple objects of $\Z_\omega(K,H,B)$ are labeled by pairs $(C_g,M)$, where
$C_g\subseteq K$ is a scheme-theoretic $G$-conjugacy orbit with a
chosen representative $g\in K(\kk)$ and $M$ is a simple object of
$\Rep(G_g/H,\psi_g)$. Here $\psi_g$ is a $2$-cocycle on
$G_g/H$ obtained from $\omega$ and $B$. The simple object labeled by $(C_g,M)$
is supported on $C_g$, but its projective cover is supported on the full
infinitesimal neighborhood $X_g$ of $C_g(\kk)$ in $K$.

\subsection{The induced cocycle and the ambient orbit decomposition}
\label{subsec:ambient-orbits}
For $g\in G(\kk)$ let $G_g:=C_G(g)$ be its scheme-theoretic centralizer
and let $C_g$ be its orbit under right conjugation. The orbit map
\[
 G\longrightarrow C_g\simeq G_g\backslash G,\qquad
 r\longmapsto r^{-1}gr
\]
is faithfully flat. We regard $C_g$ as a closed subscheme of $G$;
it need not be reduced. Let $\ev_g:\Ocal(G)\to\kk$
be evaluation at $g$. In this section $\beta_g$ denotes the
restriction of $\beta_\omega(g,-,-)$ to $G_g\times G_g$, namely
\begin{equation}
\beta_g
:=
(\ev_g\otimes\iota_g^*\otimes\iota_g^*)(\beta_\omega)
\in \bigl(\Ocal(G_g)^{\otimes 2}\bigr)^\times,
\label{eq:beta-g-hopf}
\end{equation}
where $\iota_g:G_g\hookrightarrow G$ is the inclusion. Writing
$\Delta_g$ for the coproduct of $\Ocal(G_g)$, the $3$-cocycle identity \eqref{eq:3cocycle-hopf} implies
\begin{equation*}
(1\otimes\beta_g)(\id\otimes\Delta_g)(\beta_g)
=(\Delta_g\otimes\id)(\beta_g)(\beta_g\otimes1),
\end{equation*}
with the usual counital normalization. Thus $\beta_g$ is a normalized regular $2$-cocycle on $G_g$,
or equivalently a scalar-valued Hopf $2$-cocycle on the dual Hopf
algebra $\kk[G_g]$.

On arbitrary scheme-valued points $x,y$ of $G_g$ we have
\begin{equation*}
 \beta_g(x,y)=\frac{\omega(g,x,y)\omega(x,y,g)}{\omega(x,g,y)}.
\end{equation*}
This is the restriction of \eqref{eq:universal-beta}, or of
\eqref{eq:Theta-constant-group} in the constant case.
The corresponding twisted stabilizer algebra $\kk^{\beta_g}[G_g]$ is
$\kk[G_g]$ (as a vector space) with the product $[u]\,[v]=\langle\beta_g,u_1\otimes v_1\rangle[u_2v_2]$,
and $\Rep(G_g,\beta_g)$ denotes its category of finite-dimensional modules.

For the parameter $\omega$ the conjugation groupoid cocycle in
\cite[(7.1)]{GS} is $\beta_\omega$. For the center
$\Z(\Coh(G,\omega^{-1}))$ considered here, the corresponding
\emph{forward} transport multiplier is therefore $\beta_\omega^{-1}$.
Explicitly, write $a\cdot x=x^{-1}ax$. On a $D^\omega(G)$-module
$M$ the operator $1\bowtie x$ gives a map of pulled-back sheaves
$U_x(a):M_{a\cdot x}\to M_a$ satisfying
\[
 U_x(a)U_y(a\cdot x)=\beta_\omega(a,x,y)U_{xy}(a).
\]
Indeed this is \eqref{eq:twisted-double-multiplication-explicit}
on universal points. The maps $U_x(a)$ are invertible by taking
$y=x^{-1}$, and the forward transports are their inverses. Thus the
left-module multiplier at the stabilizer is $\beta_g$, in agreement
with Remark~\ref{rem:parameter-transport-dictionary}.

For a full subcategory $\mathscr D$ of a finite abelian category $\mathscr C$, we write $\operatorname{Serre}_{\mathscr C}(\mathscr D)$ for the smallest full
subcategory of $\mathscr C$ that contains $\mathscr D$ and is closed under
subquotients and extensions.

\begin{proposition}
\label{prop:orbit-serre-blocks}
Let $C_g\subseteq G$ be a closed conjugacy orbit. Let
$\Z_\omega(G)_{C_g}^{\mathrm{orb}}\subseteq \Z_\omega(G)$ be the full subcategory of objects
annihilated by the ideal defining $C_g$, and set
\[
 \overline{\Z_\omega(G)_{C_g}^{\mathrm{orb}}}
 :=\operatorname{Serre}_{\Z_\omega(G)}
       \bigl(\Z_\omega(G)_{C_g}^{\mathrm{orb}}\bigr).
\]
With the stabilizer convention of this paper, transitive twisted descent
gives an equivalence of abelian categories
\[
 F_{C_g}:\Rep(G_g,\beta_g)\xrightarrow{\simeq}
             \Z_\omega(G)_{C_g}^{\mathrm{orb}}.
\]
After one representative $g$ has been chosen in each orbit, these
equivalences label all simple objects without repetitions, and
\[
 \Z_\omega(G)=\bigoplus_{C_g}
       \overline{\Z_\omega(G)_{C_g}^{\mathrm{orb}}}.
\]
\end{proposition}

\begin{proof}
The categorical statement is \cite[Theorem~7.3(1)--(2)]{GS}, using
the conjugation realization of \cite[Proposition~7.1]{GS} and its
stabilizer calculation in \cite[Lemma~7.2]{GS}. When applying it to
our algebraic realization, the module and transport conventions are
translated through Proposition~\ref{prop:double-center-comparison}
with the dictionary of Remark~\ref{rem:parameter-transport-dictionary}.
The support argument can also be seen directly. The union $X_g^G$ of the
full local components of $G$ at $C_g(\kk)$ is invariant and open and closed.
Its invariant idempotent gives a direct summand. The ideal of $C_g$ in
$X_g^G$ is invariant and nilpotent, and therefore annihilates every simple
object of this summand. It follows that the summand is exactly the
Serre closure of the orbit-supported category. This is the argument
of \cite[Theorem~5.1 and Remark~5.2]{GS}.
\end{proof}

\begin{remark}
\label{rem:fiber-functor}
We record the fiber description of $F_{C_g}$ from
\cite[Theorem~3.4 and Theorem~7.3(1)]{GS} in the conventions of this paper
(Remark~\ref{rem:parameter-transport-dictionary}).
Let $C_g$ and $g$ be as in Proposition~\ref{prop:orbit-serre-blocks}, and let
$M\in\Z_\omega(G)^{\mathrm{orb}}_{C_g}$. Then $M$ is an
$\Ocal(C_g)$-module. Let $\mathfrak m_g\subseteq\Ocal(C_g)$ be the ideal of
the point $g$, and let $M_g:=M/\mathfrak m_gM$ be the fiber of $M$ at $g$.
For $u\in\kk[G_g]$ and $f\in\Ocal(G)$, the functions $u\coadj f$ and
$\varepsilon(u)f$ agree at $g$, so by
\eqref{eq:twisted-double-multiplication-explicit} the operator $1\bowtie u$
preserves $\mathfrak m_gM$. Write $[u]$ for the induced operator on $M_g$.
Since $\Theta_\omega^G(u,v)$ takes the value $\langle\beta_g,u\otimes v\rangle$
at $g$, these satisfy $[u][v]=\langle\beta_g,u_1\otimes v_1\rangle[u_2v_2]$,
so $M_g\in\Rep(G_g,\beta_g)$. The functor $M\mapsto M_g$ is a
quasi-inverse of $F_{C_g}$. In particular it is exact, and for
$V\in\Rep(G_g,\beta_g)$ the underlying $\Ocal(C_g)$-module of $F_{C_g}(V)$ is
locally free of rank $\dim_\kk V$ \cite[Theorem~3.4]{GS}. \qed
\end{remark}

\subsection{The stabilizer quotient}
\label{subsec:stabilizer-quotient}
Fix a triple $(K,H,B)$ and let $g\in K(\kk)$. Since $K$ is normal,
the conjugacy orbit $C_g$ is contained in $K$.
We write
\begin{equation*}
 |C_g|:=\dim_\kk\Ocal(C_g)=[G:G_g].
\end{equation*}
Here $|C_g|$ is the scheme-theoretic length of the orbit, whereas
$|C_g(\kk)|$ denotes its number of closed points.
Since $H$ centralizes $K$, one has $H\subseteq G_g$. Let $\beta_g\in Z^2(G_g,\GGm)$ be the $2$-cocycle of
\eqref{eq:beta-g-hopf}.  Evaluation of $B$ at $g$ gives the
$1$-dimensional $\beta_g|_{H\times H}$-projective character
\begin{equation*}
B_g:\kk[H]\longrightarrow\kk,\qquad
B_g(v):=B(v)(g).
\end{equation*}

Let $\pi_g:\kk[G_g]\twoheadrightarrow\kk[G_g/H]$ be the restriction of
$\pi_H:\kk[G]\twoheadrightarrow\kk[G/H]$. For compatibility with the
global crossed product we use the section
\[
 \gamma_g:=\gamma_H|_{\kk[G_g/H]}:
      \kk[G_g/H]\hookrightarrow\kk[G_g].
\]
To justify the target, write $\varpi:G\to G/H$ for the quotient morphism.
Since $G_g=\varpi^{-1}(G_g/H)$ scheme-theoretically, the ideal of $G_g$ in
$\Ocal(G)$ is generated by the pullbacks of functions vanishing on
$G_g/H$. For such a function $b$, $f\in\Ocal(G)$ and
$x\in\kk[G_g/H]$, colinearity gives
\[
 \langle f\varpi^*(b),\gamma_H(x)\rangle
 =\langle f,\gamma_H(x_1)\rangle\langle b,x_2\rangle=0 .
\]
Hence $\gamma_g$ is a normalized right $\kk[G_g/H]$-colinear
section of $\pi_g$. It carries grouplikes to grouplikes and is
convolution invertible by the criterion in \S\ref{subsec:cleft-data}.

Recall the twisted stabilizer algebra $\kk^{\beta_g}[G_g]$ from
\S\ref{subsec:ambient-orbits}.
Evaluating \eqref{eq:twisted-multiplicativity-convolution} at $g$ gives
\begin{equation*}
 \langle\beta_g,v_1\otimes w_1\rangle B_g(v_2w_2)
    =B_g(v)B_g(w),\qquad v,w\in\kk[H].
\end{equation*}
Thus $[v]\mapsto B_g(v)$ is an algebra homomorphism from
$\kk^{\beta_g|_{H\times H}}[H]$ to $\kk$.
Form the quotient
\[
   A_g:=
   \kk^{\beta_g}[G_g]\Big/
   \left\langle
      [v]-B_g(v)1\ \middle|\ v\in\kk[H]
   \right\rangle.
\]
Apply the proof of Proposition~\ref{prop:intermediate-normal-basis}
to the scalar crossed-product extension
\[
 \kk^{\beta_g|_{H\times H}}[H]\subseteq\kk^{\beta_g}[G_g],
\]
with quotient Hopf algebra $\kk[G_g/H]$.
Let $I$ be the kernel of
$\kk^{\beta_g|_{H\times H}}[H]\to\kk$,
$[v]\mapsto B_g(v)$.
The restriction of \eqref{eq:twisted-equivariance} along
$\{g\}\times G_g\times H$ gives crossed-conjugation compatibility,
so the argument preceding \eqref{eq:B-ideal-two-sided} yields
\[
 \kk^{\beta_g}[G_g]I\subseteq I\kk^{\beta_g}[G_g].
\]
Lemma~\ref{lem:galois-descent} therefore gives a right
$\kk[G_g/H]$-colinear normal-basis isomorphism
\[
   \mathcal N_g:\kk[G_g/H]\xrightarrow{\cong}A_g,
   \qquad
   x\mapsto
   \overline{[\gamma_g(x)]}.
\]

Define the mixed scalar cochain
\[
   \kappa_g:=\varepsilon_{\kk[G_g/H]}\circ\mathcal N_g^{-1}
     \circ\bigl(u\mapsto\overline{[u]}\bigr):\kk[G_g]\to\kk.
\]
By right colinearity of $\mathcal N_g^{-1}$ it satisfies
\[
   \overline{[u]}
      =
   \kappa_g(u_1)\,
   \mathcal N_g(\pi_g(u_2)).
\]
Then define
\begin{equation}
\label{eq:psi-scheme}
   \psi_g(x,y)
      :=
   \left\langle
      \beta_g,
      \gamma_g(x)_1\otimes\gamma_g(y)_1
   \right\rangle
   \kappa_g\!\left(
      \gamma_g(x)_2\gamma_g(y)_2
   \right).
\end{equation}
The scalar specialization of
\eqref{eq:sigma-convolution-factorization}--\eqref{eq:sigma-convolution-inverse}
with cleaving map $\mathcal N_g$ shows that $\psi_g$ is
convolution invertible. Associativity transported through $\mathcal N_g$
gives the cocycle identity, and normalization gives the counital
conditions. Thus $\psi_g$ is a normalized scalar Hopf $2$-cocycle on
$\kk[G_g/H]$, and transport gives a surjective algebra map
\begin{equation}
\label{eq:pg-surjective}
   p_g:\kk^{\beta_g}[G_g]\twoheadrightarrow
      \kk^{\psi_g}[G_g/H],
   \qquad
   p_g([u])=\kappa_g(u_1)[\pi_g(u_2)].
\end{equation}

By construction, $p_g$ is the quotient map
$\kk^{\beta_g}[G_g]\twoheadrightarrow A_g$ followed by $\mathcal N_g^{-1}$.
Hence $\ker p_g$ is the ideal generated by the elements $[v]-B_g(v)1$ with
$v\in\kk[H]$, and $p_g$ induces an algebra isomorphism
$A_g\cong\kk^{\psi_g}[G_g/H]$ with inverse $\mathcal N_g$. In particular,
we identify $\Rep(G_g/H,\psi_g)$ with the full subcategory
of $\Rep(G_g,\beta_g)$ obtained by inflation along $p_g$. We also write
$F_{C_g}$ for the composite of inflation and the orbit equivalence.

We compare the two cochains with those of the global quotient.
By \eqref{eq:induced-action-is-conjugation}, evaluation at $g$ is
$\kk[G_g/H]$-invariant on $\Ocal(K)$. Thus by
\eqref{eq:corrected-multiplication}, evaluation
$a\#x\mapsto a(g)[x]$ on the subalgebra
$\Ocal(K)\#\kk[G_g/H]$ is an algebra map to the twisted stabilizer
algebra with multiplier $(x,y)\mapsto \sigma_{\omega,B}(x,y)(g)$.
The latter is a normalized cocycle by restriction of the crossed-product
identity to the stabilizer. Composing this evaluation with
$[u]\mapsto\theta_{K,H,B}(1\bowtie u)$ for $u\in\kk[G_g]$ gives
\[
 [u]\longmapsto\kappa(u_1)(g)[\pi_g(u_2)]
\]
by \eqref{eq:corrected-quotient-map}. This is an algebra map from
$\kk^{\beta_g}[G_g]$, since the multiplication correction of the
double evaluates to $\beta_g$. It factors through $A_g$ and sends
$\overline{[\gamma_g(x)]}$ to $[x]$. Thus on $A_g$ it is precisely
$\mathcal N_g^{-1}$ in the indicated bases. Comparing the maps and
products and applying the linear functional $[x]\mapsto\varepsilon(x)$
gives
\[
 \kappa_g(u)=\kappa(u)(g),\qquad
 \psi_g(x,y)=\sigma_{\omega,B}(x,y)(g).
\]
For another choice of section the two normal-basis maps differ by a
colinear automorphism $x\mapsto d(x_1)x_2$ of $\kk[G_g/H]$, with
$d$ a normalized convolution unit. Rescaling by $d$ changes $\psi_g$
by a coboundary. In particular the quotient $A_g$ is independent of
the chosen section.

If \(G\) is a {\bf constant} group, choose a normalized set-theoretic
section \(s:G_g/H\to G_g\), for \(x\in G_g\) write \(x=h_xs(\bar x)\) 
with \(h_x\in H\), and let
\[
   c(q,r):=s(q)s(r)s(qr)^{-1}.
\]
Then
\[
   \kappa_g(x)
      =
   \beta_g(h_x,s(\bar x))^{-1}B_g(h_x),
\]
and \eqref{eq:psi-scheme} becomes
\[
   \psi_g(q,r)
      =
   \beta_g(s(q),s(r))
   \beta_g(c(q,r),s(qr))^{-1}
   B_g(c(q,r)),
\]
as required by the mixed cleaving formula.

With $F_{C_g}$ as in Proposition~\ref{prop:orbit-serre-blocks}, set
\[
   \Z_{C_g}^{\mathrm{orb}}
      :=
   \Z_\omega(K,H,B)
      \cap
   \Z_\omega(G)_{C_g}^{\mathrm{orb}}.
\]

\begin{lemma}
\label{lem:twisted-stabilizer-quotient}
The essential image of
$\Rep(G_g/H,\psi_g)
\rightarrow
\Rep(G_g,\beta_g)$
under inflation along $p_g$ \eqref{eq:pg-surjective} consists precisely of those twisted
$G_g$-modules on which $H$ acts through $B_g$. Moreover,
\[
F_{C_g}
\bigl(\Rep(G_g/H,\psi_g)\bigr)
=
\Z_{C_g}^{\mathrm{orb}}.
\]
\end{lemma}

\begin{proof}
The first assertion follows directly from the quotient relations
$[h]=B_g(h)1$.

For the second assertion, the relations from $\ker q_K$ already hold
on any object supported scheme-theoretically on $C_g\subseteq K$.
The remaining relations \eqref{eq:rB} are exactly
$U_h(a)=B(a,h)\id_{M_a}$ on $C_g\times H$. Restriction to $a=g$
gives the required scalar action on $M_g$. Conversely, assume that
scalar action on $M_g$. For universal points $r\in G$ and $h\in H$
the transport identity gives
\[
 U_r(g) U_h(g\cdot r) U_r(g)^{-1}
 =\Xi_\omega^{K,H}(g,r,h)\,U_{rhr^{-1}}(g).
\]
In fact the multiplier on the right is
$\beta_\omega(g,r,h)\beta_\omega(g,rh,r^{-1})/
\beta_\omega(g,r,r^{-1})$. Since $H$ is normal, the right side equals
$B(g\cdot r,h)\id_{M_g}$ by \eqref{eq:twisted-equivariance}.
This proves the scalar identity after pullback along the faithfully flat
map $G\times H\to C_g\times H$, $(r,h)\mapsto(g\cdot r,h)$, hence
on the entire scheme $C_g\times H$.
\end{proof}

The same calculation describes a change of representative. For
$r\in G(\kk)$ and $g'=g\cdot r$, define
\[
 d_r(a):=
 \frac{\beta_\omega(g,r,a)\beta_\omega(g,ra,r^{-1})}
      {\beta_\omega(g,r,r^{-1})},
 \qquad a\in G_{g'}.
\]
The groupoid cocycle identity gives
\[
 \beta_{g'}(a,b)d_r(ab)
 =d_r(a)d_r(b)\beta_g(rar^{-1},rbr^{-1}).
\]
Thus the rule $[a]\mapsto d_r(a)[rar^{-1}]$ on universal points,
extended by contraction with distributions, gives an isomorphism
$\kk^{\beta_{g'}}[G_{g'}]\to\kk^{\beta_g}[G_g]$. Indeed $d_r$ is
invertible and conjugation identifies the stabilizers. On $H$ we have
$d_r(h)B(g,rhr^{-1})=B(g',h)$, so the isomorphism descends to
$A_{g'}\cong A_g$. Compare \cite[Proposition~4.3]{GS}.

\subsection{Support and projective covers}
\label{subsec:support-projectives}
For \(C_g\subseteq K\), define the corresponding Serre summand by
\[
   \overline{\Z}_{C_g}
      :=
   \operatorname{Serre}_{\Z_\omega(K,H,B)}
   \bigl(\Z_{C_g}^{\mathrm{orb}}\bigr).
\]

The notation \(\Z_{C_g}^{\mathrm{orb}}\) will always refer to the
orbit-supported subcategory, whereas \(\overline{\Z}_{C_g}\) will refer
to its Serre summand, which need not be indecomposable.

Let $D:=D^\omega(K,H,B)$.
By \eqref{eq:induced-action-is-conjugation}, the action on $\Ocal(K)$
is induced by right conjugation of $G/H$ on $K$.
Let
$\Sigma_{\omega,B}\in\Ocal(K\times(G/H)\times(G/H))^\times$
be the regular function corresponding to $\sigma_{\omega,B}$,
whose convolution invertibility was proved in
\S\ref{subsubsec:multiplication-cochain}, and let
$\Phi_{\omega,B}:=\Sigma_{\omega,B}^{-1}$.
The crossed-system identities make $\Phi_{\omega,B}$ a normalized
action-groupoid cocycle, in the sense of \cite[(2.9)]{GS}.
With the forward-transport convention of
\cite[Definition~2.1]{GS}, the crossed-product realization gives
\begin{equation*}
 \Rep(D)\simeq\Coh^{(G/H,\Phi_{\omega,B})}(K).
\end{equation*}
The inverse in this formula records the passage from left module
operators to forward transports. For a scheme-valued point $a$ of $G/H$, write
$U_a$ for the operator associated with $1\#a$. Then for every $x$, 
$U_a(x):M_{x\cdot a}\to M_x$ and the relations are
\[
 U_aU_b=\Sigma_{\omega,B}(-;a,b)U_{ab},\qquad
 \theta_a(x)=U_a(x)^{-1},
\]
so that
\[
 \theta_b(x\cdot a)\theta_a(x)
   =\Sigma_{\omega,B}(x;a,b)^{-1}\theta_{ab}(x).
\]
These formulas denote identities of the corresponding pulled-back
sheaf maps. Equivalently one may use the twisted-coring construction
of \cite[Proposition~2.9]{GS}. The stabilizer of $g$ is $G_g/H$.
With the compatible section $\gamma_g$ chosen above the
left-module multiplier at $g$ is exactly $\psi_g$, so the
forward-transport multiplier there is $\psi_g^{-1}$.

\begin{lemma}
\label{lem:invariant-ideals-central}
Let $I\subseteq\Ocal(K)$ be an ideal stable under the action of $G/H$ on
$\Ocal(K)$ induced by right conjugation. Then $\jmath(I)D=D\jmath(I)$ is a
two-sided ideal of $D$. In particular, an invariant idempotent of $\Ocal(K)$
is central in $D$.
\end{lemma}

\begin{proof}
By \eqref{eq:mixed-product-action} and
\eqref{eq:induced-action-is-conjugation},
$t(x)\jmath(a)=\jmath(x_1\cdot a)t(x_2)$ for $x\in\kk[G/H]$ and $a\in\Ocal(K)$,
where $x\cdot a$ is induced by right conjugation of $G/H$ on $K$. Also $\jmath(a)t(x)=t(x_1)\jmath(S(x_2)\cdot a)$, since
$\kk[G/H]$ is cocommutative.
Since $D$ is spanned by the products $\jmath(a)t(x)$ by
\eqref{eq:particular-normal-basis}, both assertions follow.
\end{proof}

Let $K^\circ\subseteq K$ be the identity component of $K$. Since $\kk$ is
algebraically closed, $K_{\mathrm{red}}$ is the constant subgroup scheme
associated with the finite group $K(\kk)$. We use $K(\kk)$ and
$C_g(\kk)$ also for the corresponding reduced finite schemes.
Multiplication $K^\circ\times K(\kk)\to K$ is an isomorphism of schemes. In
particular $|K|=|K^\circ|\,|K(\kk)|$.

\begin{proposition}
\label{prop:relative-projective-cover}
Let $X_g\subseteq K$ be the union of the full local components at
$C_g(\kk)$, and let $e_g\in\Ocal(K)$ be its idempotent. Set
\[
 E_g:=e_gD,\qquad
 I_g:=\ker\bigl(\Ocal(X_g)\longrightarrow\Ocal(C_g)\bigr),\qquad
 J_g:=I_gE_g.
\]
Then $J_g$ is a nilpotent two-sided ideal,
$E_g\text{-}\mathrm{mod}\simeq\overline\Z_{C_g}$, and
$(E_g/J_g)\text{-}\mathrm{mod}\simeq\Z_{C_g}^{\mathrm{orb}}$.
For a simple $M\in\Rep(G_g/H,\psi_g)$, let $P_{G_g/H,\psi_g}(M)$ be
its projective cover in that category. Choose a primitive idempotent
$\bar f\in E_g/J_g$ such that
\[
 (E_g/J_g)\bar f\cong F_{C_g}\bigl(P_{G_g/H,\psi_g}(M)\bigr)
\]
in the orbit-supported category, and lift it to an idempotent
$f\in E_g$. The left $E_g$-module $E_gf$ is the projective cover of
$F_{C_g}(M)$ in $\overline\Z_{C_g}$, and hence in $\Rep(D)$.
There is a noncanonical isomorphism of underlying $\Ocal(K)$-modules
\begin{equation}
\label{eq:relative-projective-underlying-object}
 \begin{aligned}
 E_gf&\cong\Ocal(X_g)\otimes_\kk P_{G_g/H,\psi_g}(M)\\
     &\cong\Ocal(K^\circ)\otimes\Ocal(C_g(\kk))
                      \otimes P_{G_g/H,\psi_g}(M).
 \end{aligned}
\end{equation}
In particular,
\begin{equation}
\label{eq:relative-projective-dimension}
 \FPdim P_{\overline\Z_{C_g}}(F_{C_g}(M))
   =|K^\circ|\,|C_g(\kk)|\,\dim P_{G_g/H,\psi_g}(M).
\end{equation}
The $E_g$-action on $E_gf$ supplies the equivariant structure on the
whole of $X_g$. The isomorphisms in
\eqref{eq:relative-projective-underlying-object} concern only the
underlying $\Ocal(K)$-module.
\end{proposition}

\begin{proof}
We adapt the construction in \cite[Proposition~5.3 and
Theorem~5.4]{GS} to the present crossed product. Its application to
finite action groupoids is also explained in the proof of
\cite[Theorem~7.3]{GS}.
The subscheme $X_g$ is invariant since
the two idempotents expressing invariance agree modulo the nilradical
of $\Ocal(K\times(G/H))$, and idempotents lift uniquely through a
nilpotent ideal in a commutative algebra. Thus $e_g$ is invariant and
central in $D$ by Lemma~\ref{lem:invariant-ideals-central},
and $E_g$ is the algebra of the corresponding Serre
summand. This is the support argument of \cite[Theorem~5.1]{GS}.

The ideal $I_g$ is invariant because $C_g$ is an invariant closed
subscheme of $X_g$. It is nilpotent since $X_g$ and $C_g$ have the
same closed points and $\Ocal(X_g)$ is Artinian. Lemma~\ref{lem:invariant-ideals-central}
gives $I_gE_g=E_gI_g$ and $J_g^n\subseteq I_g^nE_g$ for every $n$.
The quotient therefore imposes exactly the orbit-support condition.
This also follows from \cite[Corollary~2.10]{GS}.
The orbit equivalence in
Lemma~\ref{lem:twisted-stabilizer-quotient} identifies
$F_{C_g}(P_{G_g/H,\psi_g}(M))$ with an indecomposable projective
$(E_g/J_g)$-module, so the specified primitive $\bar f$ exists.
Idempotents lift through $J_g$. Any lift $f$ is primitive, since
a nontrivial orthogonal decomposition would give one for $\bar f$
or a nonzero idempotent in a nilpotent ideal.

The module $E_gf$ is projective. Every simple $E_g$-module $S$ is
annihilated by $J_g$ and
\[
 \Hom_{E_g}(E_gf,S)
   \cong\Hom_{E_g/J_g}((E_g/J_g)\bar f,S).
\]
This space has dimension one if $S\cong F_{C_g}(M)$ and dimension
zero for every other simple. Thus $E_gf$ has simple head
$F_{C_g}(M)$ and is its projective cover. Projectivity in this
summand is the same as projectivity in $\Rep(D)$.

Finally, the normal basis makes $E_g$ free as a left $\Ocal(X_g)$-module.
Right multiplication by $f$ exhibits $E_gf$ as a direct summand,
so $E_gf$ is a finite projective $\Ocal(X_g)$-module. Its reduction
$$E_gf/I_g E_gf\cong(E_g/J_g)\bar f$$
is the underlying sheaf of
$F_{C_g}(P_{G_g/H,\psi_g}(M))$, of constant rank
$r:=\dim P_{G_g/H,\psi_g}(M)$ on $C_g$
by Remark~\ref{rem:fiber-functor}.
The algebra $\Ocal(X_g)$ is a product of local Artinian algebras.
Projective modules over each factor are free, and reduction through
the nilpotent ideal preserves the rank. Hence $E_gf\cong \Ocal(X_g)^{\oplus r}$.

Multiplication gives a scheme isomorphism
\[
 K^\circ\times C_g(\kk)\xrightarrow{\cong}X_g,
 \qquad (k,c)\longmapsto kc.
\]
In the second isomorphism of
\eqref{eq:relative-projective-underlying-object}, the
$\Ocal(K)$-module structure is obtained from this map followed by
$X_g\hookrightarrow K$. The stabilizer projective is a multiplicity
space. This proves \eqref{eq:relative-projective-underlying-object}
and \eqref{eq:relative-projective-dimension}.

The equivariant maps are recovered from the $E_g$-action on $E_gf$.
The corresponding coaction formula in the coring presentation is
given in \cite[(5.6)]{GS}.
\end{proof}

\subsection{Duality and the main theorem}
\label{subsec:duality-main-theorem}
Let $M\in\Rep(G_g/H,\psi_g)$. Inversion carries the orbit
$C_g$ isomorphically onto $C_{g^{-1}}$. Since $S_\omega$ restricts to
$S_G$ on the function part
(Lemma~\ref{lem:function-quasi-hopf-subalgebra}), the ideal of
$C_{g^{-1}}$ annihilates the left dual $F_{C_g}(M)^*$. This dual lies in
$\Z_\omega(K,H,B)$ by rigidity. Using $g^{-1}$ as representative of
the inverse orbit and $G_{g^{-1}}=G_g$, define
\begin{equation}
\label{eq:GS-corrected-dual-label}
 M^\vee:=F_{C_{g^{-1}}}^{-1}\bigl(F_{C_g}(M)^*\bigr)
 \in\Rep(G_g/H,\psi_{g^{-1}}).
\end{equation}
Here the quasi-inverse takes the fiber at $g^{-1}$ with its induced
stabilizer action, as in Remark~\ref{rem:fiber-functor} and
Lemma~\ref{lem:twisted-stabilizer-quotient}. If the chosen representative
of $C_{g^{-1}}$ differs from $g^{-1}$, one then transports this label by
the preceding change-of-representative isomorphism.
See also \cite[Theorem~7.3(3)]{GS}.

For an orbit-indexed Serre summand we use the regular weighted-sum
convention
\begin{equation}
\label{eq:GS-Serre-summand-dimension}
 \FPdim(\overline\Z_{C_g})
  :=\sum_{S\in\Irr(\overline\Z_{C_g})}
        \FPdim(S)\FPdim(P_{\mathscr T}(S)),
 \qquad \mathscr T:=\Rep(D).
\end{equation}
A Serre summand need not be a tensor subcategory. Compare \cite[Theorem~7.3(5)]{GS}.

\begin{theorem}
\label{thm:twisted-simples-projectives}
Let $\mathscr T:=\Z_\omega(K,H,B)$. For each orbit $C_g\subseteq K$ the following hold.
\begin{enumerate}
\item The stabilizer equivalence restricts to
\[
 F_{C_g}:\Rep(G_g/H,\psi_g)\xrightarrow{\simeq}
                     \Z_{C_g}^{\mathrm{orb}}.
\]
\item The simple objects of $\overline\Z_{C_g}$ are precisely the $F_{C_g}(M)$ with $M$ simple in $\Rep(G_g/H,\psi_g)$, and
\[
 \mathscr T=\bigoplus_{C_g}\overline\Z_{C_g}.
\]
Each summand is a Serre subcategory and may contain several blocks.
\item Duality exchanges $\overline\Z_{C_g}$ and $\overline\Z_{C_{g^{-1}}}$, and
$M\mapsto M^\vee$ defined in \eqref{eq:GS-corrected-dual-label} is an exact contravariant equivalence
$\Rep(G_g/H,\psi_g)\to\Rep(G_g/H,\psi_{g^{-1}})$ that preserves dimensions
and simple objects. By definition $F_{C_g}(M)^*\cong F_{C_{g^{-1}}}(M^\vee)$.
\item For every $M\in\Rep(G_g/H,\psi_g)$,
\[
 \FPdim(F_{C_g}(M))=|C_g|\dim_\kk M.
\]
\item For simple $M$, the projective cover of $F_{C_g}(M)$ is the lifted-idempotent
module of Proposition~\ref{prop:relative-projective-cover}.
Its underlying $\Ocal(K)$-module is noncanonically
\[
 \Ocal(K^\circ)\otimes\Ocal(C_g(\kk))
                    \otimes P_{G_g/H,\psi_g}(M),
\]
and its dimension is
\[
 \FPdim P_{\mathscr T}(F_{C_g}(M))
   =|K^\circ|\,|C_g(\kk)|\,\dim P_{G_g/H,\psi_g}(M).
\]
The equivariant structure is the one constructed on the full
neighborhood $X_g$.
\item With the convention \eqref{eq:GS-Serre-summand-dimension},
\[
 \FPdim(\overline\Z_{C_g})=|K^\circ|\,|C_g(\kk)|\,[G:H].
\]
\end{enumerate}
\end{theorem}

\begin{proof}
Part~(1) is Lemma~\ref{lem:twisted-stabilizer-quotient}.
For~(2), the invariant-idempotent argument in
Proposition~\ref{prop:relative-projective-cover} decomposes the category
according to the full local neighborhoods of its orbits.
Explicitly, the orthogonal central idempotents $e_g$ of
Proposition~\ref{prop:relative-projective-cover} sum to $1$ because the $X_g$
partition $K$.
The orbit ideal is nilpotent on each neighborhood and annihilates all simples,
so its simples are exactly those in the orbit-supported category.
This is the restriction to $K$ of the support argument in
\cite[Theorem~5.1 and Theorem~7.3(1)--(2)]{GS}.

Part~(3) follows from the discussion preceding
\eqref{eq:GS-corrected-dual-label}, since duality is an exact contravariant
autoequivalence of $\mathscr T$ that inverts supports. The right dual
provides the inverse equivalence. Preservation of the dimensions of the
labels follows from~(4) below, since $|C_{g^{-1}}|=|C_g|$ and the
underlying dual vector space has the same dimension.
The transitive equivalence has underlying sheaf of constant rank
$\dim M$ on $C_g$ by Remark~\ref{rem:fiber-functor}; hence its
dimension is $|C_g|\dim M$.
Frobenius--Perron dimension in a representation category of a
finite-dimensional quasi-Hopf algebra is the underlying vector-space
dimension, proving~(4).
Part~(5) is Proposition~\ref{prop:relative-projective-cover}.
For~(6), use~(4)--(5) and decompose the regular module of
$\kk^{\psi_g}[G_g/H]$ into projective covers. Since $\kk$ is
algebraically closed, their multiplicities are the dimensions of
their simple heads. Thus
\[
 \sum_{M\in\Irr\Rep(G_g/H,\psi_g)}
      \dim(M)\dim P_{G_g/H,\psi_g}(M)=[G_g:H],
 \qquad |C_g|[G_g:H]=[G:H].
\]
Substitution in \eqref{eq:GS-Serre-summand-dimension} gives the result.
\end{proof}

\begin{remark}
When $\omega=1$, one has $\beta_g=1$. The stabilizer quotient
agrees with \cite[Lemma~4.8]{AG}, and the simple-object labels,
underlying sheaves of projective covers, and dimension formulas agree
with \cite[Theorem~4.10]{AG}. The full equivariant structure on each
projective cover is the lifted-idempotent structure of
Proposition~\ref{prop:relative-projective-cover}. This construction
requires no equivariant splitting of the orbit thickening. For constant $G$, a simple object of $\Z_\omega(G)$ with orbit
$C_g$ and stabilizer representation $M$ lies in $\Z_\omega(K,H,B)$
precisely when $g\in K$ and every $h\in H$ acts on $M$ as
$B(g,h)\id_M$. In characteristic zero the restriction of $M$ to $H$
is semisimple. The scalar condition is then equivalent to the character
identity $\chi_M|_H=(\dim M)B(g,-)$, as in \cite[\S5]{NNW}. \qed
\end{remark}

\section{Examples and special cases}
\label{sec:examples}
\subsection{The untwisted case}

When $\omega=1$, the two multiplicativity identities are the
ordinary bicharacter identities, and the equivariance condition
is ordinary $G$-invariance. The classification, centralizer formula
and non-degeneracy criterion specialize to those of \cite{AG}.

Although $\beta_g=1$, the cocycle $\psi_g$ on $G_g/H$ can have
nontrivial cohomology class. For a constant group, choose a
normalized set-theoretic section $s:G_g/H\to G_g$. Then
\[
 \psi_g(q,r)=B_g\bigl(s(q)s(r)s(qr)^{-1}\bigr).
\]
In fact $[\psi_g]=1$ if and only if the character $B_g$ of $H$
extends to a character of $G_g$. If $\chi$ is such an extension,
then $b=\chi\circ s$ satisfies
$b(q)b(r)=\psi_g(q,r)b(qr)$. Conversely, given such a function
$b:G_g/H\to\kk^\times$, define $\chi(hs(q))=B_g(h)b(q)$.
The $G_g$-invariance of $B_g$ and the identity for $b$ show that
$\chi$ is multiplicative.

For example, let $G$ be the quaternion group of order $8$ and
assume $p\ne2$. Take 
$$K=H=Z(G)=\{1,-1\}$$
and let $B$ be the
bicharacter with $B(-1,-1)=-1$. For $g=-1$ we have $G_g=G$.
Every character of $G$ is trivial on its commutator subgroup $H$,
so $B_g$ does not extend and $[\psi_g]\ne1$.

\subsection{Finite groups in characteristic zero}

For a finite constant group in characteristic zero, the
classification of tensor subcategories, the centralizer formula
and the non-degeneracy criterion recover the corresponding
results of \cite[\S5]{NNW}. Theorem~\ref{thm:corrected-normal-form}
also describes the quotient map associated to each triple.

\subsection[The case of trivial intersection]{\texorpdfstring{The case $K\cap H=1$}{The case of trivial intersection}}
If $K\cap H=1$, then the symmetric bicharacter
$Q_B$ on $(K\cap H)\times(K\cap H)$ has trivial radical. Therefore,
$\Z_\omega(K,H,B)$ is non-degenerate if and only if $HK=G$.

\subsection{The canonical examples}
The categories $\Z_\omega(G,1,1)=\Z_\omega(G)$ and
$\Z_\omega(1,G,1)=\operatorname{Vec}$ are mutual M\"uger centralizers.
More generally, for every normal closed subgroup scheme $N\subseteq G$,
Theorem~\ref{thm:twisted-centralizer} gives
\[
 \Rep(G/N)'=\Z_\omega(1,N,1)'=\Z_\omega(N,1,1).
\]
Here the last category consists of objects supported on $N$
scheme-theoretically, i.e., annihilated by $\ker q_N\subseteq\Ocal(G)$.
For $N=1$ we obtain the Tannakian Lagrangian subcategory
$\Rep(G)=\Z_\omega(1,1,1)$.

\subsection{\texorpdfstring{Minimal extensions of $\Rep(G)$}{Minimal extensions of Rep(G)}}
\label{subsec:gelaki-examples}
Assume $p>0$. By \cite[Corollary~1.3]{Ge2}, the group of minimal
extensions of $\Rep(G)$ with its specified embedding is isomorphic
to $H^3(G,\GGm)$. In our conventions the class of $\Z_\omega(G)$
is $[\omega^{-1}]$. Indeed, the equivalence of
Proposition~\ref{prop:double-center-comparison} preserves the
distinguished copy of $\Rep(G)$, since its tensor constraint $R_0$
acts trivially on objects supported scheme-theoretically at the
identity. We illustrate the classification inside these extensions
using \cite[Examples~6.2--6.4]{Ge2}.

\begin{example}[First Frobenius kernels of vector groups]
\label{ex:gelaki-alpha}
For $n\ge1$, let
\[
G:=\alpha_p^n=(\mathbb G_a^n)_1=\prod_{i=1}^n\alpha_p,
\qquad
\mathfrak g:=\operatorname{Lie}(G).
\]
Then $G$ is commutative and
\[
\Ocal(G)
=
\kk[t_1,\ldots,t_n]/(t_1^p,\ldots,t_n^p),
\qquad
\Delta(t_i)=t_i\otimes1+1\otimes t_i.
\]
Let $V:=H^1(G,\mathbb G_a)\cong\mathfrak g^*$, with basis
given by the classes of $t_1,\ldots,t_n$. Write $V^{(1)}$ for
the Frobenius twist of $V$. By \cite[Proposition~2.2 and
Theorem~5.4(3)]{EG1},
\[
 H^3(G,\GGm)\cong H^3(G,\mathbb G_a)\cong
 \begin{cases}
   \bigwedge^3 V\oplus(V\otimes V^{(1)}),&p>2,\\[1mm]
   S^3V,&p=2.
 \end{cases}
\]
The first isomorphism identifies the multiplicative cohomology
group with the additive group of the indicated vector space. For each
$\lambda\in H^3(G,\mathbb G_a)$ choose a normalized representative
$\omega_\lambda$ of its image under the exponential isomorphism
to $H^3(G,\GGm)$, with $\omega_0=1$. For $n=1$ the additive
cohomology space is one-dimensional in both cases. Thus
$H^3(\alpha_p,\GGm)\cong(\kk,+)$ and $\lambda=0$ gives the
ordinary Drinfeld double.

Since $G$ is commutative, any two closed subgroup schemes $K,H$
are normal and centralize each other. Moreover, $\rho_1=\rho_2$,
so \eqref{eq:twisted-equivariance} reduces to
$\Xi_{\omega_\lambda}^{K,H}=1$ in $\Ocal(K\times G\times H)^\times$.
The tensor subcategories of $\Rep(D^{\omega_\lambda}(G))$ are
therefore parametrized by triples $(K,H,B)$ satisfying
\[
 K,H\subseteq G,\qquad
 \Xi_{\omega_\lambda}^{K,H}=1,\qquad
 B\in\operatorname{Bichar}_{\omega_\lambda}(K,H).
\]
Here $\operatorname{Bichar}_{\omega_\lambda}(K,H)$ denotes the
normalized convolution-invertible maps satisfying the two identities
\eqref{eq:omega-bicharacter}; twisted $G$-invariance is imposed
separately by $\Xi_{\omega_\lambda}^{K,H}=1$.
In particular,
$(K,H,B)=(G,1,1)$
gives the whole category
$\Z_{\omega_\lambda}(G,1,1)=\Rep(D^{\omega_\lambda}(G))$,
while $(K,H,B)=(1,1,1)$
gives the canonical Tannakian Lagrangian subcategory
$\Z_{\omega_\lambda}(1,1,1)=\Rep(G)$.
The latter is independent of $\lambda$, whereas the minimal extension
with its distinguished copy of $\Rep(G)$ records the class
$[\omega_\lambda^{-1}]$. All these doubles are ribbon by
Corollary~\ref{cor:ribbon-cases}.

For example, if $n=2$ and $p>2$, we have $\wedge ^3V=0$ and
$\dim(V\otimes V^{(1)})=4$, so
$H^3(\alpha_p^2,\GGm) \cong\kk^4$.
Each point of this parameter space determines a minimal-extension class with distinguished embedding, and for every such point the tensor-subcategory lattice is described by Theorem~\ref{thm:twisted-tensor-subcategory-classification}.
\end{example}

\begin{example}[A product of a Frobenius kernel with $\alpha_p$]
\label{ex:gelaki-product-alpha}
Let $L$ be a split simple simply connected algebraic group with
Coxeter number $h$, and let $L_1$ be its first Frobenius kernel.
Assume $p>\max\{h,3\}$ and let
\[
 \mathfrak l:=\operatorname{Lie}(L),\qquad
 \Gamma:=L_1\times\alpha_p.
\]
Then $\kk[L_1]=u(\mathfrak l)$. The
Friedlander--Parshall computation \cite{FP} gives
\[
 H^{2j+1}(L_1,\mathbb G_a)=0,\qquad
 H^2(L_1,\mathbb G_a)\cong(\mathfrak l^*)^{(1)}.
\]
In particular, $H^1(L_1,\mathbb G_a)=H^3(L_1,\mathbb G_a)=0$.

Let $x$ be a generator of $H^1(\alpha_p,\mathbb G_a)$ and let $z$ be
a generator of $H^3(\alpha_p,\mathbb G_a)$. The K\"unneth isomorphism gives
\begin{equation}
 \begin{split}
 H^3(\Gamma,\mathbb G_a)
   &\cong\bigoplus_{i+j=3}H^i(L_1,\mathbb G_a)
                         \otimes H^j(\alpha_p,\mathbb G_a)\\
   &\cong\bigl(H^2(L_1,\mathbb G_a)\otimes\kk x\bigr)
                         \oplus\kk z\cong(\mathfrak l^*)^{(1)}\oplus\kk.
 \end{split}
 \label{eq:product-correct-kunneth}
\end{equation}
One can obtain this isomorphism directly by tensoring projective
resolutions of the two trivial modules over
$\kk[L_1]$ and $\kk[\alpha_p]$ and applying
the corresponding $\Hom(-,\kk)$ functors. Over a field the cohomology of the tensor product
of the resulting complexes is the displayed direct sum.

The pure $\alpha_p$ summand in \eqref{eq:product-correct-kunneth}
must be retained. Indeed the projection
$\operatorname{pr}_\alpha:\Gamma\twoheadrightarrow\alpha_p$ has the
section $i_\alpha:a\mapsto(1,a)$, so
$i_\alpha^*\operatorname{pr}_\alpha^*
       =\id_{H^3(\alpha_p,\mathbb G_a)}$.
Thus the mixed cup product discussed in \cite[Example~6.4]{Ge2}
has image $\ker i_\alpha^*$.
The complementary line is generated by $\operatorname{pr}_\alpha^*z$.

Since $\Gamma$ has height one, \cite[Theorem~5.4(3)]{EG1} supplies a
natural group isomorphism
\[
 \mathcal E:H^3(\Gamma,\mathbb G_a)
          \xrightarrow{\cong}H^3(\Gamma,\GGm).
\]
Fix an isomorphism
$\tau:(\mathfrak l^*)^{(1)}\xrightarrow{\cong}H^2(L_1,\mathbb G_a)$.
Let $\operatorname{pr}_1:\Gamma\to L_1$ be the first projection.
For $(f,\lambda)\in(\mathfrak l^*)^{(1)}\oplus\kk$, choose a
normalized cocycle $\omega_{f,\lambda}$ representing the class
\[
 \mathcal E\bigl(\operatorname{pr}_1^*\tau(f)
               \smile\operatorname{pr}_\alpha^*x+
                         \lambda\operatorname{pr}_\alpha^*z\bigr).
\]
We may take $\omega_{0,0}=1$. By
Proposition~\ref{prop:double-center-comparison},
\[
 \Rep\bigl(D^{\omega_{f,\lambda}}(\Gamma)\bigr)
   \simeq\Z\bigl(\Coh(\Gamma,
                              \omega_{f,\lambda}^{-1})\bigr).
\]
In the minimal-extension classification the class is therefore
$[\omega_{f,\lambda}^{-1}]$. Distinct pairs give distinct minimal
extensions with their fixed embedded copy of
$\Rep(\Gamma)$.

For every pair $(f,\lambda)$, our quotient and centralizer results
apply with the parameter $\omega_{f,\lambda}$. Namely, for any
centralizing normal $K,H\subseteq\Gamma$ and any
$\Gamma$-invariant $\omega_{f,\lambda}$-bicharacter $B$,
\[
 \FPdim\Z_{\omega_{f,\lambda}}(K,H,B)
      =|K|[\Gamma:H],\qquad
 \Z_{\omega_{f,\lambda}}(K,H,B)'
      =\Z_{\omega_{f,\lambda}}
                   \bigl(H,K,(B^{\op})^{-1}\bigr).
\]
The original mixed family is the subfamily $\lambda=0$.
For $L=\mathrm{SL}_2$ and $p>3$, the complete parameter
space is $\kk^4$, while this mixed subfamily has dimension three.
Since $\Gamma$ is connected of odd order, every ambient
double in this example is ribbon by Corollary~\ref{cor:ribbon-cases}.
\end{example}

\subsection{Connected finite group schemes}

If $G$ is connected, then every closed subgroup scheme $K$ of $G$
has only the identity as a closed point. The only conjugacy orbit
is $C_1=\{1\}$, and $\beta_1=1$ and $B_1=1$. The stabilizer quotient is
therefore $\kk[G/H]$, and we can take $\psi_1=1$. Thus the simple
objects of $\Z_\omega(K,H,B)$ are parametrized by those of
$\Rep(G/H)$. For the ambient category this recovers
\cite[Theorem~7.3(1)--(2) and Example~7.5]{GS}.
The extension and projective-cover structures can still depend
on $\omega$.

For example, in characteristic two let
$\omega_\lambda=1+\lambda x\otimes x\otimes x$ on
$\alpha_2$, where $\Ocal(\alpha_2)=\kk[x]/(x^2)$ and $x$ is primitive.
By \cite[Theorem~7.7]{GS}, there is an abelian equivalence
\[
 \Z(\Coh(\alpha_2,\omega_\lambda))
   \simeq\kk[X,T]/(X^2,T^2-\lambda X)\text{-}\mathrm{mod}.
\]
The algebra is $\kk[X,T]/(X^2,T^2)$ when $\lambda=0$ and
$\kk[T]/(T^4)$ when $\lambda\ne0$. The unique projective cover has
Loewy length three in the first case and four in the second
\cite[Corollary~7.8]{GS}. This illustrates why the full twisting
on an infinitesimal neighborhood must be retained even when the
simple-object labels agree.
Since $p=2$ and $(x\otimes x\otimes x)^2=0$, $\omega_\lambda^{-1}=\omega_\lambda$.
Thus Proposition~\ref{prop:double-center-comparison} identifies this
example with our explicit $D^{\omega_\lambda}(\alpha_2)$. These doubles are ribbon since
$\alpha_2$ is commutative; compare the noncommutative connected
example in Example~\ref{ex:nonribbon-char-two}.


\end{document}